\documentclass[11pt,a4paper,reqno]{amsart}
\usepackage[T1]{fontenc}
\usepackage{lmodern}
\usepackage{amsmath,amssymb,mathtools}
\usepackage[expansion=false]{microtype}
\usepackage[a4paper,textwidth=158mm,textheight=239mm,headheight=14pt,
  headsep=16pt,centering]{geometry}
\usepackage{enumitem}
\usepackage[unicode,hidelinks]{hyperref}
\hypersetup{pdftitle={Counterexamples for West decomposition, the Salinas and Lindenstrauss–Tzafriri problems, and some other questions on Banach spaces},
 pdfauthor={Zakariae Aznay and Fadil Chabbabi},
 pdfsubject={Compact perturbations on Banach spaces}}
\allowdisplaybreaks[2]
\AtBeginDocument{\setlength{\parskip}{2.2pt plus .5pt minus .4pt}}
\setlist[enumerate,1]{label=\textup{(\roman*)},leftmargin=2.55em,
  topsep=4pt,itemsep=3pt,parsep=0pt}
\setlist[itemize]{leftmargin=1.65em,topsep=4pt,itemsep=3pt,parsep=0pt}
\numberwithin{equation}{section}
\newtheorem{theorem}{Theorem}[section]
\newtheorem{proposition}[theorem]{Proposition}
\newtheorem{lemma}[theorem]{Lemma}
\newtheorem{corollary}[theorem]{Corollary}
\theoremstyle{definition}
\newtheorem{example}[theorem]{Example}
\theoremstyle{remark}

\newcommand{\Lop}{\mathcal L}
\newcommand{\K}{\mathcal K}
\newcommand{\A}{\mathcal A}
\newcommand{\F}{\mathcal F}
\newcommand{\Cal}{\mathcal C}
\newcommand{\Iness}{\mathcal I}
\newcommand{\Qnil}{\mathcal Q}
\newcommand{\Nil}{\mathrm{Nil}}
\newcommand{\Sc}{\mathcal S}
\newcommand{\HH}{\mathcal H}
\newcommand{\Zsp}{\mathcal Z}
\newcommand{\Upp}{\mathcal U}
\newcommand{\C}{\mathbb C}
\newcommand{\R}{\mathbb R}

\newcommand{\E}{\mathbb E}
\newcommand{\Prob}{\mathbb P}
\newcommand{\sige}{\sigma_{\mathrm e}}
\newcommand{\sigw}{\sigma_{\mathrm w}}
\newcommand{\ve}{\varepsilon}
\newcommand{\tp}{^{\mathsf T}}
\newcommand{\HS}{\mathcal S_2}
\newcommand{\op}{\mathrm{op}}
\newcommand{\Fr}{\mathrm F}
\newcommand{\av}{\mathrm{av}}
\newcommand{\piten}{\mathbin{\widehat\otimes}_{\pi}}
\newcommand{\ip}[2]{\langle #1,#2\rangle}
\newcommand{\Rads}[1]{\E\Big\|\sum_i\ve_i #1\Big\|}
\newcommand{\lsq}[1]{\Big(\sum_i\|#1\|^2\Big)^{1/2}}
\DeclareMathOperator{\ran}{ran}
\DeclareMathOperator{\tr}{tr}
\DeclareMathOperator{\diag}{diag}
\DeclareMathOperator{\acc}{acc}
\DeclareMathOperator{\sgn}{sgn}
\DeclareMathOperator{\ord}{ord}
\DeclareMathOperator{\spann}{span}

\title[Compact perturbations and approximation on Banach spaces]{%
Counterexamples for West decomposition,\\
the Salinas and Lindenstrauss--Tzafriri problems,\\
and some other questions on Banach spaces}
\author[Z. Aznay]{Zakariae Aznay}
\author[F. Chabbabi]{Fadil Chabbabi}
\makeatletter
\renewcommand{\@setauthors}{%
  \begingroup\centering
  \vspace{12pt}%
  {\normalsize\bfseries Zakariae Aznay\qquad Fadil Chabbabi\par}
  \vspace{5pt}%
  {\small Laboratory (A.F.N.L.A.), Department of Mathematics, Faculty of Sciences,\\
  Abdelmalek Essa\^adi University, T\'etouan, Morocco\par}
  \vspace{3pt}%
  {\small\ttfamily\href{mailto:aznayzakariae@gmail.com}{aznayzakariae@gmail.com}%
    \qquad\href{mailto:f.chabbabi@uae.ac.ma}{f.chabbabi@uae.ac.ma}\par}
  \endgroup}
\makeatother
\date{}
\subjclass[2020]{Primary 47B06, 47A55, 46B28. Secondary 46B09, 46B20, 47B10}
\keywords{Riesz operator, West decomposition, compact perturbation, Weyl spectrum,
Calkin algebra, nilpotent lifting, compact approximation property,
cotype, \(B\)-convexity}

\begin{document}
\begin{abstract}
We construct a Riesz operator \(T\) on a Banach space \(X\) such that
\(T^2\) is a norm limit of finite-rank operators and
\(|\lambda_j(T+K)|\sim j^{-1/2}\) for every compact \(K\). As consequences
of this example we obtain negative answers to the West \cite{MurphyWest,West}
and Salinas \cite{Dehici,Stampfli} problems, the Banach-space extension of
Apostol's compact correction theorem \cite{Apostol,OS} and the two lifting
questions of Han, Lee and Lee \cite{Han}.
In connection with the summability conditions of Laurie and Radjavi \cite{LR}
and Koliha and Poon \cite{KP}, we construct, for every nonincreasing positive
null sequence \(a=(a_j)\notin\ell_2\), a Riesz operator \(S\) with no West
decomposition and with \(0<\lambda_j(S)\le a_j\) for all \(j\). In a third example, the
sequence of nonzero eigenvalues of every compact perturbation belongs
to no \(\ell_p\), \(0<p<\infty\).
In the first example, every compact operator on \(X\) is approximable,
although \(X\) fails the
approximation property, answering a question of Lindenstrauss and Tzafriri
\cite{LT}. Using Willis's integration method \cite{Willis}, we further
construct a reflexive space which is not \(B\)-convex although
it and its dual have cotype two and the metric compact approximation property.
This shows that the approximation property in OpenAI's cotype--cotype theorem
\cite{OpenAI} cannot be replaced even by the metric compact approximation property.
\end{abstract}
\maketitle

\section{Introduction}\label{sec:intro}

Let \(X\) be an infinite-dimensional complex Banach space.
Suppose that \(T\colon X\to X\) is a Riesz operator.
Can one find a compact operator \(K\) on \(X\) such that
\(T+K\) is quasinilpotent?

On a Hilbert space the answer is yes by West's theorem \cite{West}.
On a Banach space the answer can be negative even when \(T^2\) is
a norm limit of finite-rank operators. In fact, we obtain
\[
 \inf_{K\in\K(X)}r(T+K)=0
 \qquad\text{and}\qquad
 r(T+K)>0\quad\text{for every }K\in\K(X).
\]
Here \(\K(X)\) denotes the compact operators on \(X\) and \(r\) is the
spectral radius. In the first example (Theorem~\ref{th:power}),
\(T+K\) has infinitely many distinct nonzero eigenvalues for every
\(K\in\K(X)\). Their moduli satisfy
\[
 \lim_{j\to\infty}\sqrt j\,|\lambda_j(T+K)|=1
 \qquad(K\in\K(X)).
\]
The convergence holds for each fixed \(K\) but is not uniform in \(K\).
The eigenvalues are listed in nonincreasing order of modulus, with
algebraic multiplicity.

For Banach spaces \(E,F\), we denote by \(\Lop(E,F)\), \(\F(E,F)\)
and \(\K(E,F)\) the spaces of bounded, finite-rank and compact linear
operators from \(E\) to \(F\), respectively, and set
\[
 \A(E,F)=\overline{\F(E,F)}^{\|\cdot\|}.
\]
Thus \(\A(E,F)\) is the space of approximable operators. We omit \(F\)
when \(F=E\), and write \(B_E\) for the closed unit ball of \(E\).
The indicator of a set \(A\) is denoted by \(\mathbf1_A\).

The Calkin algebra and its quotient map are
\[
 \Cal(X)=\Lop(X)/\K(X),\qquad
 \pi\colon\Lop(X)\longrightarrow\Cal(X),\quad
 \pi(S)=S+\K(X).
\]

For elements of a unital complex Banach algebra, we write \(\sigma(\cdot)\)
and \(r(\cdot)\) for the spectrum and spectral radius, respectively.
For \(S\in\Lop(X)\) we write \(I=I_X\)
for the identity, \(R(z,S)\) for the resolvent and
\(\sige(S)=\sigma(\pi(S))\) for the essential spectrum.

The class of \emph{Riesz operators} is
\[
 \mathcal R(X)=\{T\in\Lop(X):r(\pi(T))=0\}
              =\{T\in\Lop(X):\sige(T)=\{0\}\}.
\]
The class of Riesz operators is stable under compact perturbations.
For every integer \(m\ge1\),
\[
 T\in\mathcal R(X)\quad\Longleftrightarrow\quad T^m\in\mathcal R(X).
\]
In particular, every operator with compact square is Riesz.

A decomposition
\[
 T=C+Q,\qquad C\in\K(X),\quad Q\text{ is quasinilpotent} .
\]
is called a \emph{West decomposition}. No commutation condition is imposed. The problem of West
\cite{Han,MurphyWest} asks whether every Riesz operator on a Banach
space is the sum of a compact operator and a quasinilpotent operator.

Equivalently, does every quasinilpotent element of the Calkin algebra
\(\Cal(X)\) have a quasinilpotent preimage in \(\Lop(X)\)?
Indeed, if \(\pi(T)\) is quasinilpotent, then \(T\) is Riesz.
For a quasinilpotent operator \(Q\) we have
\[
 \pi(Q)=\pi(T)
 \quad\Longleftrightarrow\quad T-Q\in\K(X)
 \quad\Longleftrightarrow\quad T=C+Q\text{ for some }C\in\K(X).
\]
Taking \(K=-C\) gives \(T+K=Q\).

For \(T\in\mathcal R(X)\), each \(\lambda\in\sigma(T)\setminus\{0\}\)
is an isolated eigenvalue. Its algebraic multiplicity is the finite
rank of the Riesz projection \cite{Dowson}
\begin{equation}\label{rieszint}
 P_\lambda(T)=\frac1{2\pi i}\int_{\Gamma_\lambda}R(z,T)\,dz .
\end{equation}
Here \(\Gamma_\lambda\) is a positively oriented circle enclosing only
\(\lambda\) and disjoint from \(\sigma(T)\).

Let \(D\) be a finite subset of \(\sigma(T)\setminus\{0\}\). Put
\[
 P=\sum_{\lambda\in D}P_\lambda(T),\qquad F=-TP.
\]
The projections have pairwise zero products and commute with \(T\).
Thus \(P\) is a finite-rank projection and both \(PX\) and \(\ker P\)
are invariant under \(T\). Relative to \(X=PX\oplus\ker P\) we have
\[
 T=T|_{PX}\oplus T|_{\ker P},
 \qquad T+F=0_{PX}\oplus T|_{\ker P}.
\]
The spectral decomposition gives
\(\sigma(T|_{\ker P})=\sigma(T)\setminus D\). Since \(0\in\sigma(T)\),
\[
 F\in\F(X),\qquad \sigma(T+F)=\sigma(T)\setminus D.
\]
For each \(\epsilon>0\) there are only finitely many eigenvalues of
modulus at least \(\epsilon\). Removing these gives \(r(T+F)<\epsilon\).
The question is whether a single compact perturbation can remove
all nonzero eigenvalues without creating any new ones.

Write \(\lambda(T)=(\lambda_j(T))_{j\ge1}\) for the sequence of nonzero
eigenvalues described above. We append zeros if there are finitely many.
Equalities between such sequences allow a permutation among terms of the same
modulus.

Let \(H=\ell_2\), with unit vectors \(e_j\). A bounded sequence
\(b=(b_j)\) defines \(B=\diag(b_j)\) by \(Be_j=b_je_j\).
We construct \(X\) and bounded operators \(U,q\) such that
\[
 H\xrightarrow{\,U\,}X\xrightarrow{\,q\,}H,\quad qU=B,
 \qquad
 X\xrightarrow{\,q\,}H\xrightarrow{\,U\,}X,\quad Uq=T.
\]
Then \(T^2=UBq\) is approximable whenever \(b_j\to0\).

\begin{theorem}\label{th:power}
Let \(2\le p<\infty\), \(c>0\), and let \(1\ge b_1\ge b_2\ge\cdots>0\)
satisfy \(b_j\sim c j^{-1/p}\). There are a separable complex Banach
space \(X\), an isometry \(U\colon\ell_2\to X\) and a contractive
surjection \(q\colon X\to\ell_2\) such that
\[
 qU=\diag(b_j),\qquad T=Uq\notin\K(X),\qquad T^2\in\A(X).
\]
The operator \(T\) is Riesz, \(\lambda_j(T)=b_j\), and
\begin{equation}\label{mainlaw}
 \lim_{j\to\infty}\frac{|\lambda_j(T+K)|}{b_j}=1
 \qquad\text{for every }K\in\K(X).
\end{equation}
Moreover, \(T\) is strictly singular and strictly cosingular. Both
\(X\) and \(X^*\) have cotype two, \(X\) contains an isometric copy
of \(\ell_1\), and \(\K(X)=\A(X)\) although \(X\) fails the compact
approximation property.
\end{theorem}

For \(b_j=j^{-1/2}\), let \(P_n\) be the orthogonal projection onto
\(\spann\{e_1,\dots,e_n\}\). By Proposition~\ref{prop:inf}, the
perturbations \(F_n=-UP_nq\) satisfy
\[
 F_n\in\F(X),\quad \|F_n\|\le1,\quad
 r(T+F_n)=(n+1)^{-1/2},\quad
 \|(T+F_n)^2\|\le(n+1)^{-1/2}.
\]
By \eqref{mainlaw}, every \(T+K\) with \(K\in\K(X)\) has infinitely
many nonzero eigenvalues. In particular,
\[
 0<r(T+K)^2\le\|(T+K)^2\|\qquad(K\in\K(X)).
\]
Hence
\[
 \inf_{K\in\K(X)}r(T+K)=\inf_{K\in\K(X)}\|(T+K)^2\|=0.
\]
Neither infimum is attained. The convergence in \eqref{mainlaw} is
not uniform in \(K\): for \(K=F_j\), the ratio at the \(j\)th position
is \(b_{2j}/b_j=1/\sqrt2\).

\subsection*{The Salinas problem}
We denote by \(\operatorname{ind}D\) the index of a Fredholm operator
\(D\). The Weyl spectrum \(\sigw(S)\) consists of those \(\lambda\)
for which \(\lambda I-S\) is not Fredholm of index zero. The classical
intersection formula \cite{Dehici,Dowson} gives
\begin{equation}\label{weylint}
 \sigw(S)=\bigcap_{K\in\K(X)}\sigma(S+K).
\end{equation}
The Banach-space form of Salinas's question
\cite[Definition~1.1]{Dehici} asks whether there is a single
\(K_0\in\K(X)\) for which \(\sigma(S+K_0)=\sigw(S)\).
Stampfli \cite{Stampfli} proved this on Hilbert space.

For a Riesz operator \(T\), Atkinson's theorem \cite{Atkinson} gives
\[
 \lambda I-T\text{ is Fredholm}\quad\Longleftrightarrow\quad
 \lambda\ne0.
\]
The index is locally constant on the Fredholm set. It vanishes for
\(|\lambda|>\|T\|\) and hence on the connected set \(\C\setminus\{0\}\).
Thus \(\sigw(T)=\{0\}\). For the operator in Theorem~\ref{th:power}
we obtain
\[
 \bigcap_{K\in\K(X)}\sigma(T+K)=\{0\}
 \subsetneq\sigma(T+K_0)\qquad(K_0\in\K(X)).
\]

The same operator gives a counterexample to the compact correction problem
on Banach spaces \cite[p.~220]{OS}, the Hilbert-space case of which was
proved by Apostol \cite{Apostol}: for each compact \(K\), there
is a nonzero \(\lambda\) for which \(\lambda I-T-K\) is neither
bounded below nor onto. By the equivalences of Su and Zhong \cite{Su},
the generalized West and strong Stampfli assertions also fail on \(X\)
(see Corollary~\ref{cor:correction}).

\subsection*{Lifting in the Calkin algebra}
A lift of \(a\in\Cal(X)\) is an operator \(S\) with \(\pi(S)=a\).
Here
\[
 \pi(T)\ne0,\qquad \pi(T)^2=0,\qquad
 \pi^{-1}(\{\pi(T)\})=T+\K(X).
\]
Every lift of \(\pi(T)\) has infinite spectrum. In particular no lift is
quasinilpotent or algebraic. This answers both questions of Han, Lee
and Lee \cite[after Corollary~7]{Han}.

By Corollary~\ref{cor:lift}, there is no bounded projection \(P\)
with
\[
 TP\in\K(X),\qquad (I-P)T\in\K(X).
\]
Thus Olsen's projection lemma fails for the pair \(T,T\), answering
the general question raised by Dehici
\cite[Section~3, before Question~3]{Dehici18}. For the polynomial
\(p(z)=z^2\), the Banach-space version of Olsen's essential norm
question \cite{LS} also fails, since
\[
 \|\pi(p(T))\|=0<\|p(T+K)\|\qquad(K\in\K(X)).
\]

The resolvent of \(\pi(T)\) is \(z^{-1}1+z^{-2}\pi(T)\) for \(z\ne0\).
Despite the pole of order two, no lift is B-Fredholm or generalized
Drazin invertible. In fact \(\ran (T+K)^n\) is not closed for any
compact \(K\) and any \(n\ge2\). Translating \(T\) by \(\mu I\) shows that no
singleton \(\{\mu\}\) is a lifting set for \(X\) in the sense of
Murphy \cite{Murphy}. Section~\ref{sec:consequences} gives these
consequences and the corresponding failures of the Banach-space
extensions of the decompositions in
\cite[Corollary~4.11]{KP} and \cite[Theorem~4.7]{Berkani}.

\subsection*{Smyth decomposition and invariant subspaces}
Write \(\Gamma_2(X)\) for the ideal of all \(D\in\Lop(X)\) that
factor through a Hilbert space. This means that \(D=LV\) for some
bounded maps \(V\colon X\to G\), \(L\colon G\to X\) with \(G\) Hilbert. For the space of Theorem~\ref{th:power},
\[
 T\in\Gamma_2(X),\qquad
 D_1D_2\in\K(X)\quad(D_1,D_2\in\Gamma_2(X)).
\]
It follows that \(T\) is a Fredholm perturbation and hence
admits a Smyth decomposition (with zero quasinilpotent summand). This settles the converse question following
\cite[Definition~1.3]{DB} and excludes the proposed maximal ideal
in \cite[Question~1]{DB}.

By Proposition~\ref{prop:restriction}, for \(M=T(X)\) we have
\[
 M=U\ell_2,\qquad T|_M=UBU^{-1}\in\A(M),\qquad
 \widehat T(x+M)=Tx+M=0 .
\]
The restriction has no compact extension from \(M\) to \(X\).
In fact, for every \(K\in\K(X)\) and \(b_j=j^{-1/2}\),
\[
 \sum_{j=1}^N\|(T-K)Ue_j\|^2\sim\sum_{j=1}^N j^{-1}\sim\log N .
\]
Adjoining a zero summand changes the answer to the West problem.
The operator \(T\oplus0_{\ell_2}\) is an approximable perturbation of
a square-zero operator (Proposition~\ref{prop:restriction}).

\subsection*{Summability of eigenvalues}
Davidson and Herrero \cite{DH} proved the West decomposition on \(c_0\)
and \(\ell_p\), \(1\le p<\infty\). On arbitrary Banach spaces, Laurie and
Radjavi \cite{LR} proved that a Riesz operator \(T\) admits a West
decomposition with a quasinilpotent commutator if
\(\sum_{n\ge1}n|\lambda_n(T)|<\infty\), where the eigenvalues are counted
with algebraic multiplicity. Koliha and Poon \cite[Theorem~4.13, p.~193]{KP}
weakened this condition to \(\sum_{n\ge1}|\lambda_n(T)|<\infty\) and showed
that the summands \(C,Q\) can be chosen so that \(CQ\), \(QC\) and \([C,Q]\)
are quasinilpotent.
Suppose a decreasing positive null sequence \(a=(a_j)\) has the
following property on every complex Banach space \(E\).
\[
 S\in\mathcal R(E),\quad |\lambda_j(S)|\le a_j\quad(j\ge1)
 \quad\Longrightarrow\quad S\text{ has a West decomposition}.
\]
A necessary condition is \(a\in\ell_2\).

\begin{theorem}\label{th:major}
Let \(a_1\ge a_2\ge\cdots>0\), \(a_j\to0\), and
\(\sum_j a_j^2=\infty\). There exist a separable complex Banach space
\(X\) and a noncompact Riesz operator \(T\) with \(T^2\in\A(X)\)
whose nonzero eigenvalues are simple and satisfy
\[
 0<\lambda_j(T)\le a_j,\qquad
 \lambda(T)\in\bigcap_{p>2}\ell_p,\qquad
 \lambda(T+K)\notin\ell_2\quad(K\in\K(X)).
\]
In particular, \(T\) has no West decomposition.
\end{theorem}

The converse is also true. Its proof, together with further sufficient
conditions for West decomposition, will be presented in a subsequent paper.

The proof gives the explicit choice
\[
 \lambda_j(T)=\frac{a_j}{\sqrt{1+\sum_{k=1}^j a_k^2}} .
\]
Proposition~\ref{prop:lp} also allows us to prescribe the nonzero terms
of any real \(b\in\ell_s\setminus\ell_2\), \(2<s<\infty\), with their
multiplicities. For the resulting operator,
\[
 \lambda(T+K)\in\ell_p \quad\Longleftrightarrow\quad b\in\ell_p
 \qquad(2\le p<\infty,\ K\in\K(X)).
\]
For \(b\notin\ell_p\) the more precise comparison \eqref{ratio}
uses the interpolation norms in \eqref{knorm}.
Example~\ref{ex:log} has \(b_j=o(j^{-1/2})\).

At the other extreme, the entire sequence can be chosen outside
every finite summability class, even after compact perturbation.

\begin{theorem}\label{th:blocks}
There exist a separable complex Banach space \(X\) and a noncompact
Riesz operator \(T\) with \(T^2\in\A(X)\) such that the nonzero
eigenvalues of \(T\) are positive and simple and
\[
 \sum_{j\ge1}|\lambda_j(T+K)|^p=\infty
 \qquad(K\in\K(X),\ 0<p<\infty).
\]
There are finite-rank \(F_n\) with \(\sup_n\|F_n\|\le1\) and
\(r(T+F_n)\to0\).
\end{theorem}

\subsection*{The Lindenstrauss--Tzafriri problem}
For a Banach space \(E\), \(D\in\Lop(E)\) and a compact set
\(M\subset E\), put
\[
 p_M(D)=\sup_{x\in M}\|Dx\|.
\]
The following approximation properties are defined by requiring
\(I_E\) to belong to the closure of \(\mathcal J\) in the topology
given by the seminorms \(p_M\):
\begin{align*}
 \mathrm{AP}  &\quad \mathcal J=\F(E)
       &&\text{(approximation property)},\\
 \mathrm{CAP} &\quad \mathcal J=\K(E)
       &&\text{(compact approximation property)},\\
 \mathrm{MCAP}&\quad \mathcal J=\{D\in\K(E):\|D\|\le1\}
       &&\text{(metric compact approximation property)}.
\end{align*}

By \cite[Theorem~1.e.4]{LT}, the AP has the equivalent formulation
\[
 E\text{ has the AP}
 \quad\Longleftrightarrow\quad
 \K(Y,E)=\A(Y,E)\quad\text{for every Banach space }Y.
\]
Does it suffice to test \(Y=E\)? This is Problem~1.e.9 of
Lindenstrauss and Tzafriri \cite[p.~37]{LT} and Problem~2.7 of
Casazza \cite{Casazza}. See also \cite[p.~30]{CKL} and
\cite[p.~267]{TW}. The condition with \(Y=E\) is the
\emph{quasi approximation property} (QAP) \cite[Definition~1.3]{CK}.

For the spaces constructed in Theorems~\ref{th:power}--\ref{th:blocks},
Proposition~\ref{prop:compact} gives
\[
 \K(X)=\A(X),\qquad
 X\text{ fails the CAP and hence the AP}.
\]
In fact for each \(K\in\K(X)\) there are a Hilbert space \(G\)
and compact operators \(V\colon X\to G\), \(L\colon G\to X\) such
that \(K=LV\). In particular \(X\) has the \emph{weak approximation
property} of \cite[Definition~1.1]{CK}. This means that each \(K\in\K(X)\) can be
approximated by finite-rank operators uniformly on compact sets.
Here the stronger norm approximation follows from the QAP.

\subsection*{Cotype and compact approximation}
Let \(\ve_1,\ldots,\ve_d\)
be independent uniform signs and let \(\E\) denote expectation.
For a finite family \(x=(x_i)\) in \(E\), put
\[
 R_E(x)=\Big(\E\Big\|\sum_i\ve_i x_i\Big\|^2\Big)^{1/2}.
\]
Rademacher \emph{type} \(p\), \(1\le p\le2\), and \emph{cotype}
\(r\), \(2\le r<\infty\), mean, respectively, that
\[
 R_E(x)\le C_p\Big(\sum_i\|x_i\|^p\Big)^{1/p},
 \qquad
 \Big(\sum_i\|x_i\|^r\Big)^{1/r}\le C_r R_E(x)
\]
with constants independent of the family. In these definitions one
may replace \(R_E(x)\) by \(\E\|\sum_i\ve_i x_i\|\) by the
Kahane--Khintchine inequalities \cite{DJT}. Type is \emph{trivial}
if no \(p>1\) works. Every space has type one. If \(u_i\in X\) are the
images of the unit vectors under our isometry \(\ell_1\to X\), then
\[
 R_X((u_i)_{i=1}^d)=d,\qquad
 \Big(\sum_{i=1}^d\|u_i\|^p\Big)^{1/p}=d^{1/p}.
\]
For \(p>1\) the ratio \(d^{1-1/p}\) is unbounded. Thus the West problem in
\cite[Remark~2.3]{Dehici18} has a negative answer even when the
best type is exactly one.

The space \(E\) is \emph{\(B\)-convex} if for some \(d\ge2\)
and \(\delta>0\) one has
\[
 \min_{\ve_i=\pm1}\Big\|\sum_{i=1}^d\ve_i x_i\Big\|
        \le(1-\delta)d \qquad (x_1,\ldots,x_d\in B_E).
\]
It is \emph{\(K\)-convex} if the Rademacher projections
\[
 f\longmapsto\sum_{i=1}^d \ve_i\,\E(\ve_i f)
 \quad\text{on }L^2(\{-1,1\}^d;E)
\]
are uniformly bounded in \(d\), with uniform probability on the cube.
These two properties are equivalent to nontrivial type
\cite{MP,PisierK}.

Cotype two of \(E\) and \(E^*\) alone does not imply \(K\)-convexity.
Indeed, Pisier's embedding theorem \cite[Theorem~3.2]{Pisier},
applied to \(\ell_1\), gives such a space \(E\) containing \(\ell_1\)
isometrically.

In the preprint \cite[Theorem~1.1]{OpenAI}, OpenAI proved that for a
nonzero real Banach space \(E\) with the AP,
\[
 E\text{ is }K\text{-convex}
 \quad\Longleftrightarrow\quad
 E\text{ and }E^*\text{ have finite cotype}.
\]
The cotype exponents may differ. Can compact operators replace
finite-rank operators in the approximation hypothesis?

Willis \cite[Propositions~3 and~4]{Willis} constructed a reflexive
space with the MCAP and without the AP. To answer the cotype question
we need the MCAP together with control of the geometry of the space
and its dual.

\begin{theorem}\label{th:MCAP}
For each scalar field \(\mathbb F\in\{\R,\C\}\) there is a separable
reflexive Banach space \(Z\) over \(\mathbb F\) with the following properties.
\begin{enumerate}
\item Both \(Z\) and \(Z^*\) have cotype two and the MCAP.
Neither has the AP.
\item \(Z\) contains an isometric copy of \(\ell_1^d\) for every
\(d\ge1\). In particular it is neither \(B\)-convex nor \(K\)-convex.
\item There are pairwise commuting compact quasinilpotent contractions
\(A_h\), \(0<h\le1\), such that \(A_h\to I_Z\) and \(A_h^*\to I_{Z^*}\)
uniformly on compact sets as \(h\downarrow0\). For each \(h\) and
each nonzero polynomial \(p\in\mathbb F[z]\) with \(p(0)=0\), the operator
\(p(A_h)\) does not factor through a Hilbert space. It cannot be
approximated by finite-rank operators uniformly on compact subsets
of \(Z\). In particular, \(p(A_h)\notin\A(Z)\).
\end{enumerate}
\end{theorem}

Thus the MCAP on both \(E\) and \(E^*\) does not suffice in place of
the AP in the cited cotype--cotype result.

The case \(h=1\) and \(p(z)=z\) gives a single compact operator
which witnesses the failure of the weak approximation property on
\(Z\). On \(X\), every compact operator is even a norm limit of
finite-rank operators. Thus among spaces of cotype two with dual of
cotype two we have
\[
 \mathrm{QAP}\not\Longrightarrow\mathrm{CAP},\qquad
 \mathrm{MCAP}\not\Longrightarrow\mathrm{QAP}.
\]
The counterexample to West decomposition acts on \(X\). Whether the
CAP suffices for West decomposition remains undecided by these examples.

\subsection*{Outline of the proofs}
The operators \(T=Uq\) and \(B=qU\) have the same nonzero eigenvalues,
with the same algebraic multiplicities. For an arbitrary compact
\(K\), neither \(U(H)\) nor \(\ker q\) need be invariant under \(K\).

To recover a product after adding \(K\), we use the estimate
\begin{equation}\label{goalpi}
 \pi_2(K|_{\ker q})\le C\|K\|\qquad(K\in\K(X)),
\end{equation}
where \(\pi_2\) is the absolutely \(2\)-summing norm defined in
Section~\ref{sec:reduction}. It leads to a representation
\[
 K=C_Kq+LA,\qquad
 T+K=\begin{pmatrix}U+C_K&L\end{pmatrix}
     \begin{pmatrix}q\\A\end{pmatrix}.
\]
Here \(A\) is a \(2\)-summing operator into a Hilbert space, and
\(C_K,L\) are compact. The estimate of Lemma~\ref{lem:in} for
operators from Hilbert spaces into \(X\) gives the reversed product
\[
 (B\oplus0)(I+W)+S,\qquad
 W\ \text{compact},\qquad S\ \text{Hilbert--Schmidt}.
\]
Section~\ref{sec:spectra} compares its eigenvalues with those of
\(B\) by Schur triangularization. For a diagonal whose sequence of entries
belongs to no \(\ell_p\), \(0<p<\infty\), Section~\ref{sec:blocks} counts eigenvalues
near individual diagonal blocks.

The construction of \(X\) is based on Pisier's successive quotients
\cite[Section~2]{Pisier}. In addition to the lifting estimates needed
for cotype, we require the extension theorem of Section~\ref{sec:extension}
and the relation \(qU=B\). At each stage of the construction in
Section~\ref{sec:quotients}, a finite family in \(\ker q\) is coupled
with an orthogonal block in a second copy of \(\ell_2\). This allows
the test operators of Section~\ref{sec:trace} to respect the quotient
relations while the contribution of the additional block to the trace
tends to zero by compactness. In this way \eqref{goalpi} is obtained
without assuming that compact operators are approximable.
The estimates for operators into \(X\) follow from the lifting of
Rademacher sums in Section~\ref{sec:cotype}.

For \(Z\) we use Willis's integration method \cite{Willis} together
with the finite-dimensional construction and the weighted norms of
Section~\ref{sec:MCAP}. The additional estimates establish cotype two
of both \(Z\) and \(Z^*\) and rule out Hilbert-space factorization of
\(p(A_h)\) for \(0<h\le1\) and every nonzero polynomial \(p\) over the
scalar field of \(Z\) with \(p(0)=0\).

\section{Consequences of the counterexample}\label{sec:consequences}

Until the last subsection we use the space constructed in
Sections~\ref{sec:quotients}--\ref{sec:cotype}, with
\[
 H=\ell_2,\qquad B=\diag(j^{-1/2}),\qquad qU=B,\qquad T=Uq .
\]
In particular, we use the realization of Theorem~\ref{th:power} for
which \(X\) contains the initial sum
\(U(H)\oplus_1 H_0\oplus_1\ell_1\), with \(H_0\) an infinite-dimensional
Hilbert subspace of \(\ker q\). For a direct sum with subscript \(p\)
we take the \(\ell_p\) norm of the component norms.

A lift of \(\pi(T)\) is any \(T+K\), \(K\in\K(X)\).
We write \(\acc M\) for the set of accumulation points of \(M\).

\begin{proposition}\label{prop:inf}
For each \(K\in\K(X)\) the spectrum of \(T+K\) contains infinitely many
distinct points and
\[
 \sige(T+K)=\sigw(T+K)=\{0\}\subsetneq\sigma(T+K).
\]
There is a sequence \(F_n\in\F(X)\) such that
\begin{equation}\label{small}
 \|F_n\|\le1,\qquad r(T+F_n)=(n+1)^{-1/2},\qquad
 \|(T+F_n)^2\|\le(n+1)^{-1/2}.
\end{equation}
Neither the spectral radius nor the norm of the square attains its
infimum on \(T+\K(X)\).
\end{proposition}

\begin{proof}
Put \(S=T+K\). We have \(\pi(S)^2=0\), so \(S\) is Riesz and the
index argument in the introduction gives \(\sigw(S)=\{0\}\).
By \eqref{mainlaw}, \(|\lambda_j(S)|\sim j^{-1/2}\). Hence the sequence
has infinitely many nonzero terms. Only finitely many can equal a given
nonzero scalar. Thus \(0\in\acc\sigma(S)\), \(r(S)>0\) and
\(\|S^2\|\ge r(S)^2>0\).

Let \(P_n\) be the orthogonal projection onto the first \(n\) coordinates
of \(H\), and set \(F_n=-UP_nq\). Since \(U\) is isometric and \(q\)
is contractive, we have \(\|F_n\|\le\|U\|\|P_n\|\|q\|\le1\).
Using \(qU=B\) gives
\[
 T+F_n=U(I-P_n)q,\qquad
 (T+F_n)^2=U(I-P_n)B(I-P_n)q.
\]
The reverse product \((I-P_n)qU=(I-P_n)B\) has the same nonzero
spectrum as \(T+F_n\). Indeed, take \(D=U\) and \(C=(I-P_n)q\)
in the product identity
\((I_X-zDC)^{-1}=I_X+zD(I_H-zCD)^{-1}C\) and use also the identity
with the roles of \(C\) and \(D\) interchanged.
Since \(B\) commutes with \(P_n\),
\[
 (I-P_n)B(I-P_n)e_k=
 \begin{cases}0,&k\le n,\\ b_ke_k,&k>n.\end{cases}
\]
The norm and the spectral radius of this diagonal are \(b_{n+1}\).
Its nonzero eigenvalues are simple. The elementary multiplicity
argument in Proposition~\ref{prop:model} gives
\(\lambda_j(T+F_n)=b_{n+j}\), as used in the introduction.
Together with the formula for the square this proves \eqref{small}.
More generally, for any compact diagonal
\(B=qU\) and any finite coordinate projection \(P\), the same
calculation gives
\begin{equation}\label{tailformula}
 F=-UPq,\qquad
 r(T+F)=\|(I-P)B\|,\qquad
 \|(T+F)^2\|\le\|U\|\|q\|\,\|(I-P)B\|.
\end{equation}
In particular the infima in the statement are both zero.
\end{proof}

\subsection{Lifting sets}
In fact \(\sigma(T+F_n)=\{0\}\cup\{j^{-1/2}:j>n\}\).
Thus the intersection in \eqref{weylint} reduces here to a countable
decreasing intersection, and no member realizes it.

A nonempty compact set \(\Omega\subset\C\) is a \emph{lifting set} for \(X\)
if every \(S\in\Lop(X)\) with \(\sige(S)=\Omega\) has a compact
perturbation with spectrum exactly \(\Omega\)
\cite[Definition~3.1]{Dehici}. A set \(\Omega\) is
\emph{polynomially convex} if for every \(z\notin\Omega\) there is
a polynomial \(p\) with \(|p(z)|>\max_{\lambda\in\Omega}|p(\lambda)|\).
Murphy \cite[Lemma~2 and Theorem~3]{Murphy} proved on Hilbert space
that each of the following conditions characterizes lifting sets.
One is polynomial convexity. The other is equality of the essential
and Weyl spectra for every \(S\) with \(\sige(S)=\Omega\).

For \(\Omega=\{\mu\}\) the polynomial \(p(z)=z-\mu\) gives the first
condition. For the second, any \(S\) with this essential spectrum
has \(S-\mu I\) Riesz. Thus \(\sigw(S)=\{\mu\}\). But on our space
\[
 \sige(T+\mu I)=\{\mu\},\qquad
 \sigma(T+\mu I+K)=\mu+\sigma(T+K)\supsetneq\{\mu\}
 \quad(K\in\K(X)).
\]
Consequently neither condition suffices on a general Banach space.
The Salinas hypothesis in \cite[Theorem~3.1]{Dehici} cannot be
omitted.

\subsection{Compact correction}
Write \(\Phi_{\mathrm{sf}}(S)\) for the set of scalars \(\lambda\)
such that \(\lambda I-S\) is semi-Fredholm, that is, its range is
closed and its kernel or cokernel is finite dimensional.
A map \(D\) is bounded below if \(\|Dx\|\ge c\|x\|\) for some
\(c>0\) and all \(x\). A compact correction of \(S\) in the sense
of \cite[p.~220]{OS} is a compact \(K\) such that for each
\(\lambda\in\Phi_{\mathrm{sf}}(S)\) the map \(\lambda I-S-K\) is
bounded below or onto. The perturbation \(K\) is independent of \(\lambda\).

\begin{corollary}\label{cor:correction}
The operator \(T\) has no compact correction. Consequently, in the
terminology of Su and Zhong \cite{Su}, some generalized Riesz
operator on \(X\) has no generalized West decomposition and some
operator on \(X\) fails the strong Stampfli theorem.
\end{corollary}

\begin{proof}
Given \(K\in\K(X)\), choose \(\lambda\ne0\) in \(\sigma(T+K)\).
Both \(T\) and \(T+K\) are Riesz. Since \(\lambda\ne0\), the index
calculation in the introduction gives
\[
 \operatorname{ind}(\lambda I-T)=
 \operatorname{ind}(\lambda I-T-K)=0 .
\]
In particular \(\lambda\in\Phi_{\mathrm{sf}}(T)\).
Set \(D=\lambda I-T-K\). If its kernel were zero, its range would
be closed of codimension zero. This would make \(D\) invertible.
Hence
\[
 0<\dim\ker D=\operatorname{codim}\ran D<\infty .
\]
Thus \(D\) is neither bounded below nor onto. This disproves the
compact correction conjecture stated in \cite[p.~220]{OS}.
Su and Zhong \cite{Su} proved that on each fixed Banach space the
two universal statements in the corollary are each equivalent to
the existence of a compact correction for every bounded operator.
The equivalence is at the level of the space, so the failure for
\(T\) suffices for both conclusions.
\end{proof}

To relate this example to \'{O} Searc\'oid's formulation
\cite[pp.~219--220 and Corollary~4.5]{OS}, denote by
\(\sigma_p^0(S)\) the isolated points of \(\sigma(S)\) outside
\(\sigw(S)\), called the Riesz points of \(S\). A \emph{West operator}
in that formulation satisfies
\[
 \{\lambda\in\Phi_{\mathrm{sf}}(S):
   \lambda I-S\text{ is neither bounded below nor onto}\}
       =\sigma_p^0(S).
\]
For \(S=T\) both sets equal \(\sigma(T)\setminus\{0\}\).
Indeed the argument for \(D\) applies at every nonzero eigenvalue.
At zero, \(\ker T=\ker q\) contains the second Hilbert summand
of \(X_0\) in Section~\ref{sec:quotients}. Also \(\ran T=U\ell_2\)
has infinite codimension, since the map
\(z\mapsto z+U(H)\) of \(H_0\) into \(X/U(H)\) is injective.
Thus \(0\notin\Phi_{\mathrm{sf}}(T)\).
Removing precisely the Riesz points by one compact perturbation
would leave the spectrum \(\{0\}\), contrary to
Proposition~\ref{prop:inf}.

An operator \(S\) is a \emph{Stampfli operator} if every isolated
spectral point is a pole of its resolvent whose Riesz projection
has finite rank \cite[Definition~4.3]{KP}. This holds for \(T\)
by Riesz theory. Its only accumulation point is zero. A
West--Stampfli decomposition in the sense of
\cite[Definition~4.1]{KP} would give \(T=K+Q\) with \(K\) compact and
\(\sigma(Q)\subseteq\acc\sigma(T)=\{0\}\). This proves failure of
the Banach-space extension of \cite[Corollary~4.11]{KP}.

\subsection{Lifting in the Calkin algebra}
For a unital Banach algebra \(\mathcal D\), write \(\Qnil(\mathcal D)\)
and \(\Nil(\mathcal D)\) for its quasinilpotent and nilpotent elements.
An element \(a\) is \emph{algebraic} if \(p(a)=0\) for a nonzero
polynomial \(p\). An operator \(S\) is \emph{polynomially compact}
if \(p(S)\) is compact for some such \(p\), or equivalently if
\(\pi(S)\) is algebraic. It is \emph{power compact} if \(S^m\) is
compact for some \(m\ge1\).

\begin{corollary}\label{cor:lift}
The element \(\pi(T)\) is nonzero and \(\pi(T)^2=0\). It has no
quasinilpotent or algebraic lift. In particular,
\[
 \pi\big(\Qnil(\Lop(X))\big)\subsetneq\Qnil(\Cal(X)),\qquad
 \pi\big(\Nil(\Lop(X))\big)\subsetneq\Nil(\Cal(X)).
\]
There is no bounded projection \(P\) on \(X\) such that both \(TP\)
and \((I-P)T\) are compact.
\end{corollary}

\begin{proof}
The first assertion follows from \(T\notin\K(X)\) and \(T^2\in\K(X)\).
If \(\pi(S)=\pi(T)\), then \(S=T+K\) for some compact \(K\).
By Proposition~\ref{prop:inf}, \(r(S)>0\) and \(\sigma(S)\) is infinite.
If \(p(S)=0\) for a nonzero polynomial \(p\), spectral mapping gives
\(\sigma(S)\subseteq p^{-1}(0)\), a contradiction. Since the quotient
map preserves both classes, \(\pi(T)\) witnesses both strict inclusions.

Suppose such a projection exists. Set \(N=PT(I-P)\). Then
\[
 N^2=PT(I-P)PT(I-P)=0,\qquad
 T-N=(I-P)T+P(TP)\in\K(X).
\]
Indeed \(P(TP)\) is compact by hypothesis, as is \((I-P)T\).
It follows that \(\pi(N)=\pi(T)\), which would give a square-zero
lift of \(\pi(T)\).
\end{proof}

After Corollary~7 of \cite{Han}, Han, Lee and Lee ask whether
their equalities (6.2) and (7.1) hold on Banach spaces. The two
strict inclusions above give negative answers. More explicitly,
the implication from power compactness to a sum of a nilpotent and
a compact operator fails already for \(T^2\in\A(X)\). It fails
even if the order of the nilpotent is left arbitrary. Likewise
\(T\) is polynomially compact and cannot be the sum of an algebraic
operator and a compact operator. Compare the Hilbert-space structure
theorem of Olsen \cite{Olsen} and \cite[Theorem~1, Lemma~5 and
Corollary~6]{Han}.

Han, Lee and Lee state Olsen's projection lemma in
\cite[Lemma~4]{Han} and refer to \cite[Theorem~2.3]{Olsen}.
The lemma concerns a pair \(A,B\) with \(AB\) compact.
It gives a projection \(P\) with \(AP\) and \((I-P)B\) compact on
Hilbert space. Taking \(A=B=T\) answers the general Banach-space
question raised in \cite[Section~3, before Question~3]{Dehici18}.
Question~3 itself concerns two specified spaces and is not settled
by this example.

The essential norm is
\(\|D\|_{\mathrm e}=\|\pi(D)\|=\inf_{K\in\K(X)}\|D+K\|\).
The Banach-space version of Olsen's norm question \cite{LS} asks
whether for a prescribed \(S\) and polynomial \(p\) one can find
\(K\in\K(X)\) with \(\|p(S+K)\|=\|p(S)\|_{\mathrm e}\).
For \(p(z)=z^2\) and \(S=T\), Proposition~\ref{prop:inf} gives
\[
 \|p(T)\|_{\mathrm e}=0
 =\inf_{F\in\F(X)}\|p(T+F)\|
 <\|p(T+K)\|\qquad(K\in\K(X)).
\]
Thus even for this monomial the essential norm is approached by
finite-rank perturbations and is attained by no compact perturbation.

The resolvent of \(\pi(T)\) is the map \(z\mapsto(z1-\pi(T))^{-1}\) on
\(\C\setminus\sigma(\pi(T))\). A pole of order \(m\) at zero means that
multiplication by \(z^m\) gives a holomorphic extension to zero with
nonzero value there. An operator \(S\) is \emph{B-Fredholm} if
for some \(n\ge0\) the space \(\ran S^n\) is closed and the
restriction of \(S\) to this space is Fredholm. It is
\emph{generalized Drazin invertible} if there is a bounded \(D\)
with \(SD=DS\), \(DSD=D\), and \(S-S^2D\) quasinilpotent.

\begin{corollary}\label{cor:pole}
The resolvent of \(\pi(T)\) has a pole of order two at zero.
For every lift \(S\) of \(\pi(T)\) and every \(n\ge2\),
\(\ran S^n\) is infinite dimensional and is not closed.
No lift is B-Fredholm or generalized Drazin invertible.
\end{corollary}

\begin{proof}
Since \(\pi(T)^2=0\ne\pi(T)\), we have
\[
 (z1-\pi(T))^{-1}=z^{-1}1+z^{-2}\pi(T)\qquad(z\ne0).
\]
For any lift \(S=T+K\) we have
\(S^2=T^2+TK+KT+K^2\in\K(X)\).
For each nonzero eigenvalue \(\lambda\) of \(S\), choose an eigenvector
\(x_\lambda\ne0\). For every \(n\ge1\),
\[
 x_\lambda=S^n(\lambda^{-n}x_\lambda)\in\ran S^n .
\]
Eigenvectors belonging to distinct eigenvalues are linearly
independent. By Proposition~\ref{prop:inf}, each range is therefore
infinite dimensional. If \(n\ge2\), the operator \(S^n=S^{n-2}S^2\)
is compact. A closed range would make \(S^n\colon X\to\ran S^n\)
a compact surjection onto an infinite-dimensional Banach space.
This is impossible by the open mapping theorem, since a multiple
of the image of the unit ball would contain the unit ball of the range.

Suppose now that \(S\) is B-Fredholm. For some \(n\ge0\) the space
\(M=\ran S^n\) is closed and \(S|_M\) is Fredholm. We have just seen
that \(M\) is infinite dimensional, also when \(n=0\) since \(M=X\)
in that case. The square \((S|_M)^2=S^2|_M\) would be both Fredholm
and compact on \(M\). Its class in \(\Cal(M)\) would be invertible
by Atkinson's theorem and equal to zero, a contradiction.

Finally \(0\in\acc\sigma(S)\) excludes
generalized Drazin invertibility by \cite[Theorem~4.2]{Koliha}.
\end{proof}

This disproves the Banach-space analogue of
\cite[Corollary~3.2, (1) \(\Rightarrow\) (2)]{BZ}.
The Banach-space theorem in \cite[Theorem~3.1]{BZ} allows a
power-compact summand. Here \(T\) itself is power compact.

The \emph{ascent} and \emph{descent} of \(D\) are the least integers
\(n\ge0\) for which \(\ker D^n=\ker D^{n+1}\) and
\(\ran D^n=\ran D^{n+1}\), respectively, with value \(+\infty\)
if there is no such integer. A Browder operator is a Fredholm
operator of finite ascent and descent. Its associated spectrum is
\[
 \sigma_{\mathrm B}(S)=\{z\in\C:zI-S\text{ is not Browder}\}.
\]
Following Berkani \cite[Definition~4.1]{Berkani}, \(S\) has a
\emph{generalized Riesz resolvent} if for some \(z\notin\sigma(S)\)
a nonzero polynomial in \((S-zI)^{-1}\) is Riesz.
On Hilbert space \cite[Theorem~4.7]{Berkani} gives, in particular,
a decomposition with a diagonal term having spectrum
\(\sigma_{\mathrm B}(S)\). We consider the weaker requirement that the
eigenvectors of the diagonal term have dense linear span.

\begin{corollary}\label{cor:diagonal}
The operator \(T\) has a generalized Riesz resolvent. There is no
decomposition
\[
 T=K+Q+D,\qquad K\in\K(X),\quad Q\text{ is quasinilpotent},\quad
 \sigma(D)=\sigma_{\mathrm B}(T)
\]
in which the eigenvectors of \(D\) have dense linear span.
\end{corollary}

\begin{proof}
For \(z\notin\sigma(T)\) we have \(z\ne0\) and
\[
 \pi\big((T-zI)^{-1}+z^{-1}I\big)=-z^{-2}\pi(T).
\]
Indeed, in the Calkin algebra
\((\pi(T)-z1)^{-1}=-z^{-1}1-z^{-2}\pi(T)\) since \(\pi(T)^2=0\).
The square of \(-z^{-2}\pi(T)\) vanishes. Consequently \(((T-zI)^{-1}+z^{-1}I)^2\)
is compact, which is stronger than required.
For \(z\ne0\) in the spectrum, \(zI-T\) is nilpotent on the
finite-dimensional range of \(P_z(T)\) and invertible on its
complement \(\ker P_z(T)\). Thus its kernels and ranges stabilize.
At zero \(T\) is not Fredholm, since \(\pi(T)\) is nilpotent.
Hence \(\sigma_{\mathrm B}(T)=\{0\}\). Every eigenvector of \(D\)
would therefore belong to \(\ker D\), giving \(D=0\) by density.
This would leave a West decomposition of \(T\).
\end{proof}

\subsection{Smyth decomposition}
Let \(\Iness(X)\) be the ideal of Fredholm perturbations, also called
inessential operators. Thus \(D\in\Iness(X)\) if \(R+D\) is Fredholm for
every Fredholm \(R\). A Smyth decomposition is a sum of a Fredholm
perturbation and a quasinilpotent operator \cite[Definition~1.3]{DB}.

\begin{corollary}\label{cor:smyth}
There is a strictly singular and strictly cosingular Riesz operator
with a Smyth decomposition and no West decomposition. Moreover,
\(\Iness(X)\) does not belong to the family of closed two-sided ideals
of \(\Lop(X)\) all of whose elements admit a West decomposition.
\end{corollary}

\begin{proof}
Proposition~\ref{prop:ideal} gives
\(\Gamma_2(X)\subseteq\Iness(X)\). In particular \(T=Uq\) belongs
to \(\Iness(X)\). Thus \(T\) admits a Smyth decomposition, since
the zero operator is quasinilpotent.
Proposition~\ref{prop:inf} rules out a West decomposition.

Let \(\mathcal J\) be a two-sided ideal all of whose elements admit
a West decomposition, as in \cite[Question~1]{DB}.
For \(D\in\mathcal J\) and \(A\in\Lop(X)\), the operator \(AD\) also
belongs to \(\mathcal J\), so \(\pi(AD)\) is quasinilpotent.
If \(R\) is Fredholm, choose \(A\) with \(\pi(A)=\pi(R)^{-1}\).
Then
\[
 \pi(R+D)=\pi(R)\big(1+\pi(AD)\big)
\]
is invertible. Hence \(\mathcal J\subseteq\Iness(X)\). Since \(T\in\Iness(X)\), the ideal \(\Iness(X)\) itself does not
have this property.
\end{proof}

This settles the converse asked after \cite[Definition~1.3]{DB}
for an individual Riesz operator. The conjecture of Smyth asks whether
\emph{every} Riesz operator has a Smyth decomposition. Our operator
has one. We have excluded the proposed maximal element in
\cite[Question~1]{DB}, leaving the existence of a different maximal
element undecided. In \cite[Question~5]{DB} the hypothesis is that
\emph{all} Riesz operators on the given space have West decompositions.
Here that hypothesis fails.

\subsection{Restrictions, quotients and direct sums}
Let \(M\) be a closed invariant subspace of a bounded operator \(S\)
on \(X\). The restriction acts on \(M\), and the induced operator
on \(X/M\) sends \(x+M\) to \(Sx+M\). Even when these two operators
are compact, the original operator need not have a West decomposition.

We now take any diagonal contraction \(B=\diag(b_j)\) in
Proposition~\ref{prop:model} with real entries, \(b_j\to0\) and
\(\sum_j|b_j|^2=\infty\). This includes the three choices of diagonal
used in Theorems~\ref{th:power}--\ref{th:blocks}.
As before, \(H=\ell_2\), \(qU=B\) and \(T=Uq\).

\begin{proposition}\label{prop:restriction}
For \(M=\ran T\) the space \(M\) is closed and isometric to \(\ell_2\).
The restriction \(T|_M\) is approximable, and the induced operator on
\(X/M\) is zero. For every \(K\in\K(X)\) we have
\[
 \lim_{N\to\infty}
 \frac{\sum_{j=1}^N\|(T-K)Ue_j\|^2}{\sum_{j=1}^N |b_j|^2}=1 .
\]
In particular no compact operator on \(X\) agrees with \(T\) on \(M\).
The operator \(T\oplus0_{\ell_2}\) on
\(X\oplus_2\ell_2\) differs from a square-zero operator by an
approximable operator.
\end{proposition}

\begin{proof}
Surjectivity of \(q\)
gives \(M=UH\), which is closed since \(U\) is an isometry.
We have \(TU=UB\), so \(T|_M=UBU^{-1}\) on \(M\).
The diagonal truncations of \(B\) give finite-rank approximants.
Since \(TX\subseteq M\), the quotient operator vanishes.

Fix \(K\in\K(X)\) and put
\[
 d_N=\Big(\sum_{j=1}^N|b_j|^2\Big)^{1/2}.
\]
Since \(TUe_j=b_jUe_j\), we have
\[
 \|(TUe_j)_{j\le N}\|_{\ell_2^N(X)}=d_N.
\]
It remains to show that \(\|(KUe_j)_{j\le N}\|_{\ell_2^N(X)}=o(d_N)\).

Proposition~\ref{prop:compact} gives \(K=C_Kq+LA\), with \(C_K\)
compact and \(A\colon X\to G\) absolutely \(2\)-summing for a
Hilbert space \(G\). In particular,
\[
 KUe_j=b_j C_Ke_j+LAUe_j .
\]
The sequence \((e_j)\) is weakly null in \(H\), so \(\|C_Ke_j\|\to0\).
Given \(\epsilon>0\), choose \(m\) so that \(\|C_Ke_j\|\le\epsilon\)
for \(j>m\). Then for \(N>m\),
\[
 \sum_{j=1}^N |b_j|^2\|C_Ke_j\|^2
 \le \sum_{j=1}^m|b_j|^2\|C_Ke_j\|^2+\epsilon^2 d_N^2 .
\]
Divide by \(d_N^2\), which tends to infinity. Let \(N\to\infty\)
and then \(\epsilon\downarrow0\). The left-hand side before division
is therefore \(o(d_N^2)\).

For the second term, \(AU\) is Hilbert--Schmidt by \eqref{hs}. Thus
\[
 \sum_{j=1}^N\|LAUe_j\|^2
 \le\|L\|^2\|AU\|_{\HS}^2<\infty
\]
with a bound independent of \(N\). The triangle inequality gives
\((\sum_{j=1}^N\|KUe_j\|^2)^{1/2}=o(d_N)\). Applying the reverse
triangle inequality in \(\ell_2^N(X)\), we get
\[
 \left|\Big(\sum_{j=1}^N\|(T-K)Ue_j\|^2\Big)^{1/2}-d_N\right|
 \le\Big(\sum_{j=1}^N\|KUe_j\|^2\Big)^{1/2}=o(d_N).
\]
Dividing by \(d_N\) and squaring proves the limit. If \(K\) agreed
with \(T\) on \(M\), every term of the numerator would vanish.

For the direct sum it suffices to cancel \(qU\) in the reversed
product. Choose \(r_j\in\C\) with \(r_j^2=b_j\). Then
\(|r_j|=|b_j|^{1/2}\to0\), so \(R=\diag(r_j)\) is compact and
\(R^2=B\). Put
\[
 N=\begin{pmatrix}U\\R\end{pmatrix}
       \begin{pmatrix}q&-R\end{pmatrix}.
\]
The reverse product is \(qU-R^2=0\), so \(N^2=0\).
Furthermore,
\[
 (T\oplus0_H)-N=\begin{pmatrix}0&UR\\-Rq&R^2\end{pmatrix}.
\]
Replacing \(R\) by its finite diagonal truncations in the matrix
on the right gives finite-rank maps converging in norm.
\end{proof}

For \(b_j=j^{-1/2}\), Proposition~\ref{prop:inf} excludes a West
decomposition of \(T\), whereas \(T\oplus0_H\) admits one. Thus
a West decomposition on a direct sum need not pass to a summand.

\section{Reduction to a Hilbert space}\label{sec:reduction}

We factor \(T+K\) through a Hilbert space using estimates for
\(K|_{\ker q}\) and \(qL\), where \(L\) maps a Hilbert space into \(X\).

Inner products are linear in the first variable.

For a finite family \(x=(x_i)_{i=1}^d\) in a Banach space \(E\), put
\[
 w_2(x)=\sup_{\phi\in B_{E^*}}
       \Big(\sum_i|\phi(x_i)|^2\Big)^{1/2}
       =\sup_{\|t\|_2\le1}\Big\|\sum_i t_i x_i\Big\|.
\]
Indeed, for the operator \(L\colon\ell_2^d\to E\) defined by
\(Le_i=x_i\), the Hahn--Banach theorem and Euclidean duality give
\[
 \|L\|
 =\sup_{\|t\|_2\le1}\sup_{\phi\in B_{E^*}}
       \Big|\sum_i t_i\phi(x_i)\Big|
 =\sup_{\phi\in B_{E^*}}\Big(\sum_i|\phi(x_i)|^2\Big)^{1/2}.
\]
In particular \(w_2(x)=\|L\|\).

For \(A\colon E\to F\) the absolutely \(2\)-summing
norm \(\pi_2(A)\) is the least constant in
\begin{equation}\label{defpi}
 \lsq{Ax_i}\le\pi_2(A)w_2(x).
\end{equation}
The operator \(A\) is \emph{absolutely \(2\)-summing} if this constant
is finite; otherwise we set \(\pi_2(A)=+\infty\).

For a compact operator \(D\) between Hilbert spaces its singular
values \(s_j(D)\) are the eigenvalues of \(|D|=(D^*D)^{1/2}\) in nonincreasing order
with multiplicities and zeros appended if needed. We write
\(\Sc_p\) for the Schatten class with norm
\(\|D\|_{\Sc_p}=(\sum_j s_j(D)^p)^{1/p}\), \(1\le p<\infty\).
In particular \(\HS\) is the Hilbert--Schmidt class. For any
orthonormal basis \((e_i)\) of the domain of \(D\),
\(\|D\|_{\HS}^2=\sum_i\|De_i\|^2\). For \(D\ge0\) in the trace class
\(\Sc_1\) one has \(\tr D=\sum_i\ip{De_i}{e_i}\).
A bounded positive operator belongs to \(\Sc_1\) if these sums over
finite orthonormal families are bounded.

The following consequences of Pietsch factorization will be used
with the range of an operator specified in advance
\cite[Chapters~2 and~4]{DJT}.
\begin{enumerate}
\item A \(2\)-summing map on a subspace extends to the whole space
with the same \(2\)-summing norm and the same target space.
For a \(2\)-summing operator \(D\colon E\to F\) one may write
\[
 D=LV,\qquad V\colon E\to G,\qquad L\colon G\to F,\qquad
 \pi_2(V)\le1,\quad\|L\|\le\pi_2(D),
\]
where \(G\) is Hilbert. In the Pietsch representation \(Vx\) is
the function \(\phi\mapsto\phi(x)\) in \(L^2(\mu)\) for a
probability measure \(\mu\) on \(B_{E^*}\), and \(G=\overline{V(E)}\).
In particular
\[
 \sum_i\|Vx_i\|_G^2
 =\int_{B_{E^*}}\sum_i|\phi(x_i)|^2\,d\mu(\phi)\le w_2(x)^2 .
\]
For the extension assertion, let \(E\) be a closed subspace of a Banach
space \(E_1\). The restriction map \(\rho\colon B_{E_1^*}\to B_{E^*}\)
is a weak-star continuous surjection by Hahn--Banach. The measure
\(\mu\) lifts to a probability measure \(\nu\) on \(B_{E_1^*}\) with
\(\rho_*\nu=\mu\): extend the integration functional on
\(\{f\circ\rho:f\in C(B_{E^*})\}\) to \(C(B_{E_1^*})\) with the same
norm and value at the constant function one. Such an extension is
positive and hence is represented by a probability measure.
The evaluation map \(V_1\colon E_1\to L^2(\nu)\) is \(2\)-summing with
\(\pi_2(V_1)\le1\). The pullback by \(\rho\) identifies
\(L^2(\mu)\) isometrically with a closed subspace of \(L^2(\nu)\),
and identifies \(V\) with \(V_1|_E\). Thus \(L\) is defined on
\(\overline{V_1(E)}\) under this identification. Composing \(V_1\)
with the orthogonal projection onto this subspace and then with \(L\)
gives an extension \(\widetilde D\colon E_1\to F\) with
\(\pi_2(\widetilde D)\le\pi_2(D)\). The opposite inequality follows by
restriction to \(E\).
\item If \(A\colon E\to G\) is \(2\)-summing and \(L\colon G'\to E\)
is bounded, with \(G,G'\) Hilbert spaces, then
\begin{equation}\label{hs}
 \|AL\|_{\HS}\le\pi_2(A)\|L\|.
\end{equation}
Indeed, the weak \(2\)-norm of \((Le_i)\) is at most \(\|L\|\) for
every finite orthonormal family in \(G'\).
\end{enumerate}
In the cotype estimates we use the first moment of the Rademacher
sum unless the second moment is written explicitly. We use \((\bigoplus_i E_i)_p\) for the space of families
\((x_i)\), \(x_i\in E_i\), with
\(\|(\|x_i\|)_i\|_{\ell_p}<\infty\), equipped with this norm.

\begin{theorem}\label{th:space}
Let \(H=\ell_2\) and \(B=\diag(b_j)\), where \(b_j\in[-1,1]\).
There are a separable complex Banach space \(X\), an isometry
\(U\colon H\to X\), a contractive surjection \(q\colon X\to H\) and a
contraction \(s\colon\ell_1\to H\) such that \(qU=B\).
\begin{enumerate}
\item For every \(K\in\K(X)\), \(\pi_2(K|_{\ker q})\le C\|K\|\).
\item For each \(x_1,\ldots,x_d\in X\) there are \(h_i\in H\) and
\(a_i\in\ell_1\) such that \(qx_i=Bh_i+sa_i\) and
\begin{equation}\label{radq}
 \lsq{h_i}+\sum_{\nu\ge1}\Big(\sum_i|a_i(\nu)|^2\Big)^{1/2}
 \le C\Rads{x_i}.
\end{equation}
\item Both \(X\) and \(X^*\) have cotype two, and \(X\) contains an
isometric copy of \(\ell_1\).
\end{enumerate}
The constant \(C\) is independent of \(B\) and \(d\).
\end{theorem}

By (i), we can extend \(K|_{\ker q}\) to a \(2\)-summing map \(A\) on
\(X\). Then \(K-A\) vanishes on \(\ker q\), so it factors through
\(q\). This gives a first decomposition of \(K\).

For maps \(L\) into \(X\) we shall deduce from (ii) that
\[
 qL=BD+S,\qquad S\in\HS.
\]
The vectors \(h_i\) in (ii) account for the factor \(D\).
The sum over \(\nu\) will yield the Hilbert--Schmidt estimate for \(S\).

The proof of the theorem occupies
Sections~\ref{sec:extension}--\ref{sec:cotype}.
For the rest of this section, let \(X,U,q,s\) be as above.
Fix \(b_0>0\) such that each \(h\in H\) has a preimage of norm at most
\(b_0\|h\|\) under \(q\). This follows from the open mapping theorem.

\subsection{Compact operators on \texorpdfstring{$X$}{X}}
\begin{lemma}\label{lem:split}
Let \(D\colon X\to Y\) satisfy \(\pi_2(D|_{\ker q})\le C\|D\|\).
There are \(A\colon X\to Y\) and \(C_D\colon H\to Y\) such that
\[
 D=A+C_Dq,\qquad \pi_2(A)+\|C_D\|\le C_0\|D\|,
 \qquad C_0=C+b_0(1+C).
\]
If \(D\) has finite rank, both maps take values in \(DX\).
The hypothesis holds for every compact operator on \(X\) and for
every bounded map from \(X\) to a Hilbert space. For a compact map
into a Hilbert space, both summands can be chosen compact, with
\(2C_0\) in place of \(C_0\).
\end{lemma}

\begin{proof}
Regard \(D|_{\ker q}\) as a map into \(\overline{D(\ker q)}\).
This does not change \(\pi_2(D|_{\ker q})\), since the range norm is unchanged
and Hahn--Banach gives the same weak \(2\)-norm on tuples in \(\ker q\)
whether computed in \(\ker q\) or in \(X\).
The \(2\)-summing extension theorem with target
\(\overline{D(\ker q)}\) gives
\[
 A\colon X\longrightarrow\overline{D(\ker q)},\qquad
 A|_{\ker q}=D|_{\ker q},\qquad \pi_2(A)=\pi_2(D|_{\ker q})\le C\|D\|.
\]
Taking a single vector in \eqref{defpi} gives \(\|A\|\le\pi_2(A)\).
For \(h=qx\), put \(C_Dh=(D-A)x\). This is well defined, since
\[
 qx'=qx\ \Longrightarrow\ x-x'\in\ker q\ \Longrightarrow\ (D-A)(x-x')=0.
\]
If \(qx_i=h_i\), then \(q(x_1+\alpha x_2)=h_1+\alpha h_2\) and
\[
 C_D(h_1+\alpha h_2)=(D-A)(x_1+\alpha x_2)=C_Dh_1+\alpha C_Dh_2.
\]
Choose \(x\) with \(qx=h\) and \(\|x\|\le b_0\|h\|\). Then
\[
 \|C_Dh\|\le b_0(\|D\|+\|A\|)\|h\|
       \le b_0(1+C)\|D\|\|h\|.
\]
If \(DX\) is finite dimensional, it is closed, so
\[
 A(X)\subseteq\overline{D(\ker q)}\subseteq DX,\qquad
 C_D(H)=(D-A)(X)\subseteq DX .
\]
In particular both maps have finite rank in this case.

For compact operators on \(X\) the required bound follows from
Theorem~\ref{th:space}(i).

For \(D\colon X\to G\) with \(G\) Hilbert, fix \(x_1,\ldots,x_d\in\ker q\).
Let \(R\) be the orthogonal projection onto
\(G_0=\spann\{Dx_i:1\le i\le d\}\) and choose a linear isometry
\(J\colon G_0\to UH\). The operator \(JRD\) on \(X\) has finite rank and
norm at most \(\|D\|\). Hence
\[
 \lsq{Dx_i}=\lsq{JRDx_i}\le C\|D\|w_2(x).
\]
This proves the assertion after taking the supremum over families
in \(\ker q\). Only the finite-dimensional span of the \(Dx_i\) had to be
embedded into \(UH\), so no separability assumption on \(G\) is needed.

If \(D\colon X\to G\) is compact and nonzero, orthogonal projection
onto the span of a finite net in \(D(B_X)\) gives finite-rank maps
\(D_m\) with \(\|D-D_m\|\le 2^{-m-2}\|D\|\). Put \(D_0=0\).
Indeed, \(\|D_1\|\le\|D\|+\|D_1-D\|\), and for \(m\ge2\) we have
\(\|D_m-D_{m-1}\|\le\|D_m-D\|+\|D-D_{m-1}\|\). Thus
\[
 \sum_m\|D_m-D_{m-1}\|
 \le\|D\|+2\sum_{m\ge1}\|D_m-D\|\le2\|D\|.
\]
Apply the finite-rank assertion to each difference to obtain
\(D_m-D_{m-1}=A_m+C_mq\) with
\(\sum_m(\pi_2(A_m)+\|C_m\|)\le2C_0\|D\|\).
Thus \(A=\sum_m A_m\) and \(C_D=\sum_m C_m\) are norm limits of
finite-rank maps and are compact. Summing the first \(n\) identities gives
\[
 D_n=\sum_{m=1}^n A_m+\Big(\sum_{m=1}^n C_m\Big)q.
\]
Letting \(n\to\infty\) yields \(D=A+C_Dq\). Passing to the limit
in \eqref{defpi} on each finite family gives
\(\pi_2(A)\le\sum_m\pi_2(A_m)\).
\end{proof}

\begin{proposition}\label{prop:compact}
We have \(\K(X)=\A(X)\), and \(X\) fails the CAP. Moreover, for each
\(K\in\K(X)\) there are a separable Hilbert space \(G\) and compact maps
\(C_K\colon H\to X\), \(L\colon G\to X\), \(A\colon X\to G\) such that
\begin{equation}\label{compfact}
 K=C_Kq+LA,\qquad \pi_2(A)<\infty .
\end{equation}
In particular \(K\) factors through a Hilbert space with both factors compact.
\end{proposition}

\begin{proof}
First apply Lemma~\ref{lem:split} to \(K\), writing \(K=A_0+C'q\).
By Pietsch factorization \(A_0=L_1V_1\) through a Hilbert space with
\(\|L_1\|\|V_1\|\le\pi_2(A_0)\). Write \(C'q=L_2V_2\) with
\(L_2=C'\), \(V_2=q\). For a nonzero product \(L_iV_i\), replace
the factors by \(t_iL_i,t_i^{-1}V_i\), where
\(t_i=(\|V_i\|/\|L_i\|)^{1/2}\). The two new norms are equal
and their product is unchanged. We omit zero products.
On the Hilbert direct sum put
\[
 Vx=(V_1x,V_2x),\qquad L(g,h)=L_1g+L_2h.
\]
Then \(\|V\|^2\le\|V_1\|^2+\|V_2\|^2\) and, by Cauchy--Schwarz,
\(\|L\|^2\le\|L_1\|^2+\|L_2\|^2\). Hence
\[
 K=LV,\qquad \|L\|\|V\|\le\sum_{i=1}^2\|L_i\|\|V_i\|
 \le\pi_2(A_0)+\|C'\|\le C_0\|K\|.
\]
So far only the product \(LV\) is known to be compact. To apply
John's theorem, replace the intermediate Hilbert space by
\(\overline{V(X)}\) and restrict \(L\) to this closed subspace. This space
is still Hilbert and has the AP, since orthogonal projections onto
finite-dimensional subspaces converge uniformly on compact sets.
By John's approximation result
\cite[Remarks~3]{John}, a compact map factoring through a reflexive
space with the AP is approximable. See also the proofs of
\cite[Theorem~2.2]{TWclosed} and \cite[Theorem~3.2]{Wirzenius}. This proves \(\K(X)\subseteq\A(X)\).
The reverse inclusion follows from norm closedness of \(\K(X)\).

To obtain \eqref{compfact} with compact factors, choose \(D_0=0\) and \(D_m\in\F(X)\) with
\(\|D_m-K\|\le 2^{-m-2}\|K\|\) for \(m\ge1\).
Put \(K_m=D_m-D_{m-1}\). Then
\[
 K=\sum_{m\ge1}K_m,\qquad \sum_{m\ge1}\|K_m\|\le2\|K\| .
\]
By Lemma~\ref{lem:split}, \(K_m=A_{0,m}+C_mq\), where \(A_{0,m},C_m\) have
finite rank and
\[
 \sum_m\big(\pi_2(A_{0,m})+\|C_m\|\big)\le 2C_0\|K\| .
\]
Thus \(C_K\coloneqq\sum_m C_m\) is compact.

For \(A_{0,m}\ne0\), Pietsch factorization gives \(A_{0,m}=L_m A_m\) with
\(A_m\) taking values in a Hilbert space, \(\pi_2(A_m)\le1\) and
\(\|L_m\|\le\pi_2(A_{0,m})\). Take the intermediate space to be \(\overline{A_mX}\). Continuity
gives \(L_m(\overline{A_mX})\subseteq\overline{A_{0,m}X}=A_{0,m}X\).
The reverse inclusion follows from \(A_{0,m}=L_mA_m\).
Let \(P\) be the orthogonal projection of this Hilbert space onto
\(G_m=(\ker L_m)^\perp\). Then
\[
 L_mPA_m=L_mA_m,\qquad \pi_2(PA_m)\le\pi_2(A_m).
\]
Indeed, \(L_m(I-P)A_m=0\), and \(\|P\|\le1\) gives the inequality
by \eqref{defpi}. The restriction \(L_m|_{G_m}\) is a bijection onto
\(A_{0,m}X\), so \(\dim G_m=\operatorname{rank} A_{0,m}\).
Replace the factors by
\[
 A_m'=\pi_2(A_{0,m})^{1/2}PA_m,\qquad
 L_m'=\pi_2(A_{0,m})^{-1/2}L_m|_{G_m}.
\]
Retaining the notation \(A_m,L_m\) for the new factors, we have
\[
 \pi_2(A_m)\le\pi_2(A_{0,m})^{1/2},\qquad
 \|L_m\|\le\pi_2(A_{0,m})^{1/2}.
\]
Zero terms may be omitted.

Set \(G=(\bigoplus_m G_m)_2\), \(Ax=(A_mx)_m\) and
\(L(g_m)=\sum_m L_mg_m\). If \(R_n\) is the projection onto the first
\(n\) summands, then
\[
 \|(I-R_n)A\|^2\le\sum_{m>n}\pi_2(A_{0,m}),\qquad
 \|L(I-R_n)\|^2\le\sum_{m>n}\pi_2(A_{0,m}).
\]
For the second estimate use Cauchy--Schwarz on
\(\sum_{m>n}\|L_m\|\|g_m\|\). For the first estimate, if \(\|x\|\le1\), then
\[
 \sum_{m>n}\|A_mx\|^2\le\sum_{m>n}\pi_2(A_m)^2
 \le\sum_{m>n}\pi_2(A_{0,m}).
\]
The right side tends to zero. Since each \(G_m\) is finite
dimensional, \(R_nA\) and \(LR_n\) have finite rank. Thus \(A\)
and \(L\) are compact. For any finite family \(x_i\) we also have
\[
 \sum_i\|Ax_i\|^2
 =\sum_m\sum_i\|A_mx_i\|^2
 \le\Big(\sum_m\pi_2(A_{0,m})\Big)w_2(x)^2 .
\]
This proves \eqref{compfact}, since
\(LA=\sum_m A_{0,m}\).
To obtain two compact factors for \(K\) itself, one must also split
the term \(C_Kq\). Write \(C_K=\sum_m C_m\) as above and let \(P_m\)
project onto \((\ker C_m)^\perp\) in \(H\). For \(c_m=\|C_m\|>0\),
\[
 C_mq=(c_m^{-1/2}C_m|_{P_mH})(c_m^{1/2}P_mq).
\]
Both factors have norm at most \(c_m^{1/2}\), and \(\sum_m c_m<\infty\).
Put
\(G'=(\bigoplus_{m:c_m>0}P_mH)_2\) and define
\[
 V'x=(c_m^{1/2}P_mqx)_m,\qquad
 L'(h_m)=\sum_m c_m^{-1/2}C_mh_m .
\]
Each \(P_mH\) has finite dimension since \(C_m\) has finite rank.
The norms of both tails are at most \((\sum_{m>n}c_m)^{1/2}\).
Thus \(V'\) and \(L'\) are compact, and
\(L'V'=\sum_m C_mP_mq=C_Kq\). The required factorization is
\[
 X\xrightarrow{\ x\mapsto(Ax,V'x)\ }G\oplus_2G'
 \xrightarrow{\ (g,h)\mapsto Lg+L'h\ }X .
\]

To exclude the AP, regard \(X\) as a real Banach space. It and
its real dual have cotype two by Section~\ref{sec:cotype}. Suppose
\(X\) had the AP. Every complex finite-rank operator has finite real
rank, so \(I_X\) would be approximable uniformly on compact subsets
by real finite-rank maps. By Pisier's theorem
\cite[Theorem~3.1]{Pisier}, \(I_X=LV\) through a real Hilbert space.

Let \(u_i\) be the images of the unit vectors in the isometric
copy of real \(\ell_1\) in \(X\). For any choices of signs we have
\(\|\sum_{i=1}^n\ve_i u_i\|=n\). Independence and the Hilbert
space inner product give
\[
 n^2
 \le\|L\|^2\,\E\Big\|\sum_{i=1}^n\ve_i Vu_i\Big\|^2
 =\|L\|^2\sum_{i=1}^n\|Vu_i\|^2
 \le n\|L\|^2\|V\|^2 .
\]
Letting \(n\to\infty\) gives a contradiction.

Finally, if \(X\) had the CAP, for any compact \(M\subset X\) and
\(\epsilon>0\) we could choose \(D\in\K(X)\), then \(F\in\F(X)\), with
\[
 \sup_{x\in M}\|Dx-x\|<\epsilon/2,\qquad
 \|D-F\|<\frac{\epsilon}{2(1+\sup_{x\in M}\|x\|)} .
\]
It would follow that \(\sup_{x\in M}\|Fx-x\|<\epsilon\), contrary to
the failure of the AP.
\end{proof}

The same negative answer to Problem~1.e.9 holds over the reals.
Here we use the real form \(X_{\R}\) in the construction, a closed real
subspace with \(X=X_{\R}+iX_{\R}\) and \(X_{\R}\cap iX_{\R}=\{0\}\).
For a compact real \(K_0\) on \(X_{\R}\),
the map \(a+ib\mapsto K_0a+iK_0b\) is compact on \(X\), since
both coordinate projections are bounded. Restrict finite-rank
approximants to \(X_{\R}\) and take real parts of the images.
This gives norm approximation of \(K_0\) by real finite-rank maps.
As above, Pisier's theorem excludes the AP on \(X_{\R}\), since
\(X_{\R}\) contains real \(\ell_1\) isometrically and both
\(X_{\R},X_{\R}^*\) have cotype two. The approximation argument at
the end of the proof therefore excludes the CAP on \(X_{\R}\) as well.

\subsection{Operators from Hilbert spaces}
\begin{lemma}\label{lem:in}
For any bounded operator \(L\colon G\to X\) from a separable Hilbert
space \(G\), there are maps \(D,S\colon G\to H\) satisfying
\[
 qL=BD+S,\qquad \|D\|+\|S\|_{\HS}\le C_2\|L\|.
\]
If \(L\) is compact, \(D\) can be taken compact.
\end{lemma}

\begin{proof}
Write \(M=qL\). Choose orthonormal vectors \(u_1,\ldots,u_d\) in \(H\)
and put \(z_i=M^*u_i\), \(t^2=\sum_i\|z_i\|^2\).
Apply \eqref{radq} to \(x_i=Lz_i\). Since
\(\E\|\sum_i\ve_i z_i\|^2=t^2\), we obtain
\[
 Mz_i=Bh_i+sa_i,\qquad
 \lsq{h_i}+\sum_\nu\Big(\sum_i|a_i(\nu)|^2\Big)^{1/2}
 \le C\|L\|t.
\]
Our choice of \(z_i\) gives
\[
 t^2=\sum_i\ip{Mz_i}{u_i}
     =\sum_i\ip{h_i}{B^*u_i}+\sum_i\ip{sa_i}{u_i}.
\]
The first sum is bounded in modulus by
\(\lsq{h_i}\lsq{B^*u_i}\). For the second, expand \(a_i\) in the
canonical basis of \(\ell_1\). By Bessel's inequality,
\begin{align*}
 \Big|\sum_i\ip{sa_i}{u_i}\Big|
 &\le\sum_\nu\Big(\sum_i |a_i(\nu)|^2\Big)^{1/2}
                  \Big(\sum_i|\ip{se_\nu}{u_i}|^2\Big)^{1/2}\\
 &\le\sum_\nu\Big(\sum_i|a_i(\nu)|^2\Big)^{1/2},
\end{align*}
because \(\|se_\nu\|\le1\). Consequently
\[
 t^2\le C\|L\|t\Big(1+\lsq{B^*u_i}\Big).
\]
Divide by \(t\) if \(t>0\) and square. With
\(a=2C^2\|L\|^2\) we have, also for \(t=0\),
\begin{equation}\label{pospart}
 \sum_i\ip{(MM^*-aBB^*)u_i}{u_i}\le a .
\end{equation}

Put \(Y=MM^*-aBB^*\) and let \(P_+\) be the spectral projection
of \(Y\) associated with \((0,\infty)\). The positive part \(Y_+\)
equals \(Y\) on \(P_+H\) and is zero on \((I-P_+)H\).
Take an orthonormal basis of \(P_+H\) and complete it by a basis
of \((I-P_+)H\). For every finite set \(J\) of basis vectors in
\(P_+H\), \eqref{pospart} gives
\[
 \sum_{e\in J}\|Y_+^{1/2}e\|^2
 =\sum_{e\in J}\ip{Ye}{e}\le a .
\]
All the remaining terms from \((I-P_+)H\) are zero. Taking the
supremum over \(J\) yields
\[
 \tr Y_+\le a,\qquad \|Y_+^{1/2}\|_{\HS}\le \sqrt a .
\]
Since \(Y=Y_+-Y_-\le Y_+\), we have \(MM^*\le aBB^*+Y_+=RR^*\), where
\(R(h,k)=\sqrt a\,Bh+Y_+^{1/2}k\) on \(H\oplus_2 H\).
Douglas's factorization theorem \cite{Douglas} gives a contraction
\(J=(J_1,J_2)^{\mathsf T}\colon G\to H\oplus_2 H\) with \(M=RJ\).
Take \(D=\sqrt a\,J_1\) and \(S=Y_+^{1/2}J_2\). Since both
components of \(J\) are contractions,
\[
 qL=M=BD+S,\qquad \|D\|\le\sqrt a,\qquad
 \|S\|_{\HS}\le\|Y_+^{1/2}\|_{\HS}\|J_2\|\le\sqrt a .
\]

If \(L\) has finite rank, precompose \(D\) and \(S\) with the projection
onto \((\ker L)^\perp\). This preserves the identity, does not increase
the norms and makes both maps finite rank. Now let \(L\ne0\) be compact.
For orthogonal finite-rank projections \(R_n\to I_G\) strongly,
\(\|L-LR_n\|=\|(I-R_n)L^*\|\to0\) by compactness of \(L^*\).
Choose a subsequence for which
\(\|L-LR_{n_m}\|\le 2^{-m-2}\|L\|\).
Take successive differences, starting at zero. This gives
\(L=\sum_m L_m\) with \(L_m\) of finite rank and
\(\sum_m\|L_m\|\le2\|L\|\).
Write \(qL_m=BD_m+S_m\) by the finite-rank case.
Then \(D=\sum_m D_m\) converges in operator norm and
\(S=\sum_m S_m\) in Hilbert--Schmidt norm. In particular \(D\) is compact.
A factor of two in \(C_2\) covers this case.
\end{proof}

\subsection{Operators factoring through Hilbert spaces}
From now on assume that \(B\) is compact.
An operator is \emph{strictly singular} if it is bounded below on no
infinite-dimensional closed subspace. It is \emph{strictly cosingular} if
no quotient of its codomain onto an infinite-dimensional space makes
the resulting composition surjective.

\begin{proposition}\label{prop:ideal}
For the space \(X\) of Theorem~\ref{th:space} we have
\[
 \Gamma_2(X)\Gamma_2(X)\subseteq\A(X)=\K(X),\qquad
 \Gamma_2(X)\subseteq\Iness(X).
\]
Every operator in \(\Gamma_2(X)\) is strictly singular and strictly
cosingular. The image \(\pi(\Gamma_2(X))\) is a square-zero ideal
contained in the Jacobson radical of \(\Cal(X)\).
\end{proposition}

\begin{proof}
Let \(V\colon X\to G_1\) and \(L\colon G_2\to X\) be bounded, where
\(G_1,G_2\) are separable Hilbert spaces. Lemmas~\ref{lem:split}
and~\ref{lem:in} give
\[
 V=A+C_Vq,\qquad qL=BD+S,\qquad
 VL=AL+C_VBD+C_VS .
\]
The first and last terms are Hilbert--Schmidt by \eqref{hs} and the
ideal property of \(\HS\). The middle term is compact. Hence \(VL\)
is compact. If \(D_i=L_iV_i\in\Gamma_2(X)\), the intermediate Hilbert
spaces may be replaced by \(\overline{V_iX}\), which are separable.
Then \(D_1D_2=L_1(V_1L_2)V_2\) is compact. This proves the first inclusion
and the square-zero assertion.

For \(D\in\Gamma_2(X)\), \(A\in\Lop(X)\), we have \(AD\in\Gamma_2(X)\).
Hence \(\pi(AD)^2=0\), and
\[
 (1+\pi(A)\pi(D))^{-1}=1-\pi(A)\pi(D).
\]
In a unital algebra the Jacobson radical consists of the elements
\(d\) for which \(1+bd\) is invertible for every \(b\) in the algebra.
Since \(\pi\) is onto, the identity above gives this criterion with
\(d=\pi(D)\). For a Fredholm \(R\), take \(A\) with
\(\pi(A)=\pi(R)^{-1}\). It follows that
\(\pi(R+D)=\pi(R)(1+\pi(A)\pi(D))\) is invertible, so \(D\in\Iness(X)\).

If \(V\) were bounded below on an infinite-dimensional closed subspace
\(M\), its range \(V(M)\) would be closed. Taking
\(L=(V|_M)^{-1}\colon V(M)\to X\) would make \(VL\) the inclusion of
\(V(M)\) in \(G_1\). This inclusion cannot be compact.
Thus \(V\) is strictly singular.

Next suppose \(Q\colon X\to Y\) is a quotient map and \(QL\) is onto.
Let \(G_0=(\ker QL)^\perp\). Then \(QL|_{G_0}\colon G_0\to Y\) is an
isomorphism. Put \(V=(QL|_{G_0})^{-1}Q\). The compact map \(VL\)
restricts to the identity on \(G_0\). Thus \(G_0\), and hence \(Y\),
is finite dimensional. This proves strict cosingularity of \(L\).
Finally, if \(LV\) were bounded below on an infinite-dimensional
subspace, then \(\|LVx\|\le\|L\|\|Vx\|\) would give the same property
for \(V\). If \(QLV\) were onto an infinite-dimensional quotient, so
would be \(QL\). Thus the two conclusions pass to \(LV\).
\end{proof}

\subsection{The spectrum of \texorpdfstring{$T+K$}{T+K}}
Eigenvalues in this proposition are counted with algebraic multiplicity.

\begin{proposition}\label{prop:model}
Set \(T=Uq\). Then \(T\) is noncompact, \(T^2\in\A(X)\),
\(\lambda(T)=\lambda(B)\), and \(T\) is strictly singular and strictly
cosingular. For each \(K\in\K(X)\) there are a separable Hilbert
space \(G\) and operators \(W\in\K(H\oplus_2 G)\),
\(S_0\in\HS(H\oplus_2 G)\) such that
\begin{equation}\label{model}
 \lambda(T+K)=\lambda(M),\qquad M=(B\oplus0)(I+W)+S_0 .
\end{equation}
\end{proposition}

\begin{proof}
Since \(q(B_X)\supseteq b_0^{-1}B_H\) and \(U\) is isometric, \(Uq\)
is noncompact. Diagonal truncations of \(B\) show that \(T^2=UBq\)
is approximable. Each \(T+K\) has compact square and is therefore
Riesz. The two singularity assertions follow from
Proposition~\ref{prop:ideal}.

Write \(K=C_Kq+LA\) as in \eqref{compfact}. We put the two compact
maps \(C_K,L\) into a single row \(R\colon H\oplus_2G\to X\),
\(R(h,g)=C_Kh+Lg\). Define
\[
 \alpha(h,g)=Uh+R(h,g),\qquad \beta x=(qx,Ax).
\]
Then \(\alpha\beta=T+K\). Lemma~\ref{lem:in} applied to \(R\) gives
\(qR=BD+S\) with \(D\) compact and \(S\) Hilbert--Schmidt.
Consequently
\[
 \beta\alpha(h,g)
 =\big(Bh+BD(h,g)+S(h,g),\,A\alpha(h,g)\big).
\]
Thus \(\beta\alpha\) has the form in \eqref{model}, with
\[
 W(h,g)=(D(h,g),0),\qquad S_0(h,g)=(S(h,g),A\alpha(h,g)).
\]
In fact \(A\alpha\) is Hilbert--Schmidt by \eqref{hs}, since
\(\pi_2(A)<\infty\). For any orthonormal basis \((v_i)\) of
\(H\oplus_2G\),
\[
 \sum_i\|S_0v_i\|^2=\sum_i\|Sv_i\|^2+\sum_i\|A\alpha v_i\|^2
 \le\|S\|_{\HS}^2+\pi_2(A)^2\|\alpha\|^2.
\]
Thus \(S_0\) is Hilbert--Schmidt. Also \(W\) is compact because it
is the composition of \(D\) with the inclusion into the first summand.

It remains to check algebraic multiplicities. For \(z\ne0\) put
\[
 E_z=\bigcup_{k\ge1}\ker(\alpha\beta-zI)^k,\qquad
 F_z=\bigcup_{k\ge1}\ker(\beta\alpha-zI)^k .
\]
These generalized eigenspaces are the ranges of the corresponding
Riesz projections when \(z\) is a spectral point and zero otherwise.
They are finite dimensional, since \(\alpha\beta\) is Riesz and
\(\beta\alpha\) is compact.
Since
\[
 (\beta\alpha-zI)^k\beta=\beta(\alpha\beta-zI)^k,\qquad
 (\alpha\beta-zI)^k\alpha=\alpha(\beta\alpha-zI)^k ,
\]
we have \(\beta E_z\subseteq F_z\) and \(\alpha F_z\subseteq E_z\).
If \(x\in E_z\) and \(\beta x=0\), choose \(k\) with
\((\alpha\beta-zI)^kx=0\). As \(\alpha\beta x=0\), this gives
\((-z)^kx=0\), whence \(x=0\). Thus \(\dim E_z\le\dim F_z\).
For \(y\in F_z\) with \(\alpha y=0\) the same computation gives
\((-z)^ky=0\) for some \(k\), so \(\dim F_z\le\dim E_z\).
This proves equality with algebraic multiplicity. Applying the same argument to \(U,q\)
gives \(\lambda(T)=\lambda(B)\).
\end{proof}

\section{Eigenvalue estimates}\label{sec:spectra}

Let \(B_0=B\oplus0\) on a separable Hilbert space \(\HH\) and write
\begin{equation}\label{R}
 M=B_0+R,\qquad R=B_0W+S_0,\qquad W\in\K(\HH),\quad S_0\in\HS(\HH).
\end{equation}
For the singular values we use the standard inequalities \cite{Simon}
\begin{equation}\label{sn}
 s_{i+j-1}(C+D)\le s_i(C)+s_j(D),\qquad
 s_j(LDV)\le\|L\|s_j(D)\|V\|.
\end{equation}

The perturbation \(R\) need not be self-adjoint. To compare the
eigenvalues of \(M\) with the singular values of \(B_0\), we use a
Schur basis of a compression of \(M\). In this basis the entire
strictly upper triangular part is determined by the skew-adjoint
part of the perturbation.

Let \(P_n\) be finite-rank orthogonal projections increasing strongly
to the identity and commuting with the compact self-adjoint operator
\(B_0\). Such projections are obtained from an eigenbasis including a
basis of \(\ker B_0\). Let \(M_n,B_n,R_n\) be the compressions to
\(P_n\HH\). In an orthonormal basis in which \(M_n\) is upper triangular,
let \(D_n\) be its diagonal part and \(\Upp_n\) strict upper triangular
truncation. Then
\[
 M_n-D_n=\Upp_n(M_n-M_n^*)=\Upp_n(R_n-R_n^*).
\]
Indeed on an entry \((i,j)\) with \(i<j\) the adjoint
\(M_n^*\) vanishes, so the \((i,j)\) entry of \(M_n-M_n^*\)
is that of \(M_n\). The diagonal and lower entries are discarded
by \(\Upp_n\). The contribution of \(B_n\) to \(M_n-M_n^*\) is
zero because \(B_n=B_n^*\). Subtracting \(B_n\) from
\(D_n=M_n-\Upp_n(R_n-R_n^*)\) gives
\begin{equation}\label{schur}
 D_n-B_n=\Phi_n(R_n),\qquad
 \Phi_n(Y)=Y-\Upp_n(Y-Y^*).
\end{equation}
By the classical bound for triangular projection
\cite[Theorem~2.5]{AJPR}, applied to counting measure and with the
order of the basis reversed if necessary, we have
\begin{equation}\label{unif}
 \|\Phi_n(Y)\|_{\Sc_u}\le C_u\|Y\|_{\Sc_u}
 \qquad(1<u<\infty).
\end{equation}
More explicitly, if \(c_u\) bounds the norm of \(\Upp_n\) on
\(\Sc_u\), then
\[
 \|\Phi_n(Y)\|_{\Sc_u}
 \le\|Y\|_{\Sc_u}+c_u(\|Y\|_{\Sc_u}+\|Y^*\|_{\Sc_u})
 =(1+2c_u)\|Y\|_{\Sc_u}.
\]
Thus the constants are independent of both \(n\) and the Schur basis.
The maps \(\Phi_n\) are real linear, which suffices for all the
decompositions below.

For each fixed \(j\) we have
\begin{equation}\label{coord}
 s_j(B_n)\longrightarrow s_j(B_0),\qquad
 s_j(D_n)=|\lambda_j(M_n)|\longrightarrow|\lambda_j(M)|.
\end{equation}
Indeed, the compressions extended by zero converge in norm to the
original compact operators. For \(M\), for example,
\[
 \|M-P_nMP_n\|\le\|(I-P_n)M\|+\|(I-P_n)M^*\|\longrightarrow0 .
\]
The first assertion of \eqref{coord} follows from
\(|s_j(B_n)-s_j(B_0)|\le\|B_n-B_0\|\).
For the second, use the Riesz projections of \eqref{rieszint}.
Now take \(t>0\) such that \(\{|z|=t\}\) misses
\(\sigma(M)\). Choose \(t_1>\max(t,\|M\|+1)\). The spectral projection of
\(M\) for \(t<|z|<t_1\) is the difference of the two resolvent
integrals on \(|z|=t_1\) and \(|z|=t\), divided by \(2\pi i\).
Under norm convergence these projections converge in norm and have
the same rank for all large \(n\) \cite[Chapter~IV, Theorem~3.16]{Kato}.
It follows that
\[
 \#\{i:|\lambda_i(M_n)|>t\}=\#\{i:|\lambda_i(M)|>t\}
\]
eventually. Put \(b=|\lambda_j(M)|\). If \(b>0\), choose
\(0<t_-<b<t_+\) with both circles disjoint from \(\sigma(M)\).
There are at least \(j\) eigenvalues of modulus \(>t_-\) and
at most \(j-1\) of modulus \(>t_+\). The same counts hold for
\(M_n\) for all large \(n\). Hence
\(t_-<|\lambda_j(M_n)|\le t_+\). Let \(t_-\) increase to \(b\)
and \(t_+\) decrease to \(b\). If \(b=0\), only the upper bound
is needed and \(t_+\) can be chosen arbitrarily small. This proves
\eqref{coord} without selecting an order among eigenvalues of equal
modulus.

\subsection{Eigenvalue asymptotics}
\begin{lemma}\label{lem:power}
Let \(B_0\) be compact and self-adjoint, and \(R\) compact.
If \(1<p<\infty\), \(s_j(B_0)\sim c j^{-1/p}\), \(c>0\), and
\(s_j(R)=o(j^{-1/p})\), then
\[
 |\lambda_j(B_0+R)|\sim c j^{-1/p}.
\]
\end{lemma}

\begin{proof}
Put \(e_j=\sup_n s_j(D_n-B_n)\). We first show that
\(e_j=o(j^{-1/p})\). Fix
\(1<u<p<v<\infty\). Split a singular value decomposition of \(R_n\)
after \(m\) terms, writing \(R_n=Y_{n,m}+Z_{n,m}\). By \eqref{sn},
\begin{align}
 \|Y_{n,m}\|_{\Sc_u}
 &\le\Big(\sum_{i\le m}s_i(R)^u\Big)^{1/u}
     =o(m^{1/u-1/p}),\label{head}\\
 \|Z_{n,m}\|_{\Sc_v}
 &\le\Big(\sum_{i>m}s_i(R)^v\Big)^{1/v}
     =o(m^{1/v-1/p}).\label{tail}
\end{align}
To check both little-\(o\) estimates, fix \(\epsilon>0\) and take \(i_0\) such that
\(s_i(R)\le\epsilon i^{-1/p}\) for \(i>i_0\).
Since \(u/p<1<v/p\), comparison with integrals gives
\[
 \sum_{i=1}^m i^{-u/p}
 \le 1+\int_1^m x^{-u/p}\,dx\le C_{u,p}m^{1-u/p},
 \quad
 \sum_{i>m} i^{-v/p}\le\int_m^\infty x^{-v/p}\,dx
 =\frac{m^{1-v/p}}{v/p-1}.
\]
When \(m\ge i_0\), the sums in \eqref{head} and \eqref{tail} satisfy
\begin{align*}
 m^{u/p-1}\sum_{i\le m}s_i(R)^u
 &\le m^{u/p-1}\sum_{i\le i_0}s_i(R)^u+C_{u,p}\epsilon^u,\\
 m^{v/p-1}\sum_{i>m}s_i(R)^v&\le C_{v,p}\epsilon^v .
\end{align*}
Since \(u/p-1<0\), letting \(m\to\infty\) and then
\(\epsilon\downarrow0\) gives both estimates, uniformly in \(n\).

By \eqref{schur}, \eqref{unif} and \(s_m(Y)\le m^{-1/u}\|Y\|_{\Sc_u}\),
\begin{align*}
 s_{2m-1}(D_n-B_n)
 &\le s_m(\Phi_n(Y_{n,m}))+s_m(\Phi_n(Z_{n,m}))\\
 &\le C_u m^{-1/u}\|Y_{n,m}\|_{\Sc_u}
       +C_v m^{-1/v}\|Z_{n,m}\|_{\Sc_v}
 =o(m^{-1/p}).
\end{align*}
The bounds on both sums involve only \(R\), so taking the
supremum over \(n\) gives \(e_{2m-1}=o(m^{-1/p})\). Since
\(0\le e_{2m}\le e_{2m-1}\), the estimate holds at every index.
Thus the estimate for \(e_j\) is independent of the compression dimension.

For \(1\le k<j\), apply \eqref{sn} to \(B_n=D_n+(B_n-D_n)\)
and \(D_n=B_n+(D_n-B_n)\) to obtain
\[
 s_{j+k-1}(B_n)\le s_j(D_n)+e_k,\qquad
 s_j(D_n)\le s_{j-k+1}(B_n)+e_k .
\]
With \(j,k\) fixed, let \(n\to\infty\) in these inequalities.
By \eqref{coord},
\[
 s_{j+k-1}(B_0)-e_k\le|\lambda_j(M)|
       \le s_{j-k+1}(B_0)+e_k.
\]
Let \(k=\lfloor\theta j\rfloor\) with \(0<\theta<1\).
Since \(j^{1/p}e_k=(j/k)^{1/p} k^{1/p}e_k\to0\), we have
\begin{align*}
 c(1+\theta)^{-1/p}
 &\le\liminf_j j^{1/p}|\lambda_j(M)|\\
 &\le\limsup_j j^{1/p}|\lambda_j(M)|
 \le c(1-\theta)^{-1/p}.
\end{align*}
Letting \(\theta\downarrow0\) proves the claim.
\end{proof}

\begin{proof}[Proof of Theorem~\ref{th:power}]
Apply Theorem~\ref{th:space} to \(B=\diag(b_j)\).
Propositions~\ref{prop:compact}, \ref{prop:ideal} and~\ref{prop:model}
give all the assertions except \eqref{mainlaw}. Fix \(K\in\K(X)\)
and use \eqref{model} and \eqref{R}. Here \(s_j(B_0)=b_j\).
For \(\epsilon>0\), choose \(W_f\) of rank \(m\) with
\(\|W-W_f\|<\epsilon\). By \eqref{sn},
\[
 s_{j+m}(B_0W)\le s_j\big(B_0(W-W_f)\big)\le\epsilon b_j.
\]
Since \(m\) is fixed, \(\limsup_i i^{1/p}s_i(B_0W)\le c\epsilon\).
Hence \(s_j(B_0W)=o(j^{-1/p})\). Also
\[
 j s_j(S_0)^2\le 2\sum_{i=\lceil j/2\rceil}^j s_i(S_0)^2
 \longrightarrow0 .
\]
Since \(p\ge2\), it follows that \(s_j(S_0)=o(j^{-1/p})\).
For \(n=2j-1\) or \(2j\), we have
\[
 n^{1/p}s_n(R)\le (2j)^{1/p}
 \big(s_j(B_0W)+s_j(S_0)\big)\longrightarrow0 .
\]
Therefore Lemma~\ref{lem:power} applies. By \eqref{model},
\(|\lambda_j(T+K)|=|\lambda_j(M)|\sim cj^{-1/p}\sim b_j\).
\end{proof}

\subsection{Eigenvalue summability}
The previous comparison moves the index \(j\) by a fixed fraction of
\(j\). For an irregular sequence this need not be a small change. We
instead compare two norms of the entire sequence.

Fix \(2\le p<s<r<\infty\). For \(Y\in\Sc_r\) and \(t\ge1\), let
\begin{equation}\label{knorm}
 \nu_t(Y)=\inf_{Y=Y_1+Y_2}
 \big(\|Y_1\|_{\Sc_p}+t\|Y_2\|_{\Sc_r}\big),
 \quad Y_1\in\Sc_p,\quad Y_2\in\Sc_r .
\end{equation}
This is the usual \(K\)-functional for the indicated pair of Schatten
classes. For fixed \(t\) it is a unitarily invariant norm satisfying
\[
 \|Y\|_{\Sc_r}\le\nu_t(Y)\le t\|Y\|_{\Sc_r},\qquad
 \nu_t(LYV)\le\|L\|\nu_t(Y)\|V\|.
\]
Indeed, the first bound follows from \(\|Y_1\|_{\Sc_r}\le\|Y_1\|_{\Sc_p}\).
For the second take \(Y_1=0\). Composing both terms of a decomposition
gives the ideal estimate, and adding decompositions gives the triangle
inequality. Applying the ideal estimate to an isometric inclusion and
to its adjoint shows that adding zero summands leaves \(\nu_t\)
unchanged.

\begin{proposition}\label{prop:lp}
Let \(B=\diag(b_j)\) be a real diagonal contraction with
\(b\in\ell_s\), \(2<s<\infty\). For \(T\) from Proposition~\ref{prop:model}
and every \(K\in\K(X)\),
\begin{equation}\label{lpinv}
 \lambda(T+K)\in\ell_p\quad\Longleftrightarrow\quad b\in\ell_p
 \qquad(2\le p<\infty).
\end{equation}
More precisely, set \(\Delta_K=\diag(|\lambda_j(T+K)|)\).
If \(2\le p<s<r<\infty\) and \(b\notin\ell_p\), then
\begin{equation}\label{ratio}
 \lim_{t\to\infty}\frac{\nu_t(\Delta_K)}{\nu_t(B)}=1 .
\end{equation}
\end{proposition}

\begin{proof}
By \eqref{model}, it suffices to study \(M\) in \eqref{R}.
Since \(B_0\in\Sc_s\) and \(S_0\in\HS\subseteq\Sc_s\), we have
\(M\in\Sc_s\). Weyl's inequality \cite{Simon} gives
\(\sum_j|\lambda_j(M)|^s\le\|M\|_{\Sc_s}^s\). Thus \eqref{lpinv}
holds for \(p\ge s\). If \(2\le p<s\) and \(b\in\ell_p\), the same
argument with \(p\) gives \(\lambda(M)\in\ell_p\).

Assume \(2\le p<s<r\). By \eqref{unif} at the two exponents \(p,r\),
every decomposition \(Y=Y_1+Y_2\) satisfies
\[
 \nu_t(\Phi_n(Y))\le C_{p,r}
   \big(\|Y_1\|_{\Sc_p}+t\|Y_2\|_{\Sc_r}\big),
 \qquad C_{p,r}=\max(C_p,C_r).
\]
Taking the infimum and using \eqref{schur} gives
\begin{equation}\label{kn}
 |\nu_t(D_n)-\nu_t(B_n)|\le C_{p,r}\nu_t(R_n)
 \le C_{p,r}\nu_t(R).
\end{equation}
Here \(\nu_t(D_n-B_n)\) is computed on the compressed space.
To justify the last inequality in \eqref{kn}, compress both terms
of any decomposition of \(R\). The Schatten norms cannot increase,
and the compressed terms add up to \(R_n\). Then take the infimum.

We pass to the limit with \(t\) fixed. The diagonal truncations
\(B_n\) converge to \(B_0\) in \(\Sc_r\). In \(\nu_t(D_n)\) we may
replace \(D_n\) by \(\diag(s_j(D_n))\) on \(\ell_2\), since \(D_n\)
is diagonal in its Schur basis. By \eqref{coord} the entries converge
to those of \(\Delta_K\). Moreover,
\[
 s_j(D_n)\le j^{-1/s}\|D_n\|_{\Sc_s}
           \le j^{-1/s}\|M\|_{\Sc_s}.
\]
Here one can use the finite-dimensional Weyl inequality
\(\sum_j|\lambda_j(M_n)|^s\le\|M_n\|_{\Sc_s}^s\)
and contractivity of compression. The \(r\)th powers of this majorant are summable, since
\(r>s\). Dominated convergence gives convergence in \(\Sc_r\).
As \(\nu_t\le t\|\cdot\|_{\Sc_r}\), \eqref{kn} yields
\begin{equation}\label{knlim}
 |\nu_t(\Delta_K)-\nu_t(B)|\le C_{p,r}\nu_t(R).
\end{equation}

Suppose now that \(b\notin\ell_p\). Then \(\nu_t(B)\to\infty\).
Indeed, \(\nu_t(B)\) is nondecreasing in \(t\). If it were bounded
by \(L\), for every integer \(m\ge1\) we could write \(B=Y_m+Z_m\)
with
\[
 \|Y_m\|_{\Sc_p}\le L+1,\qquad \|Z_m\|_{\Sc_r}\le (L+1)/m .
\]
It would follow that \(Y_m\to B\) in operator norm. For each \(N\),
\[
 \sum_{j=1}^N s_j(B)^p
   =\lim_m\sum_{j=1}^N s_j(Y_m)^p\le(L+1)^p .
\]
Letting \(N\to\infty\) contradicts \(b\notin\ell_p\).

Finally, choose a finite-rank \(W_f\) with \(\|W-W_f\|<\epsilon\).
Write
\[
 R=B_0(W-W_f)+(B_0W_f+S_0).
\]
The first term has \(\nu_t\)-norm at most
\(\epsilon\nu_t(B_0)=\epsilon\nu_t(B)\), by the ideal estimate.
The second term belongs to \(\Sc_p\), because \(B_0W_f\) has finite
rank and \(\Sc_2\subseteq\Sc_p\). Its \(\nu_t\)-norm is bounded
independently of \(t\) by taking \(Y_2=0\) in \eqref{knorm}. Thus
\[
 \nu_t(R)\le\epsilon\nu_t(B)+\|B_0W_f+S_0\|_{\Sc_p}.
\]
Divide by \(\nu_t(B)\) and let \(t\to\infty\). Since \(\epsilon\)
is arbitrary, \(\nu_t(R)/\nu_t(B)\to0\).
Equation~\eqref{knlim} proves \eqref{ratio}. In particular
\(\nu_t(\Delta_K)\) is unbounded. If \(\lambda(T+K)\) belonged to
\(\ell_p\), then \(\nu_t(\Delta_K)\) would be bounded by \(\|\Delta_K\|_{\Sc_p}\).
Thus \(b\notin\ell_p\) implies \(\lambda(T+K)\notin\ell_p\),
which proves the remaining implication in \eqref{lpinv}.
\end{proof}

For any real \(b\in\ell_s\setminus\ell_2\) take
\(c_b=\max(1,\|b\|_\infty)\) and apply the proposition to \(b/c_b\).
Replace \(T\) by \(c_bT\). Since \(c_bT+K=c_b(T+K/c_b)\), we obtain
the prescribed nonzero eigenvalues of \(b\) with their multiplicities,
and every compact perturbation still has a nonsquare-summable
eigenvalue sequence. Thus no West decomposition exists.

\begin{example}\label{ex:log}
Let \(b_1=1\) and \(b_j=(j\log(j+1))^{-1/2}\) for \(j\ge2\).
Then \(j^{1/2}b_j\to0\) and \(\sum_j b_j^p<\infty\) for \(p>2\).
The integral test gives \(\sum_j b_j^2=\infty\).
Hence even the condition \(\lambda_j(T)=o(j^{-1/2})\) does not
ensure a West decomposition.
\end{example}

\begin{proof}[Proof of Theorem~\ref{th:major}]
We construct a strictly decreasing sequence dominated by \(a\), with
divergent square sum but summable \(p\)th powers for all \(p>2\).
The partial sums of \(a_j^2\) provide a normalization with both
properties. Put
\[
 \alpha_0=1,\qquad \alpha_j=1+\sum_{k=1}^j a_k^2,\qquad
 b_j=\frac{a_j}{\sqrt{\alpha_j}}\quad(j\ge1).
\]
Since \(a_j>0\), we have \(\alpha_{j+1}>\alpha_j>1\). Hence
\[
 0<b_{j+1}=\frac{a_{j+1}}{\sqrt{\alpha_{j+1}}}
 \le\frac{a_j}{\sqrt{\alpha_{j+1}}}
 <\frac{a_j}{\sqrt{\alpha_j}}=b_j<a_j .
\]
In particular all the terms are distinct, even when \(a\) has
repeated entries.

Monotonicity of \(a\) gives \(\alpha_j\ge ja_j^2\), so \(b_j^2\le1/j\).
Thus \(b_1\le1\) and for each \(p>2\),
\[
 \sum_{j\ge1} b_j^p\le\sum_{j\ge1} j^{-p/2}<\infty .
\]
To check the square sum, use \(a_j^2=\alpha_j-\alpha_{j-1}\). We obtain
\[
 1-b_j^2=\frac{\alpha_{j-1}}{\alpha_j}.
\]
For \(j\ge2\) we have \(b_j^2\le1/2\). On \([0,1/2]\) the function
\(t\mapsto(1-t)^{-1}\) is at most two. Therefore
\[
 \log \alpha_j-\log \alpha_{j-1}
   =-\log(1-b_j^2)=\int_0^{b_j^2}\frac{dt}{1-t}
   \le 2b_j^2 .
\]
Summing from \(j=2\) to \(N\) gives
\[
 \sum_{j=2}^N b_j^2\ge \tfrac12\log(\alpha_N/\alpha_1)\longrightarrow\infty ,
\]
since \(a\notin\ell_2\).

Now \(B=\diag(b_j)\) is a compact contraction. Proposition~\ref{prop:model}
gives \(T=Uq\) with \(\lambda_j(T)=b_j\). The eigenvalues are simple
by strict decrease. Taking \(s=3\) and \(p=2\) in
Proposition~\ref{prop:lp} shows that
\(\lambda(T+K)\notin\ell_2\) for every compact \(K\).
\end{proof}

\section{Failure of \texorpdfstring{$\ell_p$}{lp}-summability for all \texorpdfstring{$p>0$}{p>0}}\label{sec:blocks}

Proposition~\ref{prop:lp} requires \(b\in\ell_s\) for some finite \(s\).
To obtain divergence of \(\sum_j|\lambda_j(T+K)|^p\) for every \(p>0\),
we use a block diagonal and estimate the number of eigenvalues near
each block. The earlier blocks contribute a negligible term; the
later blocks are treated by an invertible factor.

Put
\[
 b_m=2^{-m},\qquad d_m=\lfloor\exp(2^m)\rfloor,\qquad
 H_m=\C^{d_m},\qquad H=\Big(\bigoplus_{m\ge1}H_m\Big)_2,\qquad
 B=\bigoplus_{m\ge1} b_m I_{H_m}.
\]
For a separable Hilbert space \(G\), put \(\HH=H\oplus_2G\) and
\(B_0=B\oplus0_G\). Let \(P_m,P_{<m},P_{>m}\) project onto \(H_m\), the
preceding blocks and the following blocks, respectively. They vanish
on \(G\).

\begin{lemma}\label{lem:cluster}
Suppose \(M=B_0(I+W)+S\) on \(\HH\), with \(W\) compact and \(S\)
Hilbert--Schmidt. For \(0<\delta<1/2\) we have
\begin{equation}\label{cluster}
 \frac{1}{d_m}\#\{j:|\lambda_j(M)/b_m-1|<\delta\}
 \longrightarrow 1 .
\end{equation}
\end{lemma}

\begin{proof}
The set of numbers \(|\lambda/b_m-1|\), for all \(m\) and all
nonzero eigenvalues \(\lambda\) of \(M\), is countable.
First take \(\delta\) outside this set. Then the boundary of
\(\mathcal D_m=\{z:|z/b_m-1|<\delta\}\) lies in the resolvent of
\(M\) for every \(m\). Also \(0\notin\overline{\mathcal D_m}\).

Choose finite-rank orthogonal projections \(Q_n\) onto the first
\(n\) blocks of \(H\) and the first \(n\) basis vectors of \(G\)
(or all of \(G\) if its dimension is smaller). As in \eqref{coord},
\(Q_nMQ_n\to M\) in norm. For each fixed \(m\) the Riesz projections
on \(\partial\mathcal D_m\) therefore have the same rank for all
sufficiently large \(n\). In detail, for fixed \(m\), the resolvent of \(M\) is bounded
on the compact circle \(\partial\mathcal D_m\). Since
\(\|Q_nMQ_n-M\|\to0\), the resolvent identity and the Neumann series
give uniform convergence of the resolvents there. The difference
of their contour integrals, divided by \(2\pi i\), therefore has
norm less than one for large \(n\). Two projections at distance less
than one have equal finite rank when one has finite rank. Indeed, each
is injective on the range of the other, since \(Px=x,\ P'x=0\)
implies \(\|x\|\le\|P-P'\|\|x\|\).
The zero eigenvalue from the complementary space does not enter
the disk. Choose one such \(n=n(m)\ge m\). Thus, with multiplicities understood,
\[
 \#\{j:\lambda_j(M)\in\mathcal D_m\}
 =\#\{j:\lambda_j(Q_{n(m)}MQ_{n(m)})\in\mathcal D_m\}.
\]

In what follows, write \(Q=Q_{n(m)}\), \(M'=QMQ|_{Q\HH}\),
\(B'=B_0|_{Q\HH}\), \(W'=QW|_{Q\HH}\), \(S'=QS|_{Q\HH}\).
Since \(QB_0=B_0Q\), we have \(M'=B'(I+W')+S'\).
The number we wish to count is now exactly the number of eigenvalues
of this finite matrix in \(\mathcal D_m\). All subsequent bounds are
independent of the chosen \(n(m)\).

The disk shrinks towards zero. The required \(n(m)\) may therefore
grow arbitrarily fast. All error estimates below are divided by
\(d_m\) or \(\sqrt{d_m}\), independently of \(\dim Q\HH\).

The block sizes have the two properties
\begin{equation}\label{blocksizes}
 \frac{1+\sum_{\ell<m}d_\ell b_\ell^2}{d_m b_m^2}\longrightarrow0,
 \qquad \frac{b_{m+1}}{b_m}=\frac12 .
\end{equation}
Indeed \(d_m\ge\frac12\exp(2^m)\) and \(d_\ell\le\exp(2^{m-1})\)
for \(\ell<m\). Hence the first fraction is bounded by
\[
 2\cdot4^m e^{-2^m}
 \Big(1+e^{2^{m-1}}\sum_{\ell\ge1}4^{-\ell}\Big)\longrightarrow0 .
\]

Work on \(Q\HH\), with all block projections restricted to this space.
Let \(Y_m=b_m^{-1}P_{>m}B'(I+W')\). Compactness of \(W\) gives
\(\|P_{>m}W\|\to0\) and \(\|P_mW\|\to0\) for the original projections.
The projection \(Q\) commutes with both block projections. Hence
\[
 \|P_{>m}W'\|=\|QP_{>m}W|_{Q\HH}\|\le\|P_{>m}W\|,\qquad
 \|P_mW'\|\le\|P_mW\|.
\]
Since \(\|P_{>m}B'\|\le b_{m+1}\) and
\(P_{>m}B'=P_{>m}B'P_{>m}\), it follows that
\[
 \|Y_m\|\le\frac12(1+\|P_{>m}W'\|)=\frac12+o(1).
\]
Choose \(\rho\) with \((1-\delta)^{-1}<\rho<2\).
For large \(m\) the inverse \(R_m(w)=(I-wY_m)^{-1}\) exists on
\(|w|\le \rho\), and
\[
 \sup_{|w|\le \rho}\|R_m(w)\|\le (1-\rho\|Y_m\|)^{-1}\le C_\rho.
\]
In the middle block we have \(P_mY_m=0\). Right multiplication
of \(P_m(I-wY_m)=P_m\) by \(R_m(w)\) gives \(P_mR_m(w)=P_m\).
The expansion before multiplication is
\[
 b_m^{-1}M'=Y_m+P_m+
 b_m^{-1}P_{<m}B'(I+W')+P_mW'+b_m^{-1}S'.
\]
Right multiplication of \(I-wM'/b_m\) by \(R_m(w)\) eliminates
\(Y_m\) and leaves the \(P_m\) term unchanged. Thus
\begin{align}
 (I-wM'/b_m)R_m(w)&=I-wP_m+E_m(w),\label{matrixeq}\\
 E_m(w)&=-w\big[b_m^{-1}P_{<m}B'(I+W')
                   +P_mW'+b_m^{-1}S'\big]R_m(w).\notag
\end{align}
The earlier blocks have squared Hilbert--Schmidt norm
\(\sum_{\ell<m}d_\ell b_\ell^2\). The rank of \(P_mW'\) is at most
\(d_m\). Thus
\begin{align}
 \sup_{|w|\le \rho}\frac{\|E_m(w)\|_{\HS}}{\sqrt{d_m}}
 &\le \rho C_\rho\left[
 (1+\|W\|)\Big(\frac{\sum_{\ell<m}d_\ell b_\ell^2}{d_m b_m^2}\Big)^{1/2}
 +\|P_mW'\|+\frac{\|S\|_{\HS}}{b_m\sqrt{d_m}}\right]\notag\\
 &\longrightarrow0 .\label{smallerr}
\end{align}
Indeed \(\|P_mW'\|_{\HS}\le\sqrt{d_m}\|P_mW'\|\), because a
matrix of rank at most \(d_m\) has at most \(d_m\) nonzero singular
values. The first and third terms tend to zero by \eqref{blocksizes},
and compactness of \(W\) gives convergence of the middle term.

We count zeros in the \(w\)-plane. The change of variables
\(w=b_m/\lambda\) sends \(b_m\) to \(1\). The determinant of
\(I-wP_m\) is \((1-w)^{d_m}\). An estimate for
\(\|E_m(w)\|_{\HS}\) alone gives no useful bound for the linear
term \(\tr E_m(w)\), since
\[
 |\tr E_m(w)|\le\sqrt{\dim Q\HH}\,\|E_m(w)\|_{\HS}
\]
involves the whole compression. We remove this linear term with a
holomorphic factor having no zeros. The remaining quadratic bound
will be \(o(d_m)\) by \eqref{smallerr}. Define
\[
 f_m(w)=\det(I-wP_m+E_m(w))\,\exp(-\tr E_m(w)),\qquad
 u_m(w)=d_m^{-1}\log|f_m(w)|.
\]
These are ordinary finite-dimensional determinants. By
\eqref{matrixeq}, \(f_m\) is holomorphic on \(|w|<\rho\), \(f_m(0)=1\),
and its zeros there are \(w=b_m/\lambda\) with \(\lambda\ne0\)
an eigenvalue of \(M'\). In fact, Schur triangularization gives
\[
 \det(I-wM'/b_m)=\prod_{j=1}^{\dim Q\HH}
                    (1-w\lambda_j(M')/b_m).
\]
The other factors \(\det R_m(w)\) and \(\exp(-\tr E_m(w))\) are
holomorphic and never vanish in the disk. The order of a zero
of \(f_m\) therefore equals the algebraic multiplicity of the
corresponding eigenvalue of \(M'\).

For \(w\ne1\), put \(J_m=E_m(w)(I-wP_m)^{-1}\). Then
\[
 I-wP_m+E_m(w)=(I+J_m)(I-wP_m),\qquad J_m-E_m(w)=wJ_mP_m .
\]
On compact subsets of \(\{|w|<\rho\}\setminus\{1\}\), the inverse
\(I+\frac{w}{1-w}P_m\) is uniformly bounded. Thus
\(\|J_m\|_{\HS}=o(\sqrt{d_m})\) there by \eqref{smallerr}.
Use the standard determinant bound \cite[Chapter~9]{Simon}
\[
 \log|\det(I+J)|-\operatorname{Re}\tr J
 \le \tfrac12\|J\|_{\HS}^2 .
\]
In our determinant the exponential removes \(\tr E_m(w)\), while
the bound removes \(\tr J_m\). Their difference is controlled on
the single block \(H_m\). Indeed, with \(h(w)=\log|1-w|\) we have
\[
 d_m(u_m-h)
 =\log|\det(I+J_m)|-\operatorname{Re}\tr J_m
   +\operatorname{Re}\tr(J_m-E_m(w)).
\]
Since \(J_m-E_m(w)=wJ_mP_m\), we only need to estimate one trace.
The Cauchy--Schwarz inequality in \(\HS\) gives
\[
 |\tr(J_mP_m)|\le\|J_m\|_{\HS}\|P_m\|_{\HS}
                  =\sqrt{d_m}\,\|J_m\|_{\HS}.
\]
It follows that
\begin{align*}
 u_m(w)-h(w)
 &\le\frac{\|J_m\|_{\HS}^2}{2d_m}
          +\frac{|w|\,|\tr(J_mP_m)|}{d_m}\\
 &\le\frac{\|J_m\|_{\HS}^2}{2d_m}
          +|w|\frac{\|J_m\|_{\HS}}{\sqrt{d_m}}=o(1)
\end{align*}
locally uniformly off \(1\).

Each \(u_m\), as a positive multiple of the logarithm of the modulus
of a nonzero holomorphic function, is subharmonic and locally integrable.
We use the mean-value inequality for subharmonic functions,
\[
 v(w)\le\frac1{|D|}\int_D v\,dA
\]
where \(D\) is a disk centered at \(w\) with closure in the domain
of \(v\) and \(dA\) is planar area measure. For \(1<R<\rho\) they are
uniformly bounded above on \(|w|=R\), hence on \(|w|\le R\) by the
maximum principle. Apply the compactness theorem for subharmonic functions
\cite[Theorem~2.4.8]{DS} to any subsequence. The alternative of local
uniform convergence to \(-\infty\) is excluded by \(u_m(0)=0\).
There is therefore a further subsequence converging to a subharmonic
function \(u\) in \(L^1_{\mathrm{loc}}\), that is,
\(\int_C|u_m-u|\,dA\to0\) for every compact subset \(C\) of the disk.

On any compact subset \(C\) of the punctured disk, write
\(v_+=\max(v,0)\). The upper bound gives
\[
 \int_C (u-h)_+\,dA
 \le\int_C |u-u_m|\,dA+|C|\sup_C(u_m-h)_+\longrightarrow0.
\]
Hence \(u\le h\) almost everywhere off \(1\).
For any closed disk \(D\) centered at \(w\) and lying in the punctured
domain, subharmonicity of \(u\) and harmonicity of \(h\) give
\[
 u(w)\le |D|^{-1}\int_D u\le |D|^{-1}\int_D h=h(w).
\]
For a disk \(D\) centered at zero of radius less than one, we also have
\(0=u_m(0)\le |D|^{-1}\int_D u_m\). Passing to the limit and then
shrinking the disk gives \(u(0)\ge0=h(0)\). Indeed the average of
\(u\) is nonnegative on every such disk. If \(u(0)<0\), upper
semicontinuity would give a strictly negative upper bound on a
whole disk about zero.
Thus \(u-h\le0\) attains its maximum at zero on the connected domain
\(\{|w|<\rho\}\setminus\{1\}\). The strong maximum principle gives \(u=h\)
there. Since a singleton has zero area, \(u=h\) in
\(L^1_{\mathrm{loc}}\) on the entire disk. If the full sequence
failed to converge in this space, some subsequence would satisfy
\(\int_C|u_m-h|\,dA\ge\epsilon>0\) on a fixed compact \(C\).
The preceding argument applied to that subsequence rules this out.

We count zeros by passing to distributional Laplacians. Write
\(\delta_w\) for unit mass at \(w\),
\(\ord_w f\) for the order of a zero, and \(\Delta\) for the planar
Laplacian.
The zero-counting formula for a holomorphic function follows
locally from \(\Delta\log|z-w|=2\pi\delta_w\) by factoring out
its zero at \(w\). The logarithm of the modulus of the remaining
nonvanishing factor is harmonic. For any smooth test function
\(\varphi\) with compact support in \(\{|w|<\rho\}\),
\[
 \int u_m\,\Delta\varphi\longrightarrow\int h\,\Delta\varphi
\]
by local \(L^1\) convergence. Hence in the sense of distributions
\[
 \frac1{d_m}\sum_{f_m(w)=0}\ord_w(f_m)\,\delta_w
 =\frac1{2\pi}\Delta u_m
 \longrightarrow\frac1{2\pi}\Delta h=\delta_1
 \qquad\text{on }\{|w|<\rho\}.
\]
The region \(\Omega_\delta=\{w\ne0:|1/w-1|<\delta\}\) contains \(1\),
and its closure is contained in
\(\{(1+\delta)^{-1}\le |w|\le(1-\delta)^{-1}\}\).
Take a smooth function between zero and one supported in
\(\Omega_\delta\) and equal to one near \(1\). Take a second nonnegative
smooth function with compact support in \(|w|<\rho\) and equal to one on
\(\overline{\Omega_\delta}\). Call these two functions \(\varphi_-\) and \(\varphi_+\),
and denote the measure on the left above by \(\mu_m\).
Since \(\varphi_-\le\mathbf1_{\Omega_\delta}\le\varphi_+\), we have
\[
 \int \varphi_-\,d\mu_m\le\mu_m(\Omega_\delta)
 \le\int \varphi_+\,d\mu_m .
\]
Both integrals tend to \(\varphi_\pm(1)=1\). Finally,
\[
 w=b_m/\lambda\in\Omega_\delta
 \quad\Longleftrightarrow\quad|\lambda/b_m-1|<\delta .
\]
By the choice of \(Q\), \(\mu_m(\Omega_\delta)\) is exactly the
left side of \eqref{cluster}.

For an exceptional \(\delta\), choose nonexceptional
\(0<\delta_-<\delta<\delta_+<1/2\). Both bounding counts have limit
one. This proves \eqref{cluster} for every stated \(\delta\).
\end{proof}

\begin{proof}[Proof of Theorem~\ref{th:blocks}]
We separate the repeated entries in each block without changing the
Hilbert--Schmidt error allowed in Lemma~\ref{lem:cluster}. On \(H_m\)
replace \(b_m I\) by the diagonal with entries
\[
 b_{m,j}=b_m(1+j/d_m^2),\qquad 1\le j\le d_m .
\]
They are distinct within each block, and the open intervals
\((b_m,2b_m)\) are pairwise disjoint. The resulting operator \(B_1\) is
a compact positive contraction, and
\[
 \|B_1-B\|_{\HS}^2
 =\sum_m b_m^2\sum_{j=1}^{d_m}\frac{j^2}{d_m^4}
 \le\sum_m b_m^2/d_m<\infty .
\]
Use \(B_1\) in Proposition~\ref{prop:model}. It gives a noncompact
\(T=Uq\) with approximable square and the stated simple eigenvalues.
For any \(K\in\K(X)\), the nonzero eigenvalues of \(T+K\) agree with
those of \(B_0(I+W)+S\) on \(H\oplus_2G\), since the term
\(((B_1-B)\oplus0)(I+W)\) can be added to \(S_0\) in \eqref{model}.
Fix \(0<\delta<1/2\). For each \(p>0\), Lemma~\ref{lem:cluster} implies
\[
 \sum_j|\lambda_j(T+K)|^p
 \ge (1-o(1))d_m(1-\delta)^p b_m^p\longrightarrow\infty .
\]
Indeed, a term in the disk satisfies
\(\big|\lambda_j(T+K)\big|\ge b_m-|\lambda_j(T+K)-b_m|>(1-\delta)b_m\),
and \(d_m b_m^p\ge\frac12 e^{2^m}2^{-mp}\). We use one disk at a
time, so no summation over possibly overlapping disks is involved.
Finally use \(F_m=-U(P_{<m}+P_m)q\). It has finite rank and norm at
most one. Equation~\eqref{tailformula}
gives \(r(T+F_m)=\|P_{>m}B_1\|\le2b_{m+1}\to0\).
\end{proof}

\section{An extension theorem for random subspaces}\label{sec:extension}

All spaces and matrices in this section and the next two are real.
For Theorem~\ref{th:space}, we need extensions of operators from
subspaces of \(L_1^n\) to prescribed subspaces of \(L_\infty^m\), with
norm bounds independent of \(m,n\). Here \(m\) is fixed before \(n\)
is chosen.

We give \(\R^m\) the uniform probability measure on its coordinates
when writing \(L_p^m\). Thus
\[
 |x|_{p,m}=\Big(\frac1m\sum_{i=1}^m|x_i|^p\Big)^{1/p},\qquad
 |x|_{\infty,m}=\max_i|x_i|,\qquad
 \ip{x}{y}_m=m^{-1}x\tp y.
\]
Under this pairing \((L_1^m)^*=L_\infty^m\). The vectors \(me_i\)
are the norm-one coordinate atoms. In \(\ell_p^m\) we use counting
measure. Orthogonal projections, denoted by \(P_W\), are the same
in both normalizations. For a subspace \(W\), \(W^\perp\) denotes its Euclidean
orthogonal complement. It is also the annihilator of \(W\) under
the displayed duality. We say that \(W\) has Kashin constant at
least \(c\) if
\begin{equation}\label{kash}
 |w|_{1,m}\ge c|w|_{2,m}\qquad(w\in W).
\end{equation}
Equivalently, \(\|w\|_1\ge c\sqrt m\,\|w\|_2\).
We call a subspace Haar distributed if its law on the Grassmannian is
orthogonally invariant. The range of a standard Gaussian \(n\)-by-\(k\)
matrix has this law on \(k\)-planes for \(k\le n\).

A standard Gaussian vector has independent \(N(0,1)\) coordinates
in an orthonormal basis. A standard Gaussian matrix has independent
\(N(0,1)\) entries. We denote transpose by \({}^{\mathsf T}\).
For an \(n\)-by-\(m\) matrix \(E\), put
\[
 \|E\|_{\Fr}=(\tr E\tp E)^{1/2},\qquad
 |E|_{\av}=\frac{\|E\|_{\Fr}}{\sqrt{nm}}.
\]
The operator norm \(\|\cdot\|_{\op}\) uses counting Euclidean norms.
The notation \(|E|_{\av}\) always refers to the actual dimensions of
\(E\), also after restriction to a submatrix.

For finite-dimensional spaces \(E,F\) the projective tensor norm of
\(t\) is the infimum of \(\sum_i\|x_i\|\|y_i\|\) over representations
\(t=\sum_i x_i\otimes y_i\). We use the standard isometric
identifications \cite{Ryan}
\begin{equation}\label{tensor}
 (E\piten F)^*=\Lop(E,F^*),\qquad
 L_1^n\piten F=L_1^n(F),\quad
 \|(y_a)\|_{L_1^n(F)}=n^{-1}\sum_a\|y_a\|.
\end{equation}

\begin{theorem}\label{th:extend}
Fix \(0<c\le1\), a subspace \(W\subset\R^m\) satisfying
\eqref{kash}, and \(D=L_1^m/W\). Let \(V\) be a Haar \(k\)-plane
in \(\R^n\), where \(n/3\le k\le3n/5\).
There is a constant \(M=M(c)\) such that, with probability tending
to one as \(n\to\infty\) for fixed \(m\), both assertions hold.
\begin{enumerate}
\item For every \(t\in V\otimes D\),
\begin{equation}\label{tensorbound}
 \|t\|_{(V,|\cdot|_{2,n})\piten D}\le M\|t\|_{L_1^n(D)}.
\end{equation}
\item Every \(A\colon(V,|\cdot|_{1,n})\to(W^\perp,|\cdot|_{\infty,m})\)
has an extension \(\widetilde A\colon L_1^n\to W^\perp\) of norm at
most \(M\|A\|\), with the same range norm.
\end{enumerate}
\end{theorem}

The two sides of \eqref{tensorbound} involve different choices of
representatives. Write \(t\) as a matrix \(\mathsf{X}\) with columns in \(V\),
taking the rows modulo \(W\). On the right we can change each row by
an arbitrary element of \(W\). On the left the change must also
preserve the column condition. If \(Y\) is any matrix with rows in
\(W\), the error \(E=\mathsf{X}-Y\) satisfies
\begin{equation}\label{constraint}
 P_{V^\perp} E P_{W^\perp}=0 .
\end{equation}
Indeed \(P_{V^\perp}\mathsf{X}=0\) and \(YP_{W^\perp}=0\).
Suppose most of
the \(L_2\) mass of \(E\) lies on a set meeting each row and each
column in very few positions. Write \(E=E_s+E_b\) by retaining those
positions in \(E_s\). If
\(\|P_{V^\perp}E_sP_{W^\perp}\|_{\Fr}\ge\gamma\|E_s\|_{\Fr}\),
then \eqref{constraint} forces
\(\gamma\|E_s\|_{\Fr}\le\|E_b\|_{\Fr}\). Thus it is enough to obtain
a lower bound on matrices with sparse rows and columns.

The estimate \eqref{kash} controls the right projection on sparse
rows. Since right multiplication need not preserve column sparsity,
the next lemma estimates \(P_U EP\) for a fixed projection \(P\)
under a sparsity condition on the columns of \(E\) itself. The
estimate must also apply after deletion of rows and columns with
large \(L_1\) norm.

\subsection{Estimates for sparse matrices}
The exceptional event in the next lemma is independent of both the
supports and the entries of the matrix. We use the Sudakov--Fernique comparison inequality,
Gaussian concentration for Lipschitz functions and the Gaussian
matrix norm bound \cite[Theorems~5.2.2, 7.2.11 and~7.3.1]{Vershynin}. In particular,
if \(\mathsf{Z}\) is standard Gaussian in a Euclidean space and \(f\) is
\(1\)-Lipschitz, then \cite[Proposition~2.5.2(v)]{Vershynin} gives
\begin{equation}\label{gauss}
 \E\exp\{t(f(\mathsf{Z})-\E f(\mathsf{Z}))\}\le \exp(Ct^2)\qquad(t\in\R).
\end{equation}
The Sudakov--Fernique inequality states that for
centered Gaussian processes \((X_t)\), \((Y_t)\) on the same finite
index set, the bounds
\(\E|X_t-X_s|^2\le\E|Y_t-Y_s|^2\) for all \(s,t\) imply
\(\E\max_t X_t\le\E\max_tY_t\).
We write \(\Prob\) for probability. All constants called \(C\) in this section are numerical unless
dependence is indicated. Their values may change between estimates.

\begin{lemma}\label{lem:col}
For each \(\xi>0\) there are \(\delta\in(0,1/4)\) and \(b>0\)
depending only on \(\xi\) with the following property.
Let \(P\) be an orthogonal projection on \(\R^m\), let \(U\) be a Haar
\(k\)-plane in \(\R^n\), \(n/3\le k\le2n/3\), and put \(\alpha=k/n\).
Except on a set of probability at most
\(\exp(Cm^2\log(2m)-bn)\), every \(n\)-by-\(m\) matrix \(E\) with at
most \(\delta n\) nonzero entries in each column satisfies
\begin{equation}\label{col}
 \|P_U EP\|_{\Fr}^2\le\alpha\|EP\|_{\Fr}^2+\xi\|E\|_{\Fr}^2 .
\end{equation}
\end{lemma}

\begin{proof}
Let \(\mathcal T\) be the compact set of such matrices with
\(\|E\|_{\Fr}\le1\). Put \(A_E=EPE\tp\). Then \(A_E\ge0\) and
\[
 \|A_E\|_{\Fr}\le\tr A_E=\|EP\|_{\Fr}^2\le1,\qquad
 \|P_UEP\|_{\Fr}^2-\alpha\|EP\|_{\Fr}^2
       =\ip{P_U-\alpha I}{A_E}_{\Fr},
\]
where \(\ip{A}{D}_{\Fr}=\tr A\tp D\).
By homogeneity it suffices to bound the random variable
\[
 \sup_{E\in\mathcal T}\ip{P_U-\alpha I}{A_E}_{\Fr}.
\]
The entries of \(P_U\) are dependent. We first estimate a Gaussian
supremum with the same matrices \(A_E\). Conditional expectation will
then recover the centered random projection \(P_U-\alpha I\).

Let \(\mathsf{Z}\) be standard Gaussian in the Euclidean space of real
symmetric \(n\)-by-\(n\) matrices. Equivalently
\(\mathsf{Z}=(G_0+G_0\tp)/2\) for a matrix \(G_0\) of independent standard
normal entries. To avoid a separate union bound over all column
supports, we group matrices by an upper bound for their Gram matrices.
The latter have size \(m\) regardless of the number \(n\) of rows.
We write \(D_1\le D_2\) for symmetric matrices when \(D_2-D_1\)
is positive semidefinite. In this order, \(E\tp E\le D\) means
\(\|Ev\|_2^2\le v\tp Dv\) for every \(v\in\R^m\).
For \(D\ge0\) of size \(m\) with \(\tr D\le2\), put
\[
 \mathcal T_D=\{E\in\mathcal T:E\tp E\le D\}.
\]
For \(E,F\in\mathcal T_D\) we have
\begin{align*}
 \|A_E-A_F\|_{\Fr}
 &\le\|(E-F)PE\tp\|_{\Fr}+\|FP(E-F)\tp\|_{\Fr}\\
 &\le2\|(E-F)PD^{1/2}\|_{\Fr}.
\end{align*}
Indeed the square of the first term is
\[
 \tr\big((E-F)PE\tp EP(E-F)\tp\big)
 \le\tr\big((E-F)PDP(E-F)\tp\big).
\]
Transpose the second term and use \(F\tp F\le D\) for the same bound.
Let \(G\) be a standard Gaussian \(n\)-by-\(m\) matrix and set
\(X_E=\ip{\mathsf{Z}}{A_E}_{\Fr}\),
\(Y_E=2\ip{G}{EPD^{1/2}}_{\Fr}\).
Since \(A_E-A_F\) is symmetric, the covariance identity for standard
Gaussians gives
\[
 \E|X_E-X_F|^2=\|A_E-A_F\|_{\Fr}^2
 \le4\|(E-F)PD^{1/2}\|_{\Fr}^2=\E|Y_E-Y_F|^2.
\]
Also \(\ip{G}{EPD^{1/2}}_{\Fr}=\ip{GD^{1/2}P}{E}_{\Fr}\) by
cyclicity of trace. Sudakov--Fernique therefore gives
\begin{equation}\label{comparison}
 \E\sup_{E\in\mathcal T_D}\ip{\mathsf{Z}}{A_E}_{\Fr}
 \le 2\E\sup_{E\in\mathcal T_D}\ip{GD^{1/2}P}{E}_{\Fr}.
\end{equation}
For the passage from finite sets choose a countable dense set in
\(\mathcal T_D\) starting with zero. The two processes are continuous
in \(E\) for each realization. The maxima over the first \(j\)
points increase to the respective suprema and are nonnegative,
so monotone convergence applies.

Write \(Y=GD^{1/2}P\), \(s=\lfloor\delta n\rfloor\), and let
\(\|y\|_{[s]}\) denote the Euclidean norm of the \(s\) largest
coordinates in modulus. Since \(\|E\|_{\Fr}\le1\),
\[
 \ip{Y}{E}_{\Fr}
 \le\sum_{i=1}^m\|E_{\cdot i}\|_2\|Y_{\cdot i}\|_{[s]}
 \le\Big(\sum_{i=1}^m\|Y_{\cdot i}\|_{[s]}^2\Big)^{1/2}.
\]
This permits the support of each column to depend on all of \(Y\).
For a standard Gaussian vector \(g\in\R^n\) and \(u=2\log(e/\delta)\),
\begin{align*}
 \E\|g\|_{[s]}^2
 &\le su+\sum_{a=1}^n\E(g_a^2-u)_+\\
 &\le n\delta u+2n\int_u^\infty e^{-v/2}\,dv
 \le Cn\delta\log(e/\delta).
\end{align*}
The first inequality splits the squares at height \(u\). At most
\(s\) terms contribute to the part below that height. For the rest
we used
\(\E(g_a^2-u)_+=\int_u^\infty\Prob\{g_a^2>v\}\,dv\)
and \(\Prob\{g_a^2>v\}\le2e^{-v/2}\), where \(x_+=\max(x,0)\).
Each row of \(Y=GD^{1/2}P\) has covariance \(PDP\), and different
rows are independent. Thus the \(i\)th column has the same law as
\(\sqrt{(PDP)_{ii}}\,g\). The columns need not be independent. We use
only Cauchy--Schwarz for the expectation and linearity of the sum.
\begin{align*}
 \E\sup_{E\in\mathcal T_D}\ip{Y}{E}_{\Fr}
 &\le\left(\sum_i\E\|Y_{\cdot i}\|_{[s]}^2\right)^{1/2}\\
 &=\left(\tr(PDP)\,\E\|g\|_{[s]}^2\right)^{1/2}.
\end{align*}
Since \(P\) is an orthogonal projection,
\(\tr(PDP)=\tr(D^{1/2}PD^{1/2})\le\tr D\le2\).
Substitution in \eqref{comparison} gives
\begin{equation}\label{width}
 \E\sup_{E\in\mathcal T_D}\ip{\mathsf{Z}}{A_E}_{\Fr}
 \le C\sqrt{n\delta\log(e/\delta)}.
\end{equation}
In particular this bound is independent of \(m\).

Let \(\mu_1\ge\cdots\ge\mu_n\) be the eigenvalues of \(\mathsf{Z}\), and let
\(\Pi\) project onto the first \(k\) eigenlines. The spectrum is simple
almost surely, since \(\mathsf{Z}\) has a density and the discriminant is a
nonzero polynomial. Write \(\mathsf{Z}=\sum_i\mu_i p_i\) with \(p_i\) the rank-one
spectral projections. Conditional on the ordered eigenvalues, the
joint law of the \(p_i\) is invariant under simultaneous orthogonal
conjugation. Indeed, conjugation preserves the law of \(\mathsf{Z}\) and
leaves those eigenvalues unchanged. Equivalently, averaging the
eigenframe by an independent Haar rotation leaves its joint law
with the eigenvalues unchanged. The rotated frame of eigenlines has
the same uniform law for every initial eigenframe. It follows that
\(\Pi=\sum_{i\le k}p_i\) is Haar distributed and independent of the
ordered eigenvalues.

Condition on \(\Pi\) and the ordered eigenvalues. A permutation
of the first \(k\) columns of a Haar frame preserves its law and
leaves \(\Pi\) unchanged. Hence the first \(k\) projections have
the same conditional mean. Their sum is \(\Pi\). The same argument
for the last \(n-k\) columns gives
\[
 \E(p_i\mid\Pi,\mu_1,\ldots,\mu_n)
  =\begin{cases}
       \Pi/k,&i\le k,\\
       (I-\Pi)/(n-k),&i>k .
    \end{cases}
\]
Multiplying by \(\mu_i\) and summing gives the conditional mean of
\(\mathsf{Z}\) given both the projection and the eigenvalues. To condition
only on \(\Pi\), we can now average the coefficients \(\mu_i\),
since their ordered list is independent of \(\Pi\).
Put \(m_k=\E\sum_{i=1}^k\mu_i\).
Since \(\E\tr \mathsf{Z}=0\), the mean of the remaining sum is \(-m_k\).
Thus
\[
 \E(\mathsf{Z}\mid\Pi)
   =\frac{m_k}{k}\Pi-\frac{m_k}{n-k}(I-\Pi).
\]
Collecting the coefficients of \(I\) and \(\Pi\) gives
\begin{equation}\label{goe}
 \E(\mathsf{Z}\mid\Pi)=a_{n,k}(\Pi-\alpha I),\qquad
 a_{n,k}=\frac{\E\sum_{i=1}^k\mu_i}{k(1-\alpha)} .
\end{equation}

We need \(a_{n,k}\ge c_g\sqrt n\) with a numerical \(c_g>0\).
Subtract the mean eigenvalue and put \(\mathsf{Z}_0=\mathsf{Z}-n^{-1}(\tr \mathsf{Z})I\).
For the decreasing eigenvalues \(\nu_i\) of \(\mathsf{Z}_0\), let
\(S_j=\sum_{i\le j}\nu_i\), \(S_0=0\).
The sequence \(S_j\) is concave, \(S_n=0\), and
\(\max_j S_j=\tfrac12\|\mathsf{Z}_0\|_{\Sc_1}\), the sum of the positive
eigenvalues. If the maximum occurs at \(j_0\), the two chords from
\((j_0,S_{j_0})\) to \((0,0)\) and \((n,0)\) lie below the graph.
Thus
\[
 S_k\ge\frac{\min(k,n-k)}{n}\max_j S_j
      \ge\tfrac16\|\mathsf{Z}_0\|_{\Sc_1}.
\]
The conclusion also holds when \(\mathsf{Z}_0=0\).
The matrix \(\mathsf{Z}_0\) is standard Gaussian on the trace-zero symmetric
subspace, of dimension \(d=n(n+1)/2-1\). Its coordinates \(g_i\)
in a Frobenius orthonormal basis give
\[
 \E\|\mathsf{Z}_0\|_{\Fr}\ge d^{-1/2}\sum_{i=1}^d\E|g_i|
 =\sqrt{2d/\pi}\ge c_1 n .
\]
On the other hand, \(\|\mathsf{Z}_0\|_{\op}\le2\|\mathsf{Z}\|_{\op}\le2\|G_0\|_{\op}\),
so \(\E\|\mathsf{Z}_0\|_{\op}\le C\sqrt n\) by the Gaussian matrix norm bound.
Now \(\|\mathsf{Z}_0\|_{\Fr}^2\le\|\mathsf{Z}_0\|_{\op}\|\mathsf{Z}_0\|_{\Sc_1}\). Taking square
roots and applying Cauchy--Schwarz to the expectation yields
\[
 \E\|\mathsf{Z}_0\|_{\Sc_1}\ge
 \frac{(\E\|\mathsf{Z}_0\|_{\Fr})^2}{\E\|\mathsf{Z}_0\|_{\op}}\ge c_2 n^{3/2}.
\]
Since \(\E S_k=\E\sum_{i=1}^k\mu_i\), \eqref{goe} gives the desired
lower bound.

For fixed \(D\), define a function on the real symmetric \(n\)-by-\(n\)
matrices by \(\phi_D(S)=\sup_{E\in\mathcal T_D}\ip{S}{A_E}_{\Fr}\).
This function is convex, positively homogeneous and \(1\)-Lipschitz,
since \(\|A_E\|_{\Fr}\le1\). In detail, the difference of the
two suprema at \(S,S'\) is bounded in modulus by
\(\sup_{E\in\mathcal T_D}|\ip{S-S'}{A_E}_{\Fr}|\le\|S-S'\|_{\Fr}\).
For \(t>0\), \(S\mapsto\exp(t\phi_D(S))\) is convex. By \eqref{goe},
\[
 e^{t a_{n,k}\phi_D(\Pi-\alpha I)}
 =e^{t\phi_D(\E(\mathsf{Z}\mid\Pi))}
 \le \E\big(e^{t\phi_D(\mathsf{Z})}\mid\Pi\big).
\]
Taking expectations, subtracting the mean inside the exponential
in \eqref{gauss} and using \eqref{width} gives
\[
 \E e^{t a_{n,k}\phi_D(\Pi-\alpha I)}
 \le \E e^{t\phi_D(\mathsf{Z})}
 \le\exp\big(Ct\sqrt{n\delta\log(e/\delta)}+Ct^2\big).
\]
Choose \(\delta\) so small that
\(C\sqrt{\delta\log(e/\delta)}\le c_g\xi/2\).
On the event \(\phi_D(\Pi-\alpha I)>\xi\), the exponential on
the left is larger than \(\exp(t c_g\xi\sqrt n)\).
Markov's inequality with \(t=c_g\xi\sqrt n/(4C)\) now gives
\[
 \Prob\{\phi_D(\Pi-\alpha I)>\xi\}
 \le\exp(-tc_g\xi\sqrt n/2+Ct^2)\le e^{-bn}.
\]

The last probability bound holds for a fixed \(D\). We need a
finite family of such matrices so that each \(E\in\mathcal T\)
lies in at least one \(\mathcal T_D\). The positive semidefinite
\(m\)-by-\(m\) matrices of trace at most one lie in the unit ball
for \(\|\cdot\|_{\op}\). By the volumetric net bound
\cite[Chapter~4]{Vershynin} they have a \(1/m\)-net, with centers
in the set, of size at most \((1+2m)^{m(m+1)/2}\).
For each center \(D_0\) use \(D=D_0+m^{-1}I\). It has trace at most
two. Every \(E\in\mathcal T\) has
\(\|E\tp E-D_0\|_{\op}\le1/m\) for some center, hence \(E\tp E\le D\).
Indeed,
\[
 E\tp E-D_0\le\|E\tp E-D_0\|_{\op}I\le m^{-1}I .
\]
The number of centers times the probability for one center is at most
\[
 (1+2m)^{m(m+1)/2}e^{-bn}
 \le\exp\!\big(Cm^2\log(2m)-bn\big).
\]
This union bound is over the Gram matrices, independently of the
column supports. Since
\(\Pi\) has the law of \(P_U\), rescaling \(E\) by its Frobenius norm
proves \eqref{col}.
\end{proof}

The next estimate allows deletion of a small fraction of
coordinates. For \(R\subseteq\{1,\dots,n\}\) and
\(J_c\subseteq\{1,\dots,m\}\), let \(V_R\) and \(W_{J_c}\) denote the
images under coordinate restriction. Norms on them use the uniform
probabilities on \(R\) and \(J_c\).

\begin{lemma}\label{lem:sparse}
In the setting of Theorem~\ref{th:extend}, there is a numerical
\(\kappa>0\) and there are \(\beta_0,\delta,\gamma>0\) depending only
on \(c\) such that the following hold with probability tending to one.
\begin{enumerate}
\item The space \(V\) has Kashin constant at least \(\kappa\).
\item If \(|R|\ge(1-\beta_0)n\) and \(|J_c|\ge(1-\beta_0)m\), then every
\(R\)-by-\(J_c\) matrix \(E\) with at most a fraction \(\delta\) of
nonzero entries in each row and each column satisfies
\[
 \|P_{V_R^\perp}EP_{W_{J_c}^\perp}\|_{\Fr}\ge\gamma\|E\|_{\Fr}.
\]
\end{enumerate}
\end{lemma}

\begin{proof}
The first assertion is the random subspace form of Kashin's theorem
\cite{Kashin}. See \cite[Theorem~F.1, p.~40 of the extended version]{BM} with the discarded fraction
\(2/5\). A Haar \(k\)-plane with \(k\le\lfloor3n/5\rfloor\) may be
taken inside a Haar \(\lfloor3n/5\rfloor\)-plane by using the first
columns of the same Haar orthogonal matrix. The estimate passes to
subspaces.

Consider a subspace of \(\R^N\) satisfying \eqref{kash} with
constant \(u\), and retain a set \(J\) of \(\theta N\) coordinates
where \(1-\theta\le\beta\le u^2/4\). For \(x\) in the subspace,
Cauchy--Schwarz on \(J^c\) gives
\begin{equation}\label{restriction}
 \theta |x|_{J,1}\ge |x|_{1,N}-\sqrt{\beta}|x|_{2,N}
       \ge(u/2)|x|_{2,N},
 \qquad |x|_{2,N}\ge\sqrt\theta\,|x|_{J,2},
\end{equation}
where \(|x|_{J,p}\) is the probability \(L_p\) norm of \(x|_J\).
If \(x|_J=0\), the first inequality forces \(x=0\).
For arbitrary \(x\) it gives
\[
 |x|_{2,N}\le (2\theta/u)|x|_{J,1}\le (2/u)|x|_{J,2},
 \qquad |x|_{J,1}\ge\frac{u}{2\sqrt\theta}|x|_{J,2}.
\]
Thus the inverse restriction has norm at most \(2/u\) in the
probability \(L_2\) norms. The restricted subspace has Kashin constant at least \(u/2\).

Choose \(\beta_0\le\min(1/10,c^2/4,\kappa^2/4)\). We shall decrease
it once more. Put \(P=P_{W_{J_c}^\perp}\).
If \(z\in\R^{J_c}\) has at most \(\delta |J_c|\) nonzero coordinates, then
\(|z|_{1,|J_c|}\le\sqrt\delta |z|_{2,|J_c|}\).
For \(w=(I_{\R^{J_c}}-P)z\in W_{J_c}\), \eqref{restriction} gives, suppressing
the dimension in the norms,
\[
 \frac c2(|z|_2-|Pz|_2)\le\frac c2|w|_2
 \le |w|_1\le\sqrt\delta\,|z|_2+|Pz|_2.
\]
Hence \(|Pz|_2\ge(c/8)|z|_2\) when \(\sqrt\delta\le c/4\).
The same ratio holds in counting norms. Applying it to each row
gives \(\|EP\|_{\Fr}\ge(c/8)\|E\|_{\Fr}\).

For a fixed \(R\), the restriction of a standard Gaussian matrix
to the rows of \(R\) is a standard Gaussian matrix. Since
\(1/3\le k/|R|\le2/3\), \(V_R\) has the Haar law of a \(k\)-plane
in \(\R^R\). Apply Lemma~\ref{lem:col} with \(\xi=(c/8)^2/6\)
and decrease \(\delta\) to meet both requirements. We obtain
\begin{align*}
 \|P_{V_R^\perp}EP\|_{\Fr}^2
 &=\|EP\|_{\Fr}^2-\|P_{V_R}EP\|_{\Fr}^2\\
 &\ge(1-k/|R|)\|EP\|_{\Fr}^2-\xi\|E\|_{\Fr}^2
 \ge\xi\|E\|_{\Fr}^2 .
\end{align*}

There are at most \(2^m\) choices for \(J_c\). For \(R\) there are at most
\(\exp(n h(\beta_0))\) choices, where
\(h(t)=-t\log t-(1-t)\log(1-t)\).
Indeed, for \(\ell\le\beta_0 n\) we have
\(\beta_0^\ell(1-\beta_0)^{n-\ell}\ge e^{-nh(\beta_0)}\).
Multiplying by \(\binom n\ell\) and summing gives the bound by the
binomial theorem. The exceptional probability for all pairs is at most
\[
 \exp\big(Cm^2\log(2m)+m\log2+n h(\beta_0)-bn(1-\beta_0)\big).
\]
Here \(b\) was fixed using only \(c\). Decrease \(\beta_0\) so that
\(h(\beta_0)<b/4\). The displayed probability tends to zero for fixed
\(m\), and even for \(n\ge C(c)m^2\log(2m)\) as \(n\to\infty\) if
\(C(c)\) is large enough. Take \(\gamma=\sqrt\xi\).
\end{proof}

\begin{proof}[Proof of Theorem~\ref{th:extend}]
Work on the event of Lemma~\ref{lem:sparse}. Let \(p\colon L_1^m\to D\)
be the quotient map. A lift of \(t\in V\otimes D\) under \(I_V\otimes p\)
is a matrix \(\mathsf{X}\) with columns in \(V\). Its \(a\)th row represents
the \(a\)th coordinate of \(t\) in \(D\).
Two such lifts differ by an element of \(V\otimes W\). By
\eqref{tensor} and the quotient property of the projective norm
\cite[Chapter~2]{Ryan},
\begin{equation}\label{minlift}
 \|t\|_{(V,|\cdot|_{2,n})\piten D}
   =\min_{A\in V\otimes W}\frac1m
     \sum_{i=1}^m |(\mathsf{X}-A)_{\cdot i}|_{2,n}.
\end{equation}
Indeed, \(V\piten L_1^m\) has norm equal to the mean of the \(L_2\)
norms of the columns. Taking the quotient by \(V\otimes W\) gives
exactly the minimum in \eqref{minlift}, attained in finite dimension.

For a nonzero tensor, normalize this minimum to one, and choose a
minimizing lift \(\mathsf{X}\). Then
\begin{equation}\label{meanone}
 \frac1m\sum_i |\mathsf{X}_{\cdot i}|_{2,n}=1.
\end{equation}
Independently for each row, choose \(Y_{a\cdot}\in W\) minimizing
\(|\mathsf{X}_{a\cdot}-Y_{a\cdot}|_{1,m}\). Set
\[
 E=\mathsf{X}-Y,\qquad \epsilon=\frac1{nm}\sum_{a,i}|E_{ai}|
 =\|t\|_{L_1^n(D)}.
\]
Since zero is an admissible choice in \(W\),
\(|E_{a\cdot}|_{1,m}\le |\mathsf{X}_{a\cdot}|_{1,m}\).
By \eqref{kash},
\(c|Y_{a\cdot}|_{2,m}\le |Y_{a\cdot}|_{1,m}\le2|\mathsf{X}_{a\cdot}|_{1,m}\).
Minkowski's inequality and \eqref{meanone} give
\begin{equation}\label{boundY}
 |Y|_{\av}\le\frac2c
 \Big(\frac1n\sum_a |\mathsf{X}_{a\cdot}|_{1,m}^2\Big)^{1/2}
 \le\frac{2}{cm}\sum_i |\mathsf{X}_{\cdot i}|_{2,n}=\frac2c .
\end{equation}

We will show that a small \(\epsilon\) would permit a change of lift
which makes the minimum in \eqref{minlift} smaller than one.
Fix \(0<\beta\le\beta_0\) and \(0<\zeta\le1\), to be chosen at the
end. Put \(\tau=(1-\beta)\delta\zeta\).
Suppose \(\epsilon\le\beta\tau\). Delete each row and each column
whose mean absolute entry in \(E\), computed before any deletion,
exceeds \(\tau\). The fraction deleted in each direction is at most
\(\epsilon/\tau\le\beta\). Let \(R,J_c\) be the retained sets and use
primes for restrictions to \(R\times J_c\).

Write \(E'=E_s+E_b\), where \(E_s\) consists of the entries of modulus
greater than \(\zeta\), with zeros elsewhere. In each retained row
the number of such entries is at most \(m\tau/\zeta\le\delta|J_c|\).
In each retained column it is at most \(n\tau/\zeta\le\delta|R|\).
We also have \(|E_b|_{\av}\le\zeta\).
The deletion is determined by \(E\) and may depend on \(V\).
Lemma~\ref{lem:sparse}
was proved simultaneously for all retained sets. The columns of
\(\mathsf{X}'\) belong to \(V_R\) and the rows of \(Y'\) to \(W_{J_c}\).
Consequently
\[
 P_{V_R^\perp}E'P_{W_{J_c}^\perp}
 =P_{V_R^\perp}\mathsf{X}'P_{W_{J_c}^\perp}-P_{V_R^\perp}Y'P_{W_{J_c}^\perp}=0.
\]
Lemma~\ref{lem:sparse}(ii) gives
\[
 \gamma\|E_s\|_{\Fr}
 \le\|P_{V_R^\perp}E_sP_{W_{J_c}^\perp}\|_{\Fr}
 =\|P_{V_R^\perp}E_bP_{W_{J_c}^\perp}\|_{\Fr}
 \le\|E_b\|_{\Fr}.
\]
Consequently
\begin{equation}\label{boundE}
 |E'|_{\av}\le(1+\gamma^{-1})\zeta.
\end{equation}

We construct a correction \(A\in V\otimes W\) as follows.
Project the rows of \(\mathsf{X}'\) onto \(W_{J_c}\), setting \(A'=\mathsf{X}'P_{W_{J_c}}\).
Each column of \(A'\) is a linear combination of columns of \(\mathsf{X}'\),
so \(P_{V_R}A'=A'\). Since also \(A'P_{W_{J_c}}=A'\), we have
\(A'=P_{V_R}A'P_{W_{J_c}}\in V_R\otimes W_{J_c}\). Also
\[
 \mathsf{X}'-A'=E'P_{W_{J_c}^\perp},\qquad
 |\mathsf{X}'-A'|_{\av}\le(1+\gamma^{-1})\zeta .
\]
By \eqref{boundY} and \eqref{boundE},
\[
 |A'|_{\av}\le |\mathsf{X}'|_{\av}
 \le |E'|_{\av}+\Big(\frac{nm}{|R||J_c|}\Big)^{1/2}|Y|_{\av}\le C(c).
\]
Let \(J_R\colon V_R\to V\) and \(J_W\colon W_{J_c}\to W\) be the inverse
restrictions in \eqref{restriction}. Set \(A=(J_R\otimes J_W)A'\).
To verify the norm of this lift, first apply \(J_R\) to each
column of \(A'\). Each squared column norm in probability \(L_2\)
increases by a factor at most \(4/\kappa^2\). The rows of the new
matrix still belong to \(W_{J_c}\), since they are linear combinations
of rows of \(A'\). Apply \(J_W\) to those rows. The corresponding
factor is at most \(4/c^2\). Averaging the squared norms in the
other coordinate at each step gives
\[
 A\in V\otimes W,\qquad A|_{R\times J_c}=A',\qquad
 |A|_{\av}\le\frac4{\kappa c}|A'|_{\av}\le C(c).
\]

For \(i\in J_c\), apply \(J_R\) to the restricted column of \(\mathsf{X}-A\).
Then Cauchy--Schwarz over \(J_c\) gives
\begin{align*}
 \frac1m\sum_{i\in J_c}|(\mathsf{X}-A)_{\cdot i}|_{2,n}
 &\le\frac2{\kappa m}\sum_{i\in J_c}|(\mathsf{X}'-A')_{\cdot i}|_{2,|R|}\\
 &\le\frac2\kappa |\mathsf{X}'-A'|_{\av}\le C(c)\zeta .
\end{align*}
For the deleted columns we use \eqref{kash} on \(V\), now for the
original \(\mathsf{X}\). Since \(|J_c^c|/m\le\beta\),
\begin{align*}
 \frac1m\sum_{i\in J_c^c}|\mathsf{X}_{\cdot i}|_{2,n}
 &\le\frac1{\kappa nm}\sum_a\sum_{i\in J_c^c}|\mathsf{X}_{ai}|\\
 &\le\kappa^{-1}\left(\epsilon+
                 \frac1{nm}\sum_a\sum_{i\in J_c^c}|Y_{ai}|\right)\\
 &\le\kappa^{-1}\big(\epsilon+\sqrt\beta\,|Y|_{\av}\big).
\end{align*}
Likewise \(m^{-1}\sum_{i\in J_c^c}|A_{\cdot i}|_{2,n}
\le\sqrt\beta\,|A|_{\av}\). Combining these bounds with \eqref{minlift}
yields
\[
 1\le\frac1m\sum_i|(\mathsf{X}-A)_{\cdot i}|_{2,n}
   \le C(c)(\zeta+\sqrt\beta+\epsilon).
\]
Choose \(\beta,\zeta\) with \(C(c)\sqrt\beta,C(c)\zeta\le1/4\) and set
\[
 \epsilon_0=\min\{\beta(1-\beta)\delta\zeta,\ 1/(4C(c))\}.
\]
If \(\epsilon\le\epsilon_0\), the right side is at most \(3/4\).
Hence every normalized tensor has \(L_1^n(D)\) norm greater than
\(\epsilon_0\). This proves \eqref{tensorbound} by homogeneity.

Finally \(D^*=(W^\perp,|\cdot|_{\infty,m})\).
The functional \(v\otimes d\mapsto (Av)(d)\) has norm at most
\(\|A\|\) for the projective norm on the left of \eqref{tensorbound},
since \(|v|_{1,n}\le |v|_{2,n}\). It has norm at most \(M\|A\|\)
on \(V\otimes D\) with the \(L_1^n(D)\) norm. Extend it by Hahn--Banach.
By \eqref{tensor} the extension represents an operator
\(\widetilde A\colon L_1^n\to D^*\). Testing on \(v\otimes d\) for all
\(d\in D\) shows that \(\widetilde A v=Av\) on \(V\).
\end{proof}

The tensor estimate also has the following Gaussian formulation.
It records the simultaneous nature of the estimate for a fixed
quotient.

\begin{corollary}\label{cor:gauss}
Suppose \(W\subset\ell_1^m\) satisfies
\(\|w\|_1\ge c\sqrt m\,\|w\|_2\) and \(D=\ell_1^m/W\).
Let \(G\) be a standard Gaussian \(n\)-by-\(k\) matrix with rows
\(g_a\tp\), where \(k=\lfloor n/2\rfloor\). With probability tending
to one as \(n\to\infty\) for fixed \(m\), every \(S\colon\ell_2^k\to D\)
satisfies
\[
 \Big\|\sum_{\ell=1}^k e_\ell\otimes Se_\ell\Big\|_{\ell_2^k\piten D}
 \le\frac{C(c)}{n}\sum_{a=1}^n\|Sg_a\|_D .
\]
\end{corollary}

\begin{proof}
Apply Theorem~\ref{th:extend} to \(V=\ran G\). Passing from probability
to counting measure in \(D\) multiplies both norms by \(m\).
The \(a\)th row of \(\sum_\ell Ge_\ell\otimes Se_\ell\) is \(Sg_a\).
The Gaussian smallest singular value estimate
\cite[Exercise~7.3.4 and Theorem~5.2.2]{Vershynin} gives \(s_k(G)\ge c_*\sqrt n\) with
probability tending to one, for a numerical \(c_*>0\) since \(k\le n/2\).
Thus \(G^{-1}\colon (V,|\cdot|_{2,n})\to\ell_2^k\) has norm at most
\(1/c_*\). Apply it in the first tensor factor of \eqref{tensorbound}.
More precisely,
\[
 \sum_\ell e_\ell\otimes Se_\ell
 =(G^{-1}\otimes I_D)\sum_\ell Ge_\ell\otimes Se_\ell .
\]
For any representation of the tensor on the right,
\(G^{-1}\) increases the sum of the products of the norms by at most
\(1/c_*\). Taking the infimum gives the assertion with \(C(c)=M(c)/c_*\).
The two events concern only \(G\), so the bound holds simultaneously
for all \(S\).
\end{proof}

\section{Construction of the Banach space}\label{sec:quotients}

We first work over the reals. Given a contraction
\(L\colon\ell_2^d\to\ker q\) with values in an earlier stage, we
must estimate, for each compact \(K\),
\[
 \sum_{a=1}^d f_a(KLe_a)=\tr(FKL),
 \qquad Fx=(f_1(x),\ldots,f_d(x)),\quad
 \sum_{a=1}^d\|f_a\|^2\le1 .
\]
To obtain a bound independent of \(d\), we use the trace in a larger
coordinate space with uniform probability on \(N\) points. If
\[
 L_1^N\xrightarrow{\ C\ }X
       \xrightarrow{\ K\ }X\xrightarrow{\ Y\ } L_\infty^N
\]
is a product of bounded maps, then
\[
 |\tr(YKC)|\le\sum_{t=1}^N |YKC e_t|_{\infty,N}
 \le\|Y\|\|K\|\|C\|\sum_{t=1}^N |e_t|_{1,N}
 =\|Y\|\|K\|\|C\|.
\]
The trace is that of the underlying matrix in \(\R^N\).

We choose three orthogonal subspaces. The first will lie in \(\ker C\)
and the last will be orthogonal to \(\ran Y\). Only the middle
subspace, of dimension \(d\), can contribute to the trace.
The relation defining \(C\) on that subspace will introduce a further
term. Repeating \(L\) with disjoint orthogonal blocks makes this term
tend to zero for every compact \(K\).

\subsection{Finite-dimensional spaces}
At stage \(j\), fix \(d_j\) before choosing \(N_j\).
Take an orthogonal decomposition in the probability \(L_2\) norm
\[
 L_2^{N_j}=W_j\oplus_2 H_j\oplus_2 R_j,\qquad
 V_j=W_j\oplus_2 H_j,\qquad S_j=H_j\oplus_2 R_j=W_j^\perp ,
\]
where \(\dim V_j=N_j/2\) and \(\dim H_j=d_j\).
Let \(I_j\colon\ell_2^{d_j}\to H_j\) be a Hilbert space isometry.
Its adjoint for the probability inner product is
\(I_j^*=N_j^{-1}I_j\tp\). In particular,
\[
 I_j^*I_j=I,\qquad
 \|I_j^*\colon L_\infty^{N_j}\to\ell_2^{d_j}\|\le1,\qquad
 S_j\cap\ker I_j^*=R_j,\qquad R_j^\perp=V_j .
\]
Indeed, \(\|I_j^*v\|_2\le |v|_{2,N_j}\le |v|_{\infty,N_j}\)
and \(\ker I_j^*=H_j^\perp=W_j\oplus_2 R_j\).
Write \(r_{jt}\tp\) for row \(t\) of \(I_j\). For \(d\ge1\), let
\(\mathcal H_d^{\,1}\) be the class of positively homogeneous real
functions on \(\R^d\) with Euclidean Lipschitz constant at most one.
Thus \(\phi(tu)=t\phi(u)\) for \(t\ge0\) and
\(|\phi(u)-\phi(v)|\le\|u-v\|_2\).

\begin{lemma}\label{lem:frames}
The spaces and frames can be chosen successively, with \(N_j\)
arbitrarily large and even, so that the following hold for numerical
constants \(\kappa>0\) and \(M\ge1\).
\begin{enumerate}
\item The spaces \(V_j,R_j,S_j\) have Kashin constant at least \(\kappa\).
\item For each \(i<j\), every map of either form
\begin{equation}\label{extpair}
 (S_j,L_1^{N_j})\longrightarrow(R_i,L_\infty^{N_i}),
 \qquad
 (V_j,L_1^{N_j})\longrightarrow(V_i,L_\infty^{N_i})
\end{equation}
extends to \(L_1^{N_j}\) with the indicated target and with norm at
most \(M\) times its given norm. The notation indicates the induced
norm on each subspace.
\item For \(g\) a standard Gaussian vector in \(\R^{d_j}\),
\begin{equation}\label{rows}
 \sup_{\phi\in\mathcal H_{d_j}^{\,1}}
 \left|\frac1{N_j}\sum_{t=1}^{N_j}\phi(r_{jt})-\E\phi(g)\right|
 \le2^{-j}.
\end{equation}
\end{enumerate}
\end{lemma}

\begin{proof}
Keep the earlier spaces fixed and put \(d=d_j\).
For even \(N\ge10d\), multiply a Haar orthogonal matrix of order
\(N\) by \(\sqrt N\). Its columns are orthonormal in \(L_2^N\).
Use successive groups of \(N/2-d,d,N/2\) columns for \(W_j,H_j,R_j\),
respectively, and the middle group for \(I_j\).
The spaces \(V_j,R_j,S_j\) are Haar subspaces with dimensions between
\(N/3\) and \(3N/5\). Lemma~\ref{lem:sparse}(i) applies to each.
For the first extension in \eqref{extpair}, apply
Theorem~\ref{th:extend} with new domain \(S_j\) and old subspace
\(W=V_i\). Then \(W^\perp=R_i\). For the second take new domain
\(V_j\) and \(W=R_i\), so \(W^\perp=V_i\).
The old subspaces have Kashin constant at least \(\kappa\).
Thus the same \(M=M(\kappa)\) works at every stage.

It remains to impose \eqref{rows}, which will be used for the dual
cotype estimate. Let \(\Gamma_N\) consist of the first \(N\) rows of
an infinite array of \(d\) independent standard Gaussian columns.
The middle frame has the law of
\[
 \Gamma_N A_N,\qquad A_N=(\Gamma_N\tp\Gamma_N/N)^{-1/2}.
\]
Indeed its columns are orthonormal for the probability inner product
and its law is invariant under left orthogonal multiplication.
For \(1\le a,b\le d\), the \((a,b)\) entry of
\(\Gamma_N\tp\Gamma_N/N\) is the empirical average of
\(g_{ta}g_{tb}\). Its expectation is one for \(a=b\) and zero
otherwise. The strong law gives almost sure convergence of all
\(d^2\) entries to those of \(I_d\). Since \(d\) is fixed, convergence
holds in operator norm. The eigenvalues of the Gram matrix therefore
lie in \([1/2,3/2]\) eventually and converge uniformly to one.
Applying \(x\mapsto x^{-1/2}\) gives \(A_N\to I_d\) almost surely. Writing \(g_t\tp\) for row \(t\) of
\(\Gamma_N\), we obtain, uniformly over \(\phi\in\mathcal H_d^{\,1}\),
\[
 \frac1N\sum_{t=1}^N|\phi(A_Ng_t)-\phi(g_t)|
 \le\|A_N-I_d\|_{\op}\frac1N\sum_{t=1}^N\|g_t\|_2\longrightarrow0 .
\]

For the Gaussian rows themselves, the restrictions of the functions
to the unit sphere are uniformly bounded by one and equicontinuous.
By Arzel\`a--Ascoli take finite nets in the uniform norm with mesh
tending to zero. The strong law holds simultaneously for all
functions in the countable union of these nets. If two functions
differ by at most \(\rho\) on the sphere, homogeneity bounds their
difference at \(x\) by \(\rho\|x\|_2\). The total error in the
empirical mean and expectation is at most
\[
 \rho\left(\frac1N\sum_t\|g_t\|_2+\E\|g\|_2\right).
\]
Let \(N\to\infty\) and then \(\rho\downarrow0\). This proves uniform
convergence, and hence \eqref{rows} with probability tending to one.
For fixed \(j\) the failures of (i), of each of the
\(2(j-1)\) extension estimates in (ii), and of (iii) have probabilities
tending to zero. Their sum tends to zero. Consequently the intersection
of the required events has positive probability for all sufficiently
large even \(N\). Independence of the three subspaces is unnecessary. We may therefore take \(N_j>N_{j-1}\).
\end{proof}

\subsection{Successive quotients}
Let \(H,H_0\) be two real copies of \(\ell_2\). Put
\[
 X_0=H\oplus_1 H_0\oplus_1\ell_1,\qquad
 Uh=(h,0,0),\qquad q_0(h,z,a)=Bh+sa .
\]
Here \(B\) is the prescribed real diagonal contraction. The summand
\(H_0\subset\ker q_0\) supplies the orthogonal blocks, and the map
\(s\) on the last summand ensures surjectivity of \(q_0\), even if
\(B=0\). To define \(s\), choose a dense sequence
\((v_i)\) in the unit sphere of \(H\) and set \(sa=\sum_i a(i)v_i\).
Then \(\|s\|\le1\). For \(h\ne0\), start at \(h_0=h\) and, as long as
\(h_\ell\ne0\), choose \(i_\ell\) such that
\[
 h_{\ell+1}=h_\ell-\|h_\ell\|v_{i_\ell},\qquad
 \|h_{\ell+1}\|\le\tfrac12\|h_\ell\|.
\]
Summing the differences \(h_\ell-h_{\ell+1}\) shows that
\(a=\sum_\ell\|h_\ell\|e_{i_\ell}\)
satisfies \(sa=h\) and \(\|a\|_1\le2\|h\|\). We use \(a=0\) for \(h=0\).
In particular \(q_0\) is a contractive surjection and \(q_0U=B\).

Fix the constants \(\kappa\le1\) and \(M\) of Lemma~\ref{lem:frames}.
Since \(V_j\) in the \(L_1\) norm is isomorphic to Hilbert space
with distortion at most \(1/\kappa\), Pisier's lifting theorem
\cite[Proposition~2.1]{Pisier} gives a number \(C_{\mathrm{lift}}\ge1\),
depending only on \(\kappa\), with the following property.
For each finite family \(\bar y_i\in L_1^{N_j}/V_j\) there are
representatives \(y_i\in L_1^{N_j}\) with
\begin{equation}\label{pisierlift}
 \Rads{y_i}\le C_{\mathrm{lift}}\Rads{\bar y_i}.
\end{equation}
Choose \(\eta>0\) once and for all so small that
\begin{equation}\label{eta}
 4\eta<\kappa/\sqrt2,\qquad
 (1+M)\frac{2\eta}{\kappa}\le\tfrac12,\qquad
 (1+C_{\mathrm{lift}})\frac{2\eta}{\kappa}\le\tfrac12 .
\end{equation}
The first inequality is used in the complexification and the other
two in the extension and lifting estimates, respectively.

At stage \(j\) take a contraction
\(L_j\colon\ell_2^{d_j}\to\ker q_{j-1}\) and a coordinate isometry
\(J_j\colon\ell_2^{d_j}\to H_0\). The choices are specified below.
Use Lemma~\ref{lem:frames} for this \(d_j\). Put
\[
 u_j=\eta(L_j+J_j),\qquad
 A_jv=u_jI_j^*v\quad(v\in V_j).
\]
We identify \(H_0\) with its initial copy in \(X_{j-1}\).
Each \(v\in V_j\) has a unique expression \(w+I_jh\), \(w\in W_j\).
Then \(A_jv=u_jh\), and
\begin{equation}\label{smallAj}
 \|A_jv\|\le 2\eta\|h\|_2\le 2\eta |v|_{2,N_j}
          \le(2\eta/\kappa)|v|_{1,N_j}.
\end{equation}
The term \(J_j\) allows a later extension to vanish on the new
summand. Indeed the relation defining \(C_j\) below will imply
\[
 Y_j C_j=0 \quad\Longrightarrow\quad Y_j L_j=-Y_j J_j .
\]
Without \(J_j\), this would force \(Y_j L_j=0\), in general
incompatible with the prescribed values of \(F L_j\).
The coordinate map \(\rho_j\) in \eqref{rho} lets us choose the
values on \(J_j\ell_2^{d_j}\) without changing those on
\(L_j\ell_2^{d_j}\).

We impose the relation \(v=A_jv\) by a single quotient,
\begin{equation}\label{pushout}
 X_j=(X_{j-1}\oplus_1 L_1^{N_j})/
          \{(A_jv,-v):v\in V_j\}.
\end{equation}
The subspace in the denominator is finite dimensional. For the
class \([x,y]\) the norm is
\begin{equation}\label{quotnorm}
 \|[x,y]\|=\inf_{v\in V_j}
   \big(\|x-A_jv\|+|y+v|_{1,N_j}\big).
\end{equation}
In particular \(\|[x,0]\|=\|x\|\). Indeed,
\(\|x-A_jv\|+|v|_{1,N_j}\ge\|x-A_jv\|+\|A_jv\|\ge\|x\|\),
and \(v=0\) gives equality. We use this isometric inclusion from now on.

Set \(C_jy=[0,y]\) and \(q_j[x,y]=q_{j-1}x\).
Since \(q_{j-1}A_j=0\), the second definition is independent of the
representative. Both maps are contractions. The relations we will
use in the trace computation are
\begin{equation}\label{links}
 C_jW_j=0,\qquad C_jI_j=\eta(L_j+J_j),\qquad q_jC_j=0 .
\end{equation}
There are two useful descriptions of \eqref{pushout}. First, the map
\[
 Q_j\colon X_j\to L_1^{N_j}/V_j,\qquad Q_j[x,y]=y+V_j
\]
identifies \(X_j/X_{j-1}\) isometrically with \(L_1^{N_j}/V_j\).
Indeed, in \eqref{quotnorm} take the additional infimum over \(x-z\)
in place of \(x\), \(z\in X_{j-1}\). For each \(v\) the first term
can then be made zero. Second,
\begin{equation}\label{dualeq}
 X_j^*=\big\{(f,z)\in X_{j-1}^*\oplus_\infty(S_j,L_\infty^{N_j}):
                    I_j^*z=u_j^*f\big\}.
\end{equation}
In fact \(f(x)+\ip{y}{z}_{N_j}\) descends to the quotient precisely
when \(\ip{v}{z}_{N_j}=f(A_jv)\) for all \(v\in V_j\). Taking first
\(v\in W_j\), then \(v=I_jh\), gives respectively \(z\in S_j\) and
the displayed identity. The norm is \(\max(\|f\|,|z|_{\infty,N_j})\).

Let \(X_{\R}\) be the completion of \(\bigcup_j X_j\). The maps \(q_j\)
are consistent and extend to a contraction \(q\) on \(X_{\R}\). The
lifts in \(X_0\) show it is onto. Write \(P_{\R}=\ker q\).
We give the choice rule recursively, using only stages already constructed.

As soon as \(X_\ell\) is constructed, for each \(d\ge1\) choose a
countable dense family of contractions \(\ell_2^d\to\ker q_\ell\)
whose basis images have representatives of finite support in the
\(H_0\) coordinate. Such maps are dense. Indeed, write each \(Le_i\)
as \(x_i^0+\sum_{k\le\ell}C_k y_{ik}\), \(x_i^0\in X_0\).
Truncating the \(H_0\) coordinate of \(x_i^0\) leaves its image under
\(q\) unchanged. The resulting maps \(L^{(n)}\) satisfy
\[
 \|L^{(n)}-L\|\le
 \Big(\sum_{i=1}^d\|L^{(n)}e_i-Le_i\|^2\Big)^{1/2}\longrightarrow0 .
\]
Divide by \(\max(1,\|L^{(n)}\|)\) to keep the norm at most one.
Separability gives the countable family. Fix the representatives
when the map is listed.

Use each listed map infinitely often as \(L_j\) at later stages with
its original dimension. For instance, order the quadruples consisting
of a stage, a dimension, a list index and a repetition number by
increasing sum, breaking ties lexicographically. At each stage take
the first unused quadruple whose indicated space has been constructed.
Each quadruple eventually becomes eligible and has only finitely
many predecessors.

For \(J_j\) use \(d_j\) fresh coordinates of \(H_0\), disjoint from all
earlier blocks and from the finite \(H_0\) supports of the chosen
representatives of \(L_i e_a\) for \(i\le j\). Extract these coordinates
on \(X_0\) and use zero on the earlier \(L_1^{N_i}\) summands.
This defines a contraction
\begin{equation}\label{rho}
 \rho_j\colon X_{j-1}\to\ell_2^{d_j},\qquad
 \rho_j J_j=I,\qquad \rho_j L_j=0 .
\end{equation}
To verify this on the quotient, start with the coordinate extraction
\(r_0\) on \(X_0\). Suppose it has descended to a contraction
\(r_{i-1}\) on \(X_{i-1}\) for some \(i<j\), with \(r_{i-1} C_k=0\) for \(1\le k<i\). The fixed representatives of \(L_i e_a\)
and the vectors \(J_i e_a\) have zero coordinates in the new block.
Hence
\[
 r_{i-1}A_iv=\eta\,r_{i-1}(L_i+J_i)I_i^*v=0
 \qquad(v\in V_i).
\]
It follows that \(r_i[x,y]=r_{i-1}x\) is well defined. For every
\(v\in V_i\),
\[
 \|r_i[x,y]\|_2=\|r_{i-1}(x-A_iv)\|_2
 \le\|x-A_iv\|+|y+v|_{1,N_i}.
\]
Taking the infimum proves contractivity. Thus
\(\rho_j=r_{j-1}\) is defined on all of \(X_{j-1}\).
On \(J_j\ell_2^{d_j}\) it extracts precisely the inserted coordinates,
and on the representatives of \(L_je_a\) it is zero.
This proves \eqref{rho}.

For later use the listed contractions are dense even among contractions
\(\ell_2^d\to P_{\R}\). To see this, let \(x\in P_{\R}\) and
\(\|x-y\|<\epsilon\) with \(y\in X_\ell\). Since
\(\|q_\ell y\|\le\epsilon\), take \(v\in X_0\) with
\(q_0v=q_\ell y\) and \(\|v\|\le2\epsilon\).
Then \(y-v\in\ker q_\ell\) and \(\|x-(y-v)\|\le3\epsilon\).
Approximate all basis images at a common stage and use the preceding
operator norm estimate and rescaling.

Finally, for every compact \(K\colon X_{\R}\to X_{\R}\),
\begin{equation}\label{KJ}
 \|KJ_j\|\longrightarrow0 .
\end{equation}
Otherwise some unit vectors in the mutually orthogonal blocks \(J_j\ell_2^{d_j}\)
would have images bounded away from zero along a subsequence.
Such vectors form an orthonormal sequence \((z_\ell)\) in
\(H_0\). For every \(f\in X_{\R}^*\), Bessel's inequality gives
\[
 \sum_\ell |f(z_\ell)|^2\le\|f|_{H_0}\|^2 .
\]
Thus \(z_\ell\to0\) weakly in \(X_{\R}\). Compactness yields
a subsequence of \(Kz_\ell\) converging in norm. Its weak limit
is zero, so its norm limit is zero, a contradiction. The identities \eqref{rho} will enforce a quotient
relation exactly, and \eqref{KJ} will remove the extra term from the trace.

\section{The trace estimate}\label{sec:trace}

We prove Theorem~\ref{th:space}(i) on the real space.
Fix \(d\) and a listed contraction \(L\colon\ell_2^d\to P_{\R}\).
By duality, to estimate \((\sum_a\|KLe_a\|^2)^{1/2}\) it suffices
to bound
\[
 \sum_{a=1}^d f_a(KLe_a)=\tr(FKL),\qquad
 Fx=(f_a(x))_{a=1}^d,\qquad \sum_a\|f_a\|^2\le1 .
\]
For each repetition \(L_j=L\) we have \(C_jI_j=\eta(L+J_j)\).
We shall replace \(F\) by \(I_j^*Y_j\), with \(Y_j\) taking values in
\(V_j\) in the supremum norm. Only the diagonal block on \(H_j\)
will contribute to the trace of \(Y_jKC_j\); the diagonal blocks
on \(W_j\) and \(R_j\) will have zero trace.
The bound on \(\|Y_j\|\) must be independent of \(j\).
Extending its scalar coordinates separately would give no reason
for its values to lie in \(V_j=R_j^\perp\). The range condition
can be imposed by duality.
For \(y\in S_j=H_j\oplus_2R_j\) we want the functional
\(x\mapsto\ip{Y^0x}{y}_{N_j}\) to be
\[
 x\longmapsto\ip{Fx}{I_j^*y}.
\]
On \(H_j\) this prescribes the required coordinates. On \(R_j\)
it is zero and therefore enforces the range condition. We now
extend this family of functionals to all of \(L_1^{N_j}\).

\begin{lemma}\label{lem:back}
Let \(f_1,\ldots,f_{d_j}\in X_{\R}^*\) satisfy
\(\sum_a\|f_a\|^2\le1\), and let \(Fx=(f_a(x))_{a=1}^{d_j}\).
There is a map \(Y^0\colon X_{j-1}\to(V_j,L_\infty^{N_j})\) with
\[
 I_j^*Y^0=F|_{X_{j-1}},\qquad \|Y^0\|\le C_3,
\]
where \(C_3\) is independent of \(j\) and of the functionals.
\end{lemma}

\begin{proof}
On \((S_j,L_1^{N_j})\) define
\(a(y)=(F|_{X_{j-1}})^*I_j^*y\).
Since \(\|F\|\le1\) and \(S_j\) has Kashin constant at least
\(\kappa\), we have
\[
 \|a(y)\|\le\|I_j^*y\|_2\le |y|_{2,N_j}\le\kappa^{-1}|y|_{1,N_j}.
\]
For \(0\le i<j\) let \(a_i(y)=a(y)|_{X_i}\).
We construct extensions
\(\widetilde a_i\colon L_1^{N_j}\to X_i^*\) in increasing order of
\(i\). The domain remains fixed while the codomain changes at each
step.

We start with \(X_0^*=H^*\oplus_\infty H_0^*\oplus_\infty\ell_\infty\).
For the \(\ell_\infty\) component, each scalar coordinate has norm
at most \(\kappa^{-1}\) as a functional on \((S_j,L_1^{N_j})\).
Hahn--Banach gives extensions of all coordinates with the same
bound. The extended coordinates define a map into \(\ell_\infty\) of norm
at most \(\kappa^{-1}\). For the Hilbert components we need the
sum of the squares of the coordinate norms.
For the \(H^*\) component, let \((e_b)\) be an orthonormal basis of
\(H\). Its \(b\)th coordinate on \(S_j\) is
\[
 \psi_b(y)=\sum_{a=1}^{d_j}(I_j^*y)_a f_a(e_b).
\]
Cauchy--Schwarz gives \(\|\psi_b\|\le
\kappa^{-1}(\sum_a|f_a(e_b)|^2)^{1/2}\) for the \(L_1^{N_j}\) norm.
Consequently
\[
 \sum_b\|\psi_b\|^2\le\kappa^{-2}\sum_a\|f_a|_H\|^2\le\kappa^{-2}.
\]
Extend each \(\psi_b\) by Hahn--Banach without increasing its norm.
The displayed inequality makes the extended coordinates square
summable for every \(y\), with norm at most \(\kappa^{-1}|y|_{1,N_j}\).
The same argument applies to \(H_0^*\). With the maximum norm we obtain
\(\widetilde a_0\colon L_1^{N_j}\to X_0^*\) of norm at most \(1/\kappa\).

Let \(1\le i<j\) and suppose \(\widetilde a_{i-1}\) has been
constructed. By \eqref{dualeq} we can write
\[
 a_i=(a_{i-1},b_i),\qquad b_i\colon S_j\to S_i,\qquad
 I_i^*b_i=u_i^*a_{i-1},\qquad \|b_i\|\le\kappa^{-1}.
\]
By \eqref{dualeq}, a second component \(B_i\) of an extension
must satisfy
\[
 I_i^*B_i=u_i^*\widetilde a_{i-1}.
\]
This prescribes the \(H_i\) component of \(B_i\); the discrepancy on
\(S_j\) will be corrected by an operator into \(R_i\).

For an atom \(y=N_je_t\), the functional on \(V_i\) defined by
\[
 v\longmapsto \big(\widetilde a_{i-1}(y)\big)(A_iv)
\]
has norm at most \((2\eta/\kappa)\|\widetilde a_{i-1}\|\) by
\eqref{smallAj}. Extend it to \(L_1^{N_i}\) by Hahn--Banach and let
\(B_i y\in L_\infty^{N_i}\) represent the extension.
For \(w\in W_i\) we have \(A_iw=0\), so
\(\ip{w}{B_iy}_{N_i}=0\) and \(B_iy\in S_i\). For \(h\in\ell_2^{d_i}\),
\[
 \ip{h}{I_i^*B_iy}
 =\ip{I_i h}{B_iy}_{N_i}
 =\widetilde a_{i-1}(y)(A_iI_i h)
 =\widetilde a_{i-1}(y)(u_i h).
\]
Choose an extension for each atom and extend \(B_i\) linearly to
\(L_1^{N_j}\). If \(y=\sum_t c_t N_j e_t\), then
\(|y|_{1,N_j}=\sum_t|c_t|\). Hence
\[
 |B_i y|_{\infty,N_i}\le
     |y|_{1,N_j}\max_t |B_i(N_j e_t)|_{\infty,N_i}.
\]
Testing on an atom proves equality for the operator norm. Thus
\[
 I_i^*B_i=u_i^*\widetilde a_{i-1},\qquad
 \|B_i\|\le(2\eta/\kappa)\|\widetilde a_{i-1}\|.
\]
For \(y\in S_j\) the induction hypothesis now gives
\[
 I_i^*(b_i y-B_i y)
   =u_i^*(a_{i-1}y-\widetilde a_{i-1}y)=0 .
\]
Both values lie in \(S_i\), so their difference belongs to
\(S_i\cap\ker I_i^*=R_i\). The first extension in \eqref{extpair}
gives \(E_i\colon L_1^{N_j}\to R_i\) with
\[
 E_i|_{S_j}=b_i-B_i|_{S_j},\qquad
 \|E_i\|\le M(\kappa^{-1}+\|B_i\|).
\]
Now \(\widetilde a_i=(\widetilde a_{i-1},B_i+E_i)\) takes values in
\(X_i^*\) by \eqref{dualeq}, since \(I_i^*E_i=0\). It extends \(a_i\).
By the maximum norm and \eqref{eta},
\begin{align*}
 \|\widetilde a_i\|
 &\le\max\big\{\|\widetilde a_{i-1}\|,\ M/\kappa+(1+M)\|B_i\|\big\}\\
 &\le\max\big\{\|\widetilde a_{i-1}\|,\ M/\kappa+
                   \tfrac12\|\widetilde a_{i-1}\|\big\}.
\end{align*}
If \(\|\widetilde a_{i-1}\|\le2M/\kappa\), the second entry of
the maximum is at most \(M/\kappa+M/\kappa\). The initial bound is
\(1/\kappa\), so \(\|\widetilde a_i\|\le C_3=2M/\kappa\) at every
stage, independently of \(j\).

For \(x\in X_{j-1}\), define \(Y^0x\) by
\(\ip{Y^0x}{y}_{N_j}=(\widetilde a_{j-1}(y))(x)\).
The bound just obtained gives \(|Y^0x|_{\infty,N_j}\le C_3\|x\|\).
For \(y\in S_j\) the right side is \(\ip{Fx}{I_j^*y}\).
It is zero on \(R_j\), which gives \(Y^0x\in V_j\). Taking \(y=I_jh\)
gives \(\ip{I_j^*Y^0x}{h}=\ip{Fx}{h}\), as required.
\end{proof}

\begin{lemma}\label{lem:forward}
For the same functionals there exists
\(Y_j\colon X_{\R}\to(V_j,L_\infty^{N_j})\) with
\[
 \|Y_j\|\le3C_3,\qquad Y_jC_j=0,\qquad
 I_j^*Y_jx=Fx\quad(x\in X_{j-1},\ \rho_jx=0).
\]
\end{lemma}

\begin{proof}
To extend by zero on the new \(L_1^{N_j}\), we must annihilate
\(A_jV_j\). On \(X_{j-1}\) put
\[
 D_j=I-(L_j+J_j)\rho_j,\qquad Y_j=Y^0D_j .
\]
Here \(Y^0\) is the map of Lemma~\ref{lem:back}.
By \eqref{rho}, \(\rho_j(L_j+J_j)=I\). Hence
\(D_j(L_j+J_j)=0\), \(D_j|_{\ker\rho_j}=I\) and \(\|D_j\|\le3\).
In particular \(Y_jA_j=0\). For any \(v\in V_j\), we have
\[
 Y^0D_j(x-A_jv)=Y^0D_jx,\qquad
 |Y^0D_jx|_{\infty,N_j}\le 3C_3(\|x-A_jv\|+|y+v|_{1,N_j}).
\]
The formula \(Y_j[x,y]=Y^0D_jx\) thus descends to \(X_j\) with
norm at most \(3C_3\) by \eqref{quotnorm}. Taking \(x=0\) gives
\(Y_jC_j=0\). If \(x\in X_{j-1}\) and \(\rho_j x=0\), then
\(I_j^*Y_jx=I_j^*Y^0x=Fx\).

Suppose \(Y\) is the map constructed on \(X_{k-1}\) for \(k>j\).
A possible extension has the form
\([x,y]\mapsto Yx+B_ky\), where \(B_k\) is to be chosen.
For it to give zero on each of the relations \((A_kv,-v)\),
we need \(B_kv=YA_kv\) on \(V_k\). The map \(YA_k\) already has
range in \(V_j\), with the \(L_\infty^{N_j}\) norm. Apply the second extension
in \eqref{extpair} to the indices \(j<k\). By \eqref{smallAj}
there is \(B_k\colon L_1^{N_k}\to V_j\) such that
\[
 B_k|_{V_k}=YA_k,\qquad
 \|B_k\|\le(2M\eta/\kappa)\|Y\|\le\|Y\| .
\]
Thus the map \([x,y]\mapsto Yx+B_ky\) is well defined on \(X_k\).
For \(v\in V_k\) its value equals \(Y(x-A_kv)+B_k(y+v)\).
Taking the infimum in \eqref{quotnorm} shows that its norm is at most
\(\|Y\|\). The successive extensions agree and have a common bound,
so they extend to the completion.
\end{proof}

\begin{proposition}\label{prop:trace}
Every compact \(K\colon X_{\R}\to X_{\R}\) satisfies
\(\pi_2(K|_{P_{\R}})\le(3C_3/\eta)\|K\|\).
\end{proposition}

\begin{proof}
Fix \(L,F\) as at the beginning of the section. Along the repetitions
\(L_j=L\), \(d_j=d\), use Lemma~\ref{lem:forward} and form
\(D=Y_jKC_j\) on \(\R^{N_j}\). In the coordinate basis,
\begin{equation}\label{tracebd}
 |\tr D|\le\sum_{t=1}^{N_j}|Y_jKC_je_t|_{\infty,N_j}
 \le\sum_{t=1}^{N_j}3C_3\|K\|\frac1{N_j}=3C_3\|K\|.
\end{equation}
Indeed, \(\tr D=\sum_t(De_t)_t\) and
\(|(De_t)_t|\le |De_t|_{\infty,N_j}\).
The map \(C_j\) has norm at most one for the probability \(L_1\)
norm on its domain. Thus \(\|C_je_t\|\le |e_t|_{1,N_j}=1/N_j\).
The trace itself is the ordinary matrix trace, with no normalization.
The factor \(1/N_j\) cancels the number of diagonal entries, which
is why \eqref{tracebd} is uniform in \(j\).

For the second computation take orthonormal bases of \(W_j\)
and \(R_j\) for the probability \(L_2\) inner product. Between these
bases insert the vectors \(I_je_1,\ldots,I_je_d\), which form an
orthonormal basis of \(H_j\). With this orthonormal basis \(\mathcal B\), the same trace is
\[
 \tr D=\sum_{v\in\mathcal B}\ip{Dv}{v}_{N_j}.
\]
The change of inner product introduces no extra multiplier.
Indeed \(\sqrt{N_j}e_t\) has norm one for this inner product and
\(\ip{D(\sqrt{N_j}e_t)}{\sqrt{N_j}e_t}_{N_j}=(De_t)_t\).
For \(w\in W_j\), \(Dw=0\) since \(C_jw=0\).
For \(r\in R_j\) we have \(\ip{Dr}{r}_{N_j}=0\) since the range
of \(Y_j\) lies in \(R_j^\perp\). Hence
\[
 \tr D=\sum_{a=1}^d\ip{DI_je_a}{I_je_a}_{N_j}
      =\sum_{a=1}^d\ip{I_j^*DI_je_a}{e_a}.
\]
The factor \(N_j^{-1}\) in the probability inner product is
already included in \(I_j^*\). Substituting \eqref{links} gives
\begin{equation}\label{traceid}
 \tr D=\tr(I_j^*DI_j)
      =\eta\tr\big(I_j^*Y_jK(L+J_j)\big).
\end{equation}
The last trace is in dimension \(d\), which is fixed.

We claim that \(I_j^*Y_jx\to Fx\) for every \(x\in X_{\R}\) along
these repetitions. First let \(x=x_0+\sum_{k=1}^\ell C_k y_k\) with
\(x_0\in X_0\) of finite support in the \(H_0\) coordinate.
For \(j>\ell\), \(\rho_j C_k=0\) for all \(k\le\ell\).
The disjoint coordinate blocks of \(J_j\) can meet the given
finite support for only finitely many \(j\). Hence eventually
\(x\in X_{j-1}\) and \(\rho_j x=0\). Thus equality holds eventually
by Lemma~\ref{lem:forward}. Such vectors are dense. For an arbitrary
\(x\) and one such vector \(x_0\), the bound \(\|I_j^*Y_j\|\le3C_3\)
gives
\[
 \limsup_j\|I_j^*Y_jx-Fx\|_2\le(3C_3+1)\|x-x_0\|.
\]
This proves the claim, since we can make \(\|x-x_0\|\) arbitrarily
small. Applying it to the \(d\) fixed vectors \(KLe_a\) yields
\[
 \tr(I_j^*Y_jKL)
 =\sum_{a=1}^d\ip{I_j^*Y_jKLe_a}{e_a}
 \longrightarrow \sum_{a=1}^d f_a(KLe_a).
\]
The input vectors \(KJ_je_a\) in the other trace depend on \(j\),
so pointwise convergence does not justify this second limit.
Instead \(\|I_j^*Y_j\|\le 3C_3\) and \eqref{KJ} give
\[
 |\tr(I_j^*Y_jKJ_j)|\le 3dC_3\|KJ_j\|\longrightarrow0 .
\]
Passing to the limit in \eqref{tracebd}--\eqref{traceid} yields
\[
 \Big|\sum_{a=1}^d f_a(KLe_a)\Big|\le (3C_3/\eta)\|K\|.
\]
To pass from listed contractions to an arbitrary contraction
\(L\colon\ell_2^d\to P_{\R}\), take listed \(L^{(m)}\to L\) in norm
with this fixed \(d\). The corresponding difference is at most
\[
 \Big|\sum_a f_a(K(L^{(m)}-L)e_a)\Big|
 \le\sqrt d\,\|K\|\,\|L^{(m)}-L\|\longrightarrow0 .
\]
The estimate for the limit still has constant \(3C_3/\eta\),
independent of \(d\).

For \(z_a=KLe_a\), the supremum over the tests is
\(s=(\sum_a\|z_a\|^2)^{1/2}\). Cauchy--Schwarz gives the upper bound.
For \(s>0\) take norming functionals \(g_a\) with
\(g_a(z_a)=\|z_a\|\), \(\|g_a\|\le1\), and put \(f_a=\|z_a\|g_a/s\).
Then \(\sum_a\|f_a\|^2\le1\) and \(\sum_a f_a(z_a)=s\).
Finally, for any nonzero tuple \(x=(x_a)\) in \(P_{\R}\), use the
contraction \(Le_a=x_a/w_2(x)\). Multiplying by \(w_2(x)\) gives
\eqref{defpi} with the stated constant.
\end{proof}

\section{Cotype estimates}\label{sec:cotype}

The estimates in this section prove Theorem~\ref{th:space}(ii) and
(iii). We first lift Rademacher sums to the initial coordinates,
then use the frames \(I_j\) to estimate the cotype of the dual.

\subsection{Lifting Rademacher sums}
Let
\[
 \Zsp=X_0\oplus_1\Big(\bigoplus_{j\ge1} L_1^{N_j}\Big)_1,\qquad
 \Lambda(x_0,(y_j)_j)=x_0+\sum_{j\ge1}C_jy_j .
\]
The series converges absolutely and \(\|\Lambda\|\le1\).
Let \(\Zsp_j\) be the partial sum up to \(j\) and
\(\Lambda_j=\Lambda|_{\Zsp_j}\colon\Zsp_j\to X_j\).

\begin{lemma}\label{lem:rad}
For every \(x_1,\ldots,x_d\in X_{\R}\) there are \(z_i\in\Zsp\)
with \(\Lambda z_i=x_i\) and
\begin{equation}\label{liftreal}
 \Rads{z_i}\le C_4\Rads{x_i}.
\end{equation}
\end{lemma}

\begin{proof}
For a sign sum \(x=\sum_i\ve_i x_i\) with \(x_i\in X_j\), let
\[
 c_j(x)=\inf\left\{\Rads{z_i}:z_i\in\Zsp_j,\ \Lambda_jz_i=x_i
                  \text{ for all }i\right\}.
\]
We prove \(c_j(x)\le C_*\E\|x\|\) with \(C_*=2C_{\mathrm{lift}}\).
For \(j=0\), \(\Lambda_0\) is the identity.

Suppose the bound holds at \(j-1\). For each point \(\ve\) of the
finite sign cube, write
\[
 x(\ve)=v(\ve)+C_j y(\ve),\qquad v(\ve)\in X_{j-1},\quad
 y(\ve)\in L_1^{N_j}.
\]
By the quotient norm we may take
\(\E(\|v\|+|y|_{1,N_j})\) arbitrarily close to \(\E\|x\|\).
The choice can be made independently at every point because
the cube is finite. These representatives need not be sign sums.
Taking their first coefficients directly would introduce the norm
of the Rademacher projection, for which we have no uniform bound.
Its image in the quotient is already a sign sum. Indeed, if
\(p_j\colon L_1^{N_j}\to L_1^{N_j}/V_j\) is the quotient map, then
\[
 p_j y(\ve)=Q_jx(\ve)=\sum_i\ve_i Q_jx_i .
\]
Apply \eqref{pisierlift} to the \(Q_jx_i\). We obtain a sign sum
\(y'=\sum_i\ve_i y'_i\) such that
\[
 y-y'\in V_j\ \text{pointwise},\qquad
 \E|y'|_{1,N_j}\le C_{\mathrm{lift}}\,\E\|p_jy\|
                     \le C_{\mathrm{lift}}\,\E|y|_{1,N_j}.
\]
Here \(\|p_jy\|\le|y|_{1,N_j}\) holds pointwise. On \(V_j\)
we have \(C_j=A_j\) after identifying \(X_{j-1}\) with its copy
in \(X_j\). Thus the difference \(x-C_jy'\) is a sign sum and
\[
 x-C_jy'=v+A_j(y-y')\in X_{j-1}
\]
pointwise. Its coefficients belong to \(X_{j-1}\), since multiplication
by \(\ve_i\) followed by averaging recovers the \(i\)th coefficient.
Write \(v'_i=x_i-C_jy_i'\). For any \(z_i'\in\Zsp_{j-1}\) with
\(\Lambda_{j-1}z_i'=v'_i\), the vector \((z_i',y_i')\) maps to
\(x_i\). The two coordinate norms add in \(\Zsp_j\). Taking the
infimum over these \(z_i'\) gives
\[
 c_j(x)\le c_{j-1}(x-C_jy')+\E|y'|_{1,N_j}.
\]
By induction and \eqref{smallAj},
\begin{align*}
 c_j(x)
 &\le C_*\E\|x-C_jy'\|+\E|y'|_{1,N_j}\\
 &\le C_*\E\|v\|+C_*\frac{2\eta}{\kappa}\E|y-y'|_{1,N_j}
        +\E|y'|_{1,N_j}\\
 &\le C_*\E\|v\|+
 \left(C_*\frac{2\eta}{\kappa}(1+C_{\mathrm{lift}})+C_{\mathrm{lift}}\right)
        \E|y|_{1,N_j}.
\end{align*}
The parenthesis is at most \(C_*/2+C_{\mathrm{lift}}=C_*\) by \eqref{eta}.
Taking the infimum over the initial representatives gives
\(c_j(x)\le C_*\E\|x\|\), with the same constant for every \(j\).

For a sign sum \(x\) in the completion, the zero case is immediate.
Otherwise choose sign sums \(x^{(m)}\) at finite stages, using the
same \(d\) signs, such that
\(\E\|x-x^{(m)}\|\le2^{-m}\E\|x\|\), and put \(x^{(0)}=0\).
By the triangle inequality and \(x^{(0)}=0\),
\[
 \sum_{m\ge1}\E\|x^{(m)}-x^{(m-1)}\|
 \le\E\|x\|+2\sum_{m\ge1}\E\|x^{(m)}-x\|\le3\E\|x\|.
\]
Lift each difference to a sign sum \(z^{(m)}\) in \(\Zsp\) with
\(\E\|z^{(m)}\|\le2C_*\E\|x^{(m)}-x^{(m-1)}\|\).
The series \(z=\sum_m z^{(m)}\) converges in \(L_1\) on the sign cube
with values in \(\Zsp\). Since
\(\|\E(\ve_i v)\|\le\E\|v\|\), the coefficients of the partial
sums converge to \(z_i=\E(\ve_i z)\). There are only \(d\)
coefficients, so \(z=\sum_i\ve_i z_i\). Moreover,
\[
 \Lambda z_i=\lim_{N\to\infty}
 \E\bigg(\ve_i\sum_{m=1}^N(x^{(m)}-x^{(m-1)})\bigg)
 =\E(\ve_i x)=x_i .
\]
This gives \eqref{liftreal} with \(C_4=6C_*\).
\end{proof}

The scalar and Hilbert space Khintchine inequalities \cite{DJT,MP}
give, respectively,
\begin{equation}\label{kh}
 \sum_\nu\Big(\sum_i|a_i(\nu)|^2\Big)^{1/2}
   \le C\E\Big\|\sum_i\ve_i a_i\Big\|_1,\qquad
 \lsq{h_i}\le C\Rads{h_i}.
\end{equation}
For the first inequality apply scalar Khintchine at each coordinate
and sum. Its left side dominates \((\sum_i\|a_i\|_1^2)^{1/2}\) by
Minkowski's inequality. The same argument applies to \(L_1^{N_j}\)
with the normalizing factor \(1/N_j\).

Use the lifts of Lemma~\ref{lem:rad}, writing \(z_i^{(k)}\) for the
individual coordinates in the full \(\ell_1\) sum, including the three
coordinates of \(X_0\). Then
\begin{align*}
 \lsq{x_i}
 &\le\lsq{z_i}\le\sum_k\Big(\sum_i\|z_i^{(k)}\|^2\Big)^{1/2}\\
 &\le C\sum_k \E\Big\|\sum_i\ve_i z_i^{(k)}\Big\|
  =C\Rads{z_i}\le CC_4\Rads{x_i}.
\end{align*}
This proves cotype two of \(X_{\R}\).
If the \(X_0\) coordinate of \(z_i\) is \((h_i,z_i',a_i)\), then
\(qx_i=Bh_i+sa_i\), because \(qC_j=0\) for every \(j\).
Keeping the \(H\) and \(\ell_1\) contributions in \eqref{kh} gives
\begin{align*}
 \lsq{h_i}+\sum_\nu\Big(\sum_i|a_i(\nu)|^2\Big)^{1/2}
 &\le C\left(\Rads{h_i}+\E\Big\|\sum_i\ve_i a_i\Big\|_1\right)\\
 &\le C\E\Big\|\sum_i\ve_i z_i\Big\|_{\Zsp}
 \le CC_4\Rads{x_i}.
\end{align*}
This proves \eqref{radq} over the reals.

\subsection{Cotype of the dual}
The empirical estimate \eqref{rows} allows us to test arbitrary
finite families of functionals against a Gaussian sum. We first test on \(P_{\R}\).

\begin{lemma}\label{lem:gausstest}
Let \(g=(g_i)_{i=1}^d\) be a standard Gaussian vector in \(\R^d\).
If \(f_i\in X_{\R}^*\) and \(L\colon\ell_2^d\to P_{\R}\), then
\begin{equation}\label{gausstest}
 \Big|\sum_i f_i(Le_i)\Big|
 \le \eta^{-1}\|L\|\E\Big\|\sum_i g_i f_i\Big\|.
\end{equation}
\end{lemma}

\begin{proof}
First take a listed contraction \(L\) and its repetitions \(L_j=L\).
The vectors \(y_{jt}=C_j(N_j e_t)\) have norm at most one.
Since \(r_{jt,i}\) is the \(i\)th entry of row \(t\) of \(I_j\),
\[
 I_j e_i=N_j^{-1}\sum_{t=1}^{N_j}r_{jt,i}(N_j e_t),\qquad
 \eta(L+J_j)e_i=C_jI_j e_i=N_j^{-1}\sum_t r_{jt,i}y_{jt}.
\]
Apply \(f_i\) to the last equality, sum over \(i\), and interchange
the two finite sums. This gives
\[
 \eta\sum_i f_i((L+J_j)e_i)
   =\frac1{N_j}\sum_{t=1}^{N_j}\Big(\sum_i r_{jt,i}f_i\Big)(y_{jt}).
\]
Put \(\phi(v)=\|\sum_i v_if_i\|\) and \(D=(\sum_i\|f_i\|^2)^{1/2}\).
The case \(D=0\) is immediate. Otherwise
\[
 |\phi(v)-\phi(v')|\le\Big\|\sum_i(v_i-v_i')f_i\Big\|
                    \le D\|v-v'\|_2 .
\]
Thus \(\phi/D\in\mathcal H_d^{\,1}\). Using \eqref{rows} gives
\[
 \eta\Big|\sum_i f_i((L+J_j)e_i)\Big|
 \le\frac1{N_j}\sum_t\phi(r_{jt})\le\E\phi(g)+2^{-j}D .
\]
For each fixed \(i\), \(J_je_i\) is weakly null, since the blocks
are disjoint in \(H_0\). Therefore
\(\sum_{i=1}^d f_i(J_je_i)\to0\) with \(d\) fixed.
Also \(2^{-j}D\to0\) because the tuple of functionals is fixed.
Passing to the limit gives \eqref{gausstest} for the listed
contractions. Approximation of \(L/\|L\|\) in operator norm and
multiplication by \(\|L\|\) give the assertion for \(L\ne0\).
\end{proof}

\begin{proposition}\label{prop:dual}
The real dual \(X_{\R}^*\) has cotype two.
\end{proposition}

\begin{proof}
Fix \(f_1,\ldots,f_d\in X_{\R}^*\). To estimate
\((\sum_i\|f_i\|^2)^{1/2}\), take \(x_i\in X_{\R}\) with
\(\sum_i\|x_i\|^2\le1\) and estimate \(\sum_i f_i(x_i)\).
The vectors \(x_i\) need not lie in \(P_{\R}\). For
\eqref{gausstest} to apply, we have to subtract vectors with the
same images under \(q\). We seek a bounded simple function \(y(g)\) whose first
Gaussian coefficients satisfy
\[
 q\E[g_i y(g)]=qx_i\qquad(1\le i\le d).
\]
With a single function the sum of the errors becomes
\(\E[(\sum_i g_i f_i)(y(g))]\). We can estimate it by the Gaussian
norm occurring in \eqref{gausstest}.

Let \((h_\ell)\) be an orthonormal basis of \(\spann\{qx_i\}\). Write
\[
 qx_i=\sum_\ell a_{\ell i}h_\ell,\qquad
 a_\ell=(a_{\ell i})_{i=1}^d,\qquad
 \sum_\ell\|a_\ell\|_2^2=\sum_i\|qx_i\|^2\le1 .
\]
Set \(\gamma=(\E|g_1|)^{-1}=\sqrt{\pi/2}\) and
\[
 u(g)=\gamma\sum_{a_\ell\ne0}\|a_\ell\|_2\,
          \sgn\ip{a_\ell}{g}\, h_\ell .
\]
Here \(\sgn t=t/|t|\) for real \(t\ne0\) and \(\sgn 0=0\).
The function \(u\) takes finitely many values and has norm at most
\(\gamma\). For \(a\ne0\), the component of \(g\) perpendicular to
\(a\) is centered and independent of its component along \(a\).
More explicitly, write \(e=a/\|a\|_2\),
\(\xi=\ip{e}{g}\), and \(g=\xi e+g_\perp\). Then
\(\xi\) is standard normal and the independence just noted gives
\(\E[g_\perp\sgn\xi]=0\). Since \(\xi\sgn\xi=|\xi|\), we obtain
\[
 \E[g\,\sgn\ip{a}{g}]=\gamma^{-1}a/\|a\|_2,\qquad
 \E[g_i u(g)]=qx_i.
\]
For the second identity the coefficient along \(h_\ell\) is
\(\gamma\|a_\ell\|_2\cdot\gamma^{-1}a_{\ell i}/\|a_\ell\|_2
=a_{\ell i}\) whenever \(a_\ell\ne0\).
To lift \(u\) to \(X_0\), write its distinct values as
\(v_1,\ldots,v_m\) and take \(y_\ell\in X_0\) such that
\(q_0y_\ell=v_\ell\) and \(\|y_\ell\|\le2\|v_\ell\|\).
The simple function \(y(g)=\sum_{\ell=1}^m
 \mathbf1_{\{u(g)=v_\ell\}}y_\ell\) is measurable and satisfies
\[
 qy(g)=u(g),\quad\|y(g)\|\le2\gamma,\qquad
 q\E[g_i y(g)]=\E[g_i u(g)]=qx_i .
\]
No linear right inverse of \(q\) is required. If all \(qx_i\)
vanish, take \(u=y=0\).

Define \(Le_i=x_i-\E[g_i y(g)]\). Then \(L\) takes values in \(P_{\R}\).
For \(v\in\ell_2^d\), Cauchy--Schwarz gives
\[
 \Big\|\sum_i v_i x_i\Big\|\le\|v\|_2,\qquad
 \|\E[\ip{v}{g}y(g)]\|\le2\gamma(\E|\ip{v}{g}|^2)^{1/2}
                         =2\gamma\|v\|_2 .
\]
Thus \(\|L\|\le1+2\gamma\). By Lemma~\ref{lem:gausstest},
\begin{align*}
 \Big|\sum_i f_i(x_i)\Big|
 &\le\Big|\sum_i f_i(Le_i)\Big|
       +\E\Big|\Big(\sum_i g_i f_i\Big)(y(g))\Big|\\
 &\le\big(\eta^{-1}(1+2\gamma)+2\gamma\big)
                       \E\Big\|\sum_i g_i f_i\Big\|.
\end{align*}
Taking the supremum over the \(x_i\) yields
\begin{equation}\label{gausscot}
 \lsq{f_i}\le C\E\Big\|\sum_i g_i f_i\Big\|.
\end{equation}
Indeed, if \(D=(\sum_i\|f_i\|^2)^{1/2}>0\), take \(v_i\) in the unit
ball with \(f_i(v_i)\ge(1-\epsilon)\|f_i\|\), then
\(x_i=D^{-1}\|f_i\|v_i\). The resulting sum is at least
\((1-\epsilon)D\).

To pass to signs we first check that \(X_{\R}^*\) has finite cotype.
Otherwise the Maurey--Pisier theorem \cite{MP} gives uniformly
isomorphic copies of \(\ell_\infty^d\) for all \(d\). After rescaling
the coordinate images, we would have
\(\|f_i\|\ge1\) and \(\|\sum_i t_if_i\|\le C'\max_i|t_i|\), with
\(C'\) independent of \(d\). Equation~\eqref{gausscot} would imply
\[
 \sqrt d\le CC'\E\max_{i\le d}|g_i|\le CC'\sqrt{2\log(2d)}.
\]
For the last inequality use
\(\exp(t\E\max_i|g_i|)\le2d\exp(t^2/2)\) with
\(t=\sqrt{2\log(2d)}\). This is impossible for large \(d\).
We may therefore apply \cite[Proposition~1.6(i)]{Pisier}, which
bounds the Gaussian expectation in \eqref{gausscot} by a fixed
multiple of \(\E\|\sum_i\ve_i f_i\|\).
\end{proof}

\begin{proof}[Completion of the proof of Theorem~\ref{th:space}]
Start with the usual complex Hilbert and \(\ell_1\) norms in \(X_0\).
In \eqref{pushout} use the complex \(L_1^{N_j}\) norm, the complex
span of \(V_j\), and the complex linear extensions of the same real
maps. We keep the order of the construction unchanged.

At each stage the relations are invariant under conjugation. Taking
real parts of a complex representative of a real class gives a real
representative of no larger norm. Conversely, a real representative
is allowed in the complex infimum. More explicitly, if \(x,y\) are real and \(v=v_1+iv_2\), then
\[
 \|x-A_jv_1\|+|y+v_1|_{1,N_j}
 \le\|x-A_jv\|+|y+v|_{1,N_j}.
\]
Here the induction hypothesis is applied at stage \(j-1\).
Taking the two infima shows equality of the real and complex
norms on real classes. For a general class, take real parts of
each representative before taking the infimum. This proves
contractivity of the real part, and multiplication by \(-i\)
gives the same estimate for the imaginary part.
For \(v=v_1+iv_2\) in the complex span of \(V_j\),
\[
 |v|_{1,N_j}\ge\kappa\max(|v_1|_{2,N_j},|v_2|_{2,N_j})
 \ge(\kappa/\sqrt2)|v|_{2,N_j}.
\]
The extension of \(L_j\) has norm at most two, since the real and imaginary
parts of an input each have norm at most the complex norm. The extension of
\(J_j\) remains isometric. Hence for the complex \(A_j\),
\[
 \|A_j v\|\le 4\eta\|I_j^*v\|_2
 \le4\eta |v|_{2,N_j}\le |v|_{1,N_j}
\]
by \eqref{eta}. Thus the same argument in \eqref{quotnorm} preserves
each preceding complex stage isometrically. In particular the initial
copies of \(H\) and \(\ell_1\) retain their complex norms.

Let \(X\) denote the complex completion. It is separable. The extension
of \(s\) is contractive because each column has norm one. The maps
\(q_j\) remain contractions by \eqref{quotnorm}. Lifting the real and
imaginary parts of an element of \(H\) separately in \(X_0\) shows that
\(q\) is onto. We still have \(qU=B\).

By continuity of the coordinate projections, every \(x\in X\) is of
the form \(a+ib\) with \(a,b\in X_{\R}\) and
\[
 \max(\|a\|,\|b\|)\le\|a+ib\|\le\|a\|+\|b\|.
\]
Thus the realification of \(X\) is isomorphic to
\(X_{\R}\oplus_1 X_{\R}\), and its real dual is isomorphic to
\(X_{\R}^*\oplus_\infty X_{\R}^*\). The complex dual regarded as a
real space is isometric to the real dual via \(f\mapsto\operatorname{Re} f\),
whose inverse takes \(g\) to \(x\mapsto g(x)-i g(ix)\).
Suppose \(E,F\) have the first-moment cotype
two inequality with constant \(C\). Apply the two inequalities to
the projections of a family \(z_i=(x_i,y_i)\) in \(E\oplus_p F\).
For \(p=1,\infty\) one obtains
\[
 \lsq{z_i}\le\lsq{x_i}+\lsq{y_i}\le 2C\Rads{z_i}.
\]
An isomorphism changes this constant by at most the product of
its norm and the norm of its inverse. All signs are real, so
the same inequalities hold for a complex space and its underlying
real space. The estimate following Lemma~\ref{lem:rad} and Proposition~\ref{prop:dual} therefore give
cotype two for \(X\) and \(X^*\).

For a compact complex linear \(K\colon X\to X\), let \(K_1,K_2\) be
the real and imaginary parts of \(K|_{X_{\R}}\). They are compact real
operators of norm at most \(\|K\|\). If \(x_i=a_i+ib_i\in\ker q\),
then \(a_i,b_i\in P_{\R}\). Testing the synthesis map defining \(w_2\)
on real coefficients and taking real or imaginary parts gives
\(w_2((a_i)),w_2((b_i))\le w_2((x_i))\). Since
\[
 Kx_i=K_1a_i-K_2b_i+i(K_2a_i+K_1b_i),
\]
Minkowski's inequality and Proposition~\ref{prop:trace} imply
\begin{align*}
 \lsq{Kx_i}
 &\le\sum_{\ell=1}^2\left[\lsq{K_\ell a_i}+\lsq{K_\ell b_i}\right]\\
 &\le(12C_3/\eta)\|K\|w_2((x_i)).
\end{align*}
This proves (i).

Finally take any tuple \(x_i=a_i+ib_i\) in \(X\). Use the real
version of \eqref{radq} on \((a_i)\) and \((b_i)\), with lifts
\((h'_i,c'_i)\) and \((h''_i,c''_i)\) respectively.
Set \(h_i=h'_i+ih''_i\) and \(c_i=c'_i+ic''_i\).
Then \(qx_i=Bh_i+sc_i\). By the triangle inequality in each
Euclidean sum,
\[
 \lsq{h_i}+\sum_\nu\Big(\sum_i|c_i(\nu)|^2\Big)^{1/2}
 \le C\left(\Rads{a_i}+\Rads{b_i}\right)
 \le 2C\Rads{x_i}.
\]
All constants were fixed independently of \(B\) and the lengths of
the tuples. This proves (ii) and completes the construction.
\end{proof}

\section{Compact approximation and cotype}\label{sec:MCAP}

We now work over \(\mathbb F\in\{\R,\C\}\). For real operators,
spectral notions refer to their complexifications. On the space of
Theorem~\ref{th:power} the CAP would imply the AP, since every
compact operator on that space is approximable. To obtain the example in
Theorem~\ref{th:MCAP}, we start with an increasing sequence of
finite-dimensional spaces \(E_n\). Write \(P\) for the completion
of their union. We require a uniform cotype estimate on the quotients
\(P/E_n\) and a uniform bound for lifting first moments from \(E_n\)
to \(E_{n+1}\).

For compact approximation we use Willis's integration method
\cite[Propositions~3 and~4]{Willis}. We define weighted norms in
terms of distances to the \(E_n\), using the quotient estimates
for the cotype of \(Z\) and first-moment estimates for that of \(Z^*\).

\subsection{Finite-dimensional spaces}

Let \(\Omega_r=\{-1,1\}^r\) with uniform probability and coordinate
functions \(\ve_1,\ldots,\ve_r\). If \(F\) is finite dimensional,
\(L_1(\Omega_r;F)\) denotes the space of \(F\)-valued functions on
this cube with norm \(\E\|f\|\). We shall use the scalar Khintchine
inequality in the form
\begin{equation}\label{scalarkh}
 \kappa_0\Big(\sum_{i=1}^r|a_i|^2\Big)^{1/2}
 \le \E\Big|\sum_{i=1}^r\ve_i a_i\Big|
 \le \Big(\sum_{i=1}^r|a_i|^2\Big)^{1/2}
\end{equation}
with \(0<\kappa_0\le1\) valid over both scalar fields.

\begin{lemma}\label{lem:tower}
There are increasing finite-dimensional spaces
\(E_0=\{0\}\subset E_1\subset\cdots\) with isometric inclusions
and constants \(C,D\) with the following properties.
Let \(P\) be the completion of \(\bigcup_n E_n\) in the common norm.
\begin{enumerate}
\item Each \(P/E_n\), including \(P\) itself, has cotype two with
constant at most \(C\).
\item For every \(n\ge1\), \(E_n\) contains an isometric copy
\(F_n\) of \(\ell_1^{2^n}\) such that
\(\operatorname{dist}(x,E_{n-1})=\|x\|\) for \(x\in F_n\).
\item For \(x_1,\ldots,x_r\in E_n\) there is a function
\(H\colon\Omega_r\to E_{n+1}\) such that
\[
 \E\ve_i H=x_i\quad(1\le i\le r),\qquad
 \max_{\omega\in\Omega_r}\|H(\omega)\|
       \le D\Big(\sum_i\|x_i\|^2\Big)^{1/2}.
\]
\end{enumerate}
\end{lemma}

\begin{proof}
Put \(D_r=L_1(\Omega_r)\) and
\(S_r=\spann\{\ve_1,\ldots,\ve_r\}\subset D_r\).
By \eqref{scalarkh}, \(S_r\) is isomorphic to \(\ell_2^r\) with
distortion at most \(1/\kappa_0\). Thus \eqref{pisierlift} holds
for the quotients \(D_r/S_r\) with a common constant \(C_{\mathrm{lift},0}\).
In the complex case apply the real estimate to the real and imaginary
parts of each coset and add the two lifts. Conjugation preserves \(S_r\),
so the two real quotient norms are each bounded by the complex
quotient norm. This costs at most a factor of two in \(C_{\mathrm{lift},0}\).
Fix \(\theta>0\) so that \(\theta(1+C_{\mathrm{lift},0})\le1/2\).

Given a finite-dimensional space \(E\) and \(u\colon S_r\to E\)
with \(\|u\|\le\theta\), form
\begin{equation}\label{cubeattach}
 E'=(E\oplus_1D_r)/\{(us,-s):s\in S_r\},\qquad Wd=[0,d].
\end{equation}
By the norm calculation in \eqref{quotnorm}, \(E\) embeds isometrically
in \(E'\), \(\|W\|\le1\), and \(Ws=us\) for \(s\in S_r\).
We use the identity
\[
 \E_\omega\,\ve_i(\omega)\,W(2^r\mathbf1_{\{\omega\}})
     = W\ve_i=u\ve_i .
\]
The vectors on which \(W\) is evaluated have \(D_r\)-norm one. We can
therefore prescribe first moments by prescribing \(u\) on \(S_r\).

For \(E_0=\{0\}\) take \(H=0\) in (iii).
Start with \(E_1=F_1=\ell_1^2\). Suppose \(E_n\) has been constructed
for some \(n\ge1\).
Choose a finite \(1/2\)-net \(u_1,\ldots,u_N\) in its unit sphere.
Choose a second finite \(1/2\)-net \(\mathcal V\)
in the unit sphere of \(\ell_2^N(E_n)\), the space of \(N\)-tuples
with norm \((\sum_{j=1}^N\|v_j\|^2)^{1/2}\).
For each \(v=(v_j)\in\mathcal V\), use \eqref{cubeattach} once,
with \(r=N\) and \(u\ve_j=\theta\kappa_0v_j\). Indeed,
\[
 \Big\|\theta\kappa_0\sum_j b_jv_j\Big\|
 \le\theta\kappa_0\Big(\sum_j|b_j|^2\Big)^{1/2}
 \le\theta\Big\|\sum_j b_j\ve_j\Big\|_{D_N}.
\]
At each application the range lies in the original copy of \(E_n\).
After these finitely many quotients, adjoin
\(F_{n+1}=\ell_1^{2^{n+1}}\) by an \(\ell_1\) direct sum.
Call the resulting space \(E_{n+1}\). This proves (ii), since all
subsequent inclusions are isometric.

Only cubes of dimension \(N\) have been used to construct
\(E_{n+1}\). To obtain (iii) for an arbitrary number \(r\) of
vectors, we first prove a dual inequality for \(N\) functionals.
Grouping \(r\) functionals according to the first net will then
give the same inequality up to a fixed factor.

For \(v\in\mathcal V\) define
\[
 H_v(\omega)=(\theta\kappa_0)^{-1}W_v(2^N\mathbf1_{\{\omega\}}),
\]
where \(W_v\) denotes its cube map into \(E_{n+1}\). The identity
after \eqref{cubeattach} gives
\[
 \E_\delta \delta_jH_v(\delta)=v_j,\qquad
 \sup_\delta\|H_v(\delta)\|\le(\theta\kappa_0)^{-1}.
\]
Thus for \(g_1,\ldots,g_N\in E_{n+1}^*\), we have
\(\sum_j g_j(v_j)=\E_\delta(\sum_j\delta_jg_j)(H_v(\delta))\).
It follows that
\[
 \Big|\sum_j g_j(v_j)\Big|
 \le(\theta\kappa_0)^{-1}\E_\delta
          \Big\|\sum_j\delta_j g_j\Big\| .
\]
Here and below the \(\delta_j\) are independent uniform signs.
The norm of a functional on \(\ell_2^N(E_n)\) is at most twice its
supremum in modulus on \(\mathcal V\). Indeed, approximating any unit
vector by the net introduces an error of at most half that norm.
By duality we obtain
\[
 \Big(\sum_j\|g_j|_{E_n}\|^2\Big)^{1/2}
 \le \frac{2}{\theta\kappa_0}\E_\delta
                   \Big\|\sum_j \delta_jg_j\Big\|.
\]

Now let \(f_1,\ldots,f_r\in E_{n+1}^*\). For each \(i\), take a unit
vector in \(E_n\) at which \(f_i|_{E_n}\) attains its norm in modulus.
Choose \(u_{j(i)}\) within distance \(1/2\) of this vector. Thus
\[
 |f_i(u_{j(i)})|\ge\tfrac12\|f_i|_{E_n}\| .
\]
Set \(I_j=\{i:j(i)=j\}\) and
\(g_j=\sum_{i\in I_j}\ve_i f_i\). Empty sums are zero.
On each group the scalar Khintchine inequality \eqref{scalarkh}
gives
\[
 \E_\ve |g_j(u_j)|
 \ge\kappa_0\Big(\sum_{i\in I_j}|f_i(u_j)|^2\Big)^{1/2}
 \ge\frac{\kappa_0}2
        \Big(\sum_{i\in I_j}\|f_i|_{E_n}\|^2\Big)^{1/2}.
\]
Take the Euclidean norm over \(j\), move the expectation outside
that norm by Minkowski's inequality, and apply the preceding
\(N\)-tuple estimate for each fixed \(\ve\). We obtain
\begin{align*}
 \frac{\kappa_0}{2}\Big(\sum_i\|f_i|_{E_n}\|^2\Big)^{1/2}
 &\le\Big(\sum_j(\E_\ve |g_j(u_j)|)^2\Big)^{1/2}\\
 &\le\E_\ve\Big(\sum_j\|g_j|_{E_n}\|^2\Big)^{1/2}\\
 &\le\frac{2}{\theta\kappa_0}
     \E_{\ve,\delta}\Big\|\sum_i\delta_{j(i)}\ve_i f_i\Big\|.
\end{align*}
For each fixed \(\delta\), multiplication of the \(\ve_i\) by the
fixed signs \(\delta_{j(i)}\) permutes the sign cube. Hence
\begin{equation}\label{restricted}
 \Big(\sum_i\|f_i|_{E_n}\|^2\Big)^{1/2}
 \le D\,\E\Big\|\sum_i\ve_i f_i\Big\|,\qquad
 D=4/(\theta\kappa_0^2).
\end{equation}

Fix \(x_i\in E_n\). On the subspace of sign sums in
\(L_1(\Omega_r;E_{n+1}^*)\) consider the functional
\[
 \sum_i\ve_i f_i\longmapsto \sum_i f_i(x_i).
\]
Its coefficients are unique, since
\(f_i=\E\ve_i\sum_k\ve_k f_k\). By Cauchy--Schwarz and
\eqref{restricted} its norm is at most \(D(\sum_i\|x_i\|^2)^{1/2}\).
Hahn--Banach extends it with this bound. The dual of this finite sum
is \(L_\infty(\Omega_r;E_{n+1})\) under the expectation pairing.
Let \(H\) represent the extension. Testing it on \(\ve_i f\) gives
\(f(\E\ve_iH)=f(x_i)\) for all \(f\in E_{n+1}^*\). This proves (iii).

For (i), fix \(n\ge0\). The construction of \(E_m/E_n\) for \(m>n\)
starts from zero and uses the same operations as above. In fact, if
\(E\supseteq E_n\), dividing \eqref{cubeattach} by \(E_n\) gives
\[
 ((E/E_n)\oplus_1D_r)/
 \{(us+E_n,-s):s\in S_r\}.
\]
This follows by taking the additional infimum over translates by
\(E_n\) in the first coordinate of the quotient norm.
The induced map \(s\mapsto us+E_n\) still has norm at most \(\theta\).
An \(\ell_1\) direct sum just adds the same summand to \(E/E_n\).

Apply the finite-stage estimate in the proof of
Lemma~\ref{lem:rad} to this sequence of quotients, with
\(\theta,C_{\mathrm{lift},0}\) in place of \(2\eta/\kappa,C_{\mathrm{lift}}\).
At a direct sum step there is no cost in the new coordinate, since
the two norms add pointwise. At a quotient step the coefficient of the
new coordinate is at most
\(2C_{\mathrm{lift},0}\theta(1+C_{\mathrm{lift},0})+C_{\mathrm{lift},0}\le2C_{\mathrm{lift},0}\).
Thus every sign sum in \(E_m/E_n\) lifts, up to an arbitrarily small
error in the bound, to the \(\ell_1\) sum of the spaces added after
stage \(n\), with expected norm at most \(2C_{\mathrm{lift},0}\) times its own.
This sum is an \(L_1\) space. Applying \eqref{kh} to the lifted
coefficients and then the contractive quotient map gives
\[
 \Big(\sum_i\|x_i\|^2\Big)^{1/2}
 \le (2C_{\mathrm{lift},0}/\kappa_0)\E\Big\|\sum_i\ve_ix_i\Big\|
 \qquad(x_i\in E_m/E_n).
\]
The bound is independent of \(m,n\). The union over \(m\) is dense
in \(P/E_n\), so (i) follows.
\end{proof}

\subsection{Construction of \texorpdfstring{$Z$}{Z}}

Let \(P_0=\bigcup_n E_n\), \(d_n(x)=\operatorname{dist}(x,E_n)\)
and \(a(t)=2^{2-t}\) for \(0\le t\le1\).
For \(x\in P_0\) put
\begin{equation}\label{fiber}
 |x|_t^2=\sum_{n=0}^\infty a(t)^{2n}d_n(x)^2 ,
 \qquad G_t=\overline{(P_0,|\cdot|_t)} .
\end{equation}
Here the bar means completion. The sum is finite on \(P_0\), and
\(d_0(x)=\|x\|\). The map
\[
 x\longmapsto\big(a(t)^n(x+E_n)\big)_{n\ge0}
\]
is an isometry into \((\bigoplus_{n\ge0}P/E_n)_2\).
Its extension still has the indicated coordinates, since convergence
in \(|\cdot|_t\) implies convergence in \(P\). Thus the zeroth
coordinate identifies \(G_t\) with a subspace of \(P\), and
\eqref{fiber} holds on \(G_t\).

For \(s\le t\) we have \(a(t)\le a(s)\) and \(|x|_t\le|x|_s\).
If \(s<t\), the inclusion \(G_s\to G_t\) is compact.
Indeed, for \(|x|_s\le1\) we have \(d_N(x)\le a(s)^{-N}\).
A best approximant in \(E_N\) exists by finite dimensionality and
has norm at most two. Hence the unit ball of \(G_s\) is totally
bounded in \(P\). Take a sequence in this ball and a subsequence
converging in \(P\). For a difference \(z\) of two of its terms,
\[
 |z|_t^2\le
 \|z\|^2\sum_{n<N}a(t)^{2n}
 +4\big(a(t)/a(s)\big)^{2N}.
\]
First choose \(N\) large, then take the two terms sufficiently far
along the subsequence. This proves convergence in \(G_t\).

All integrals on \((0,1)\) are with respect to Lebesgue measure.
An interval step function is constant on each interval of a finite
partition, up to values at the endpoints. Define \(Z\) as the completion of
the \(P_0\)-valued interval step functions in the norm
\[
 \|f\|_Z^2=\int_0^1 |f(t)|_t^2\,dt .
\]
The integrands are measurable by \eqref{fiber}. If \(f\) takes
values in a fixed \(E_m\), the terms with \(n\ge m\) vanish. Hence
\[
 \|f\|_{L^2(0,1;E_m)}\le\|f\|_Z
 \le\Big(\sum_{n=0}^{m-1}4^{2n}\Big)^{1/2}\|f\|_{L^2(0,1;E_m)} .
\]
By density of interval step functions the completion for this
fixed \(m\) is \(L^2(0,1;E_m)\) with an equivalent norm.
We may therefore regard this space as a closed subspace of \(Z\).
Rational endpoints and countable dense subsets of the \(E_m\)'s
give separability.

For each \(x\in F_n\), property (ii) gives \(d_k(x)=\|x\|\) for
\(k<n\), and \(d_k(x)=0\) for \(k\ge n\). In particular,
\begin{equation}\label{fnorm}
 |x|_t^2=w_n(t)\|x\|^2,\qquad
 w_n(t)=\sum_{k=0}^{n-1}a(t)^{2k}.
\end{equation}
With \(b_n=(\int_0^1 w_n(t)\,dt)^{-1/2}\), the constant function
\(u_n x\colon t\mapsto b_n x\) has norm \(\|x\|\) in \(Z\).
Thus \(Z\) contains every \(\ell_1^d\) isometrically.

The use of Lemma~\ref{lem:tower}(iii) requires a decomposition
\(x=\sum_{n=1}^m y_n\) with \(y_n\in E_n\) and a bound uniform in \(t\)
for its weighted norm.

\begin{lemma}\label{lem:synthesis}
Fix \(t\) and write \(a=a(t)\). For every finite family \(y_n\in E_n\),
\(1\le n\le m\),
\begin{equation}\label{synth}
 \left|\sum_{n=1}^m y_n\right|_t
   \le 2\Big(\sum_{n=1}^m a^{2(n-1)}\|y_n\|^2\Big)^{1/2}.
\end{equation}
Conversely, \(x\in E_m\) can be written \(x=\sum_{n=1}^m y_n\) with
\(y_n\in E_n\) and
\begin{equation}\label{analy}
 \Big(\sum_{n=1}^m a^{2(n-1)}\|y_n\|^2\Big)^{1/2}\le2|x|_t.
\end{equation}
The same \(y_n\)'s work for every \(t\).
\end{lemma}

\begin{proof}
Put \(c_n=a^{n-1}\|y_n\|\) and extend this sequence by zero past \(m\).
The terms of index at most \(k\) have sum in \(E_k\). Hence
\[
 a^kd_k\Big(\sum_n y_n\Big)
 \le \sum_{n>k} a^k\|y_n\|
 =\sum_{j\ge1}a^{1-j}c_{k+j}.
\]
Take the \(\ell_2\) norm over \(k\ge0\). Each shifted sequence has
norm at most \(\|c\|_2\), and \(\sum_{j\ge1}a^{1-j}\le2\).

Conversely, take best approximants \(p_n\in E_n\) to \(x\) in the
norm of \(P\), with \(p_0=0\) and \(p_m=x\).
Set \(y_n=p_n-p_{n-1}\). Then
\[
 a^{n-1}\|y_n\|\le a^{n-1}d_{n-1}(x)+a^{-1}a^nd_n(x).
\]
Taking the \(\ell_2\) norm gives the bound
\((1+a^{-1})|x|_t\le2|x|_t\). The approximants were chosen in \(P\),
so none depends on \(t\).
\end{proof}

Put \(\mathcal D=(\bigoplus_{n\ge1}L^2(0,1;E_n))_2\).
Each summand is isomorphic to a Hilbert space by finite
dimensionality of \(E_n\). The \(\ell_2\) sum of reflexive spaces
is reflexive, without any uniform bound on these isomorphisms.
By \eqref{synth} the formula
\[
 (Qz)(t)=\sum_{n\ge1}a(t)^{1-n}z_n(t)
\]
defines a map \(\mathcal D\to Z\) of norm at most two, first on
finitely supported families and then by continuity.
For an interval step function \(f\), apply \eqref{analy} separately
to each of its finitely many values. This yields interval step
functions \(y_n\) with \(\sum_n y_n=f\). Put
\(z_n(t)=a(t)^{n-1}y_n(t)\). Then \(Qz=f\) and
\(\|z\|_{\mathcal D}\le2\|f\|_Z\).
This gives more than density of the range of \(Q\). For any \(f\in Z\)
choose step functions \(f_j\) with
\(\|f_j-f\|_Z\le2^{-j}\|f\|_Z\), and put \(f_0=0\).
Each difference \(f_j-f_{j-1}\) is a step function. Choose
\(z^{(j)}\in\mathcal D\) with
\[
 Qz^{(j)}=f_j-f_{j-1},\qquad
 \|z^{(j)}\|_{\mathcal D}\le2\|f_j-f_{j-1}\|_Z .
\]
Then
\[
 \sum_{j\ge1}\|z^{(j)}\|_{\mathcal D}
 \le2\|f\|_Z+4\sum_{j\ge1}\|f_j-f\|_Z\le6\|f\|_Z .
\]
Thus \(z=\sum_j z^{(j)}\) belongs to \(\mathcal D\), and
\(Qz=\lim_j f_j=f\). Hence \(Q\) is onto. As a quotient of a
reflexive space, \(Z\) is reflexive.

\subsection{Cotype of \texorpdfstring{$Z$ and $Z^*$}{Z and Z*}}

For interval step functions \(f_1,\ldots,f_r\) with values in \(P_0\),
apply Lemma~\ref{lem:tower}(i) to the images of \(f_i(t)\) in \(P/E_n\).
After squaring and using Jensen's inequality we obtain
\[
 \sum_i d_n(f_i(t))^2
 \le C^2\E d_n\Big(\sum_i\ve_i f_i(t)\Big)^2 .
\]
Multiply by \(a(t)^{2n}\), sum over \(n\) and integrate. Thus
\[
 \sum_i\|f_i\|_Z^2\le C^2\E\Big\|\sum_i\ve_i f_i\Big\|_Z^2 .
\]
By density \(Z\) has cotype two.

For the cotype of \(Z^*\), we use a first-moment representation of
the \(f_i\) by a \(Z\)-valued function of signs. Take a common interval partition for
the \(f_i\) and \(m\) so that their values lie in \(E_m\). On each
interval apply \eqref{analy} to these values. We get functions
\(y_{in}\) which are constant on each interval and satisfy
\[
 f_i(t)=\sum_{n=1}^m y_{in}(t),\qquad
 \sum_{n=1}^m a(t)^{2(n-1)}\|y_{in}(t)\|^2\le4|f_i(t)|_t^2 .
\]
For each \(n\) and each interval use Lemma~\ref{lem:tower}(iii) for
the \(r\)-tuple \((y_{in}(t))_i\) in \(E_n\). Denote the resulting
function by \(H_n(t,\ve)\in E_{n+1}\). We choose it once on that
interval, so no measurable selection is required. It satisfies
\[
 \E_\ve\ve_i H_n(t,\ve)=y_{in}(t),\qquad
 \|H_n(t,\ve)\|^2\le D^2\sum_i\|y_{in}(t)\|^2.
\]
All the \(H_n\) use the same signs. Put
\(H(\ve)(t)=\sum_{n=1}^m H_n(t,\ve)\). Then \(\E\ve_i H=f_i\).
Since the \(n\)th term lies in \(E_{n+1}\), the weight in
\eqref{synth} is now \(a(t)^n\). Therefore
\begin{align*}
 |H(\ve)(t)|_t^2
 &\le 4\sum_{n=1}^m a(t)^{2n}\|H_n(t,\ve)\|^2\\
 &\le 4D^2a(t)^2\sum_{i,n}a(t)^{2(n-1)}\|y_{in}(t)\|^2\\
 &\le 256D^2\sum_i |f_i(t)|_t^2 .
\end{align*}
The last inequality uses \(a(t)\le4\). Integration gives
\(\|H(\ve)\|_Z\le16D(\sum_i\|f_i\|_Z^2)^{1/2}\) for each \(\ve\).
Thus for \(g_i\in Z^*\),
\begin{align*}
 \Big|\sum_i g_i(f_i)\Big|
 &=\Big|\E\Big(\sum_i\ve_i g_i\Big)(H(\ve))\Big|\\
 &\le 16D\Big(\sum_i\|f_i\|_Z^2\Big)^{1/2}
                  \E\Big\|\sum_i\ve_i g_i\Big\|.
\end{align*}
The inequality extends to all \(f_i\in Z\) by density. Put
\(s=(\sum_i\|g_i\|^2)^{1/2}\). The supremum of the left-hand side
over \(\sum_i\|f_i\|_Z^2\le1\) is \(s\). Indeed, Cauchy--Schwarz
gives the upper bound. For the reverse inequality suppose \(s>0\).
Given \(0<\eta<1\), take \(z_i\in B_Z\) so that
\(\operatorname{Re} g_i(z_i)\ge(1-\eta)\|g_i\|\), multiplying by
a scalar of modulus one if necessary. Then
\[
 f_i=\frac{\|g_i\|}{s}z_i,\qquad
 \sum_i\|f_i\|_Z^2\le1,\qquad
 \operatorname{Re}\sum_i g_i(f_i)\ge(1-\eta)s .
\]
Letting \(\eta\downarrow0\) gives the assertion. Consequently
\[
 \Big(\sum_i\|g_i\|^2\Big)^{1/2}
 \le16D\,\E\Big\|\sum_i\ve_i g_i\Big\|,
\]
which proves cotype two of \(Z^*\).

\subsection{Compact approximation of the identity}

For a bounded measurable scalar kernel \(k(t,s)\) vanishing for
\(s\ge t\), put
\[
 (\mathcal V_k f)(t)=\int_0^t k(t,s) f(s)\,ds .
\]
We start on interval step functions. The integral then takes values
in a fixed finite-dimensional \(E_m\) and belongs to \(Z\).
Since \(|x|_t\le|x|_s\) for \(s\le t\), we have
\begin{equation}\label{kernelest}
 |(\mathcal V_k f)(t)|_t\le\int_0^t|k(t,s)|\,|f(s)|_s\,ds,
 \qquad \|\mathcal V_k\|\le\|k\|_{L^2((0,1)^2)} .
\end{equation}
For the norm estimate apply Cauchy--Schwarz in \(s\) and integrate
the square in \(t\). This also defines the extension to \(Z\).
On \(L^2(0,1;E_m)\) the same Cauchy--Schwarz estimate in the
original norm of \(E_m\) gives a bounded integral operator into
\(L^2(0,1;E_m)\). The two maps agree on interval step functions,
hence on this whole subspace. In particular the integral formula
can be used again after applying \(\mathcal V_k\).

To prove compactness, first let \(k=\mathbf1_{J\times I}\) for
intervals with \(b=\sup I<c=\inf J\). Then \(\mathcal V_k\) is the composition
\[
 Z\xrightarrow{\ f\mapsto\int_I f(s)\,ds\ }
 G_b\hookrightarrow G_c
 \xrightarrow{\ x\mapsto\mathbf1_Jx\ } Z .
\]
Indeed,
\[
 \left|\int_I f(s)\,ds\right|_b
 \le\int_I|f(s)|_s\,ds\le |I|^{1/2}\|f\|_Z,\qquad
 \|\mathbf1_Jx\|_Z\le |J|^{1/2}|x|_c .
\]
For the second inequality first take \(x\in P_0\), then pass to
\(G_c\) by density. The middle inclusion is compact since \(b<c\).
For a general \(k\), take its averages over the squares of the
dyadic partitions of \((0,1)^2\). They converge to \(k\) in \(L^2\),
as follows first for continuous functions by uniform continuity and
then by density and contractivity of averaging. Discard the squares
whose closures meet the diagonal. Their total area tends to zero
and the averages are bounded by \(\|k\|_\infty\). Only rectangles of
the required kind remain below the diagonal. If \(k_j\) denotes
the resulting sum of multiples of rectangle indicators, then
\(\mathcal V_{k_j}\) is compact. By \eqref{kernelest},
\[
 \|\mathcal V_k-\mathcal V_{k_j}\|
 =\|\mathcal V_{k-k_j}\|\le\|k-k_j\|_{L^2((0,1)^2)}\longrightarrow0 .
\]
Thus \(\mathcal V_k\) is compact.

For \(0<h\le1\) choose
\[
 k_h(t,s)=h^{-1}\mathbf1_{\{0<t-s<h\}},\qquad A_h=\mathcal V_{k_h}.
\]
With \(u(s)=|f(s)|_s\) extended by zero outside \((0,1)\),
\eqref{kernelest} gives
\[
 |(A_h f)(t)|_t^2
 \le h^{-1}\int_0^h u(t-v)^2\,dv .
\]
For each \(v\ge0\), the integral of \(u(t-v)^2\) over \(0<t<1\)
is at most \(\|f\|_Z^2\). Hence
\[
 \|A_hf\|_Z^2\le\frac1h\int_0^h\int_0^1u(t-v)^2\,dt\,dv
                 \le\|f\|_Z^2 .
\]
It follows that \(\|A_h\|\le1\).
For an interval step function taking values in \(E_m\), \(A_h f=f\)
except possibly within distance \(h\) to the right of a partition
point, including zero. On the exceptional intervals the \(G_t\)
norms of the differences are uniformly bounded, since
\(|x|_t\le|x|_0\) on \(E_m\). Thus \(A_h f\to f\) in \(Z\).
For any \(f\in Z\) and any such step function \(g\),
\[
 \|A_h f-f\|_Z\le2\|f-g\|_Z+\|A_hg-g\|_Z.
\]
First let \(h\downarrow0\) and then let \(g\) tend to \(f\).
This proves strong convergence. For a nonempty compact set
\(M\subset Z\) choose a finite \(\eta\)-net \(D\) in \(M\).
The same estimate, now with \(g\) in \(D\), gives
\[
 \sup_{f\in M}\|A_h f-f\|_Z
 \le 2\eta+\max_{g\in D}\|A_hg-g\|_Z .
\]
The maximum tends to zero for fixed \(D\). Since \(\eta>0\) is
arbitrary, the convergence is uniform on \(M\).

The operators \(A_h\) commute. On a step function extended by zero
to negative arguments, both \(A_hA_{h'}\) and \(A_{h'}A_h\) for
\(h,h'\in(0,1]\) are given by
\[
 \frac1{hh'}\int_0^h\int_0^{h'} f(t-u-v)\,dv\,du .
\]
Fubini's theorem gives equality of the two compositions, first
on these functions and then by density on \(Z\).

To pass to the adjoints, fix \(h'\) and take
\(M_{h'}=\overline{A_{h'}(B_Z)}\). This set is compact. By commutativity,
\begin{align*}
 \|(A_h^*-I)A_{h'}^*\|&=\|A_{h'}(A_h-I)\|=\|(A_h-I)A_{h'}\|\\
 &=\sup_{y\in M_{h'}}\|A_hy-y\|_Z\longrightarrow0 .
\end{align*}
Thus the adjoints converge to the identity on each \(A_{h'}^*Z^*\).
The linear span of \(\bigcup_{0<h'\le1}A_{h'}^*Z^*\) is norm dense in
\(Z^*\). Otherwise reflexivity and Hahn--Banach would give a nonzero
\(x\in Z\) annihilating this span. Then \(A_{h'}x=0\) for every \(h'\),
contrary to \(A_{h'}x\to x\). For \(g\in Z^*\) and \(g_0\) in this span,
\[
 \|A_h^*g-g\|\le2\|g-g_0\|+\|A_h^*g_0-g_0\| .
\]
The last term tends to zero by linearity. Density now gives strong
convergence. By Schauder's theorem the adjoints are compact.
They have norm at most one, so the finite net argument applies in
\(Z^*\) as well.

\begin{proof}[Completion of the proof of Theorem~\ref{th:MCAP}]
The unit vectors of \(\ell_1^{2^n}\) have signed sums of norm \(2^n\)
for every choice of signs. By the isometries \(u_n\) this excludes
\(B\)-convexity of \(Z\), and also type \(p>1\), since the type
inequality would give \(2^n\le C_p2^{n/p}\) for all \(n\).
Pisier's equivalence gives failure of \(K\)-convexity. In the complex
case it suffices to use the real unit vectors in these copies.

Fix \(0<h\le1\). Iterating the integral and using the zero extension
to negative arguments gives, for \(k\ge1\),
\[
 (A_h^kf)(t)=h^{-k}\int_{\substack{0<v_j<h\\v_1+\cdots+v_k<t}}
                  f(t-v_1-\cdots-v_k)\,dv_1\cdots dv_k .
\]
For \(v\ge0\) put
\((D_v f)(t)=\mathbf1_{\{t>v\}}f(t-v)\). If \(v\ge1\), then
\(D_v=0\). For \(0\le v<1\) the change of variable \(s=t-v\)
gives
\[
 \|D_v f\|_Z^2=\int_0^{1-v}|f(s)|_{s+v}^2\,ds
 \le\int_0^{1-v}|f(s)|_s^2\,ds\le\|f\|_Z^2 .
\]
Put \(\Delta_k=\{v\in(0,\infty)^k:\sum_j v_j<1\}\).
The integral for \(A_h^kf\) is the integral of
\(h^{-k}D_{v_1+\cdots+v_k}f\) over \((0,h)^k\cap\Delta_k\).
For interval step functions with values in one \(E_m\), this identity
holds in \(L^2(0,1;E_m)\) by Fubini's theorem. By induction, the volume of \(\Delta_k\) is \(1/k!\): it is one
for \(k=1\), and the section at \(v_k=u\) has volume
\((1-u)^{k-1}/(k-1)!\), whose integral on \((0,1)\) is \(1/k!\).
Minkowski's inequality gives
\[
 \|A_h^k f\|_Z\le h^{-k}\int_{\Delta_k}\|f\|_Z\,dv
                  =\frac{\|f\|_Z}{h^k k!}.
\]
By density the bound holds on \(Z\). For fixed \(h\) we obtain
\[
 \|A_h^k\|^{1/k}\le\frac{1}{h(k!)^{1/k}}\longrightarrow0 .
\]
Thus \(A_h\) is quasinilpotent. In particular \(A_1\) is the Volterra
operator \(A_1f(t)=\int_0^t f(s)\,ds\).

For fixed \(k\), the same simplex gives an exact formula on constant
functions when \(0<t<h\). For \(x\in F_n\),
\[
 (A_h^k u_n x)(t)=\frac{t^k}{h^kk!}\,b_n x .
\]
If \(n\ge 2/h\), \eqref{fnorm} implies
\begin{equation}\label{voltlower}
 \|A_h^k u_n x\|_Z^2
 \ge\frac{\|x\|_1^2}{h^{2k}(k!)^2}
 \frac{\int_{1/n}^{2/n} t^{2k}w_n(t)\,dt}
      {\int_0^1 w_n(t)\,dt}.
\end{equation}
Here \(\|x\|_1\) denotes the norm in the identified copy of
\(\ell_1^{2^n}\). Since \(2\le a(t)\le4\),
\[
 4^{2(n-1)}2^{-2(n-1)t}\le w_n(t)
 \le\tfrac43\,4^{2(n-1)}2^{-2(n-1)t}.
\]
On \([1/n,2/n]\) the factor \(2^{-2(n-1)t}\) is at least \(2^{-4}\).
Its integral on \([0,1]\) is at most \(1/(2(n-1)\log 2)\).
The interval has length \(1/n\) and \(t^{2k}\ge n^{-2k}\) there.
Hence
\begin{align*}
 \int_{1/n}^{2/n} t^{2k}w_n(t)\,dt
 &\ge 4^{2(n-1)}2^{-4}n^{-2k-1},\\
 \int_0^1w_n(t)\,dt
 &\le \frac{4}{3}\frac{4^{2(n-1)}}{2(n-1)\log 2}.
\end{align*}
Since \((n-1)/n\ge1/2\), division gives the lower bound
\((3\log 2/64)n^{-2k}\). It follows from \eqref{voltlower} that
\[
 \|A_h^k u_n x\|_Z\ge c_{h,k} n^{-k}\|x\|_1,\qquad
 c_{h,k}=\frac{\sqrt{3\log 2/64}}{h^kk!} .
\]

Suppose \(A_h^k=LR\), where \(R\) and \(L\) are bounded real-linear
operators through a real Hilbert space. In the complex case we regard
\(Z\) as a real Banach space in this argument. A complex Hilbert space
factorization would give a real one by taking the real part of the inner
product.

Put \(d=2^n\). The lower bound and Hilbert space orthogonality give
\begin{align*}
 c_{h,k} n^{-k}d
 &\le\left(\E\left\|A_h^ku_n\sum_{i=1}^d\ve_i e_i\right\|^2\right)^{1/2}\\
 &\le\|L\|\Big(\sum_{i=1}^d\|Ru_ne_i\|^2\Big)^{1/2}
 \le\|L\|\|R\|\sqrt d .
\end{align*}
This is impossible since \(2^{n/2}/n^k\to\infty\).
Thus no positive power of \(A_h\) admits such a factorization.

Let \(p\in\mathbb F[z]\setminus\{0\}\) satisfy \(p(0)=0\). Write
\(p(z)=z^kb(z)\), where \(k\ge1\) and \(b(0)\ne0\).
Since \(A_h\) is quasinilpotent, spectral mapping gives invertibility
of \(b(A_h)\). Over either scalar field this also follows from the
power series of \(1/b\) at zero, which converges absolutely at \(A_h\) in operator
norm since its radius of convergence is positive and
\(\|A_h^j\|^{1/j}\to0\). Multiplication by \(b(A_h)\) gives the identity.
If \(p(A_h)\), regarded as a real-linear operator, factored through a
real Hilbert space, then
\[
 A_h^k=p(A_h)b(A_h)^{-1}
\]
would have the same property. This is a contradiction.

Finally suppose that \(p(A_h)\) could be approximated by finite-rank
operators uniformly on compact subsets of \(Z\). By Pisier's theorem
\cite[Theorem~3.1]{Pisier}, the cotype two estimates for \(Z^*\)
and \(Z\) would give precisely the excluded Hilbert space
factorization. In the complex case we apply the theorem over the
reals. The compact sets are unchanged, each complex finite-rank
operator has finite real rank, and the real dual is isometric to
the realification of \(Z^*\) as in Section~\ref{sec:cotype}.
This proves the asserted failure of approximation. Since compact
sets are bounded, norm approximation fails as well.

In particular the compact operator \(A_1\) is not approximable,
which excludes the AP of \(Z\) by \cite[Theorem~1.e.4]{LT}. If \(A_1^*\) were approximable,
taking adjoints of finite-rank approximants and identifying
\(Z^{**}\) with \(Z\) would give the same contradiction. Thus
\(Z^*\) also fails the AP. This proves the theorem.
\end{proof}

It follows in particular that the coset of \(A_1\) in
\(\K(Z)/\A(Z)\) generates an infinite-dimensional algebra.
Indeed a linear dependence of its positive powers would give
a nonzero polynomial \(p\in\mathbb F[z]\) with \(p(0)=0\) and \(p(A_1)\in\A(Z)\).
Tylli and Wirzenius \cite[Proposition~3.1(i)]{TW} proved the existence
of a compact operator with no approximable positive power whenever
the identity is a limit, uniformly on compact sets, of uniformly
bounded compact operators and the AP fails. On \(Z\), every member
of the commuting family used to approximate the identity has this
property and is quasinilpotent.

\medskip
\noindent\textit{Acknowledgement.}
The authors used ChatGPT for literature searches, for developing
and checking arguments, and for editing the manuscript.

\renewcommand{\bibliofont}{\small}

\end{document}